\documentclass[11pt]{article}
\usepackage[T1]{fontenc}
\usepackage[margin=1in]{geometry}
\usepackage{amsmath,amssymb,amsthm,mathtools,bm}
\usepackage{enumitem,booktabs,tabularx}
\usepackage{microtype}
\usepackage[numbers,sort&compress]{natbib}
\usepackage[hidelinks]{hyperref}
\newtheorem{theorem}{Theorem}[section]
\newtheorem{lemma}[theorem]{Lemma}

\newtheorem{corollary}[theorem]{Corollary}
\theoremstyle{definition}

\theoremstyle{remark}

\numberwithin{equation}{section}
\newcommand{\E}{\mathbb E}
\DeclareMathOperator{\Var}{Var}

\DeclareMathOperator{\Bin}{Bin}
\DeclareMathOperator{\Poi}{Poi}
\newcommand{\ind}{\mathbf 1}
\title{Seed barriers and ignition windows for bootstrap percolation with heterogeneous thresholds}
\hypersetup{pdfauthor={Aleksandr Rodionov},
  pdftitle={Seed barriers and ignition windows for bootstrap percolation with heterogeneous thresholds}}
\author{Aleksandr Rodionov\\
\small Yandex, Saint Petersburg, Russia\\
\small ORCID: \href{https://orcid.org/0009-0006-6710-923X}{0009-0006-6710-923X}\\
\small \href{mailto:rexarrior@yandex.ru}{\texttt{rexarrior@yandex.ru}}}
\date{November 2026}
\begin{document}
\maketitle
\begin{abstract}
Fix a random graph and the activation threshold at every vertex. If we
repeatedly draw a uniform set of exactly $a$ seeds, how does the probability
of a macroscopic cascade depend on $a$? For bootstrap percolation on
$G(n,d/n)$, a typical graph with its thresholds fixed reproduces the entire
Gaussian ignition curve obtained by averaging over graphs and thresholds.
The positive integer thresholds are iid and independent of the graph,
and the seeds are sampled independently of both. Write $q_j$ for the
probability of threshold $j$. Suppose $q_1=(1-c/d)/d$, $q_2\ge q_*>0$
for fixed $c,q_*>0$, and $n^{1/9}\ll d\ll n^{1/7}$. The threshold law
may vary with $n$ and have unbounded support.
Put $a_c=nc^2/[2(q_2-q_1)d^4]$ and $w_q^2=n/(q_2d^3)$.
For each fixed $0<\kappa<q_*$, the conditional probability of reaching
$\lceil\kappa n\rceil$ vertices is approximated by
$\Phi((a-a_c)/(\sqrt c\,w_q))$, where $\Phi$ is the standard normal
distribution function. The maximum absolute error over all integer seed
budgets tends to zero in mean square over graphs and thresholds.

We also derive fixed-margin seed thresholds and terminal counts for independent
edges and for uniform simple graphs with prescribed, nearly regular degrees.
The latter allow independent vertex-specific threshold laws at fixed margins;
for iid thresholds their ignition windows can be Gaussian or Brownian.
We identify a cubic regime with critical seed fraction of order $d^{-3}$
and the local deterministic barrier at each fixed order of cancellation.
\end{abstract}
{\small\tableofcontents\par}
\section{Introduction}\label{sec:intro}

In bootstrap percolation, a vertex becomes active once it has enough
active neighbours to meet its threshold, and it then stays active.
Suppose the graph and all thresholds are known. If we repeat the process
with a fresh uniform set of $a$ seeds, how often does it reach a fixed
fraction of the vertices? In the independent-edge window of
Table~\ref{tab:regimes}, a typical graph with its thresholds fixed has the
same Gaussian ignition profile over all seed budgets as the average over
graphs and thresholds
(Theorem~\ref{thm:er-qc} and Corollary~\ref{cor:er-curve}). A second
result concerns both graph models: when the quadratic response is small
enough for the cubic term to contribute at leading order, we identify the
critical seed fraction, of order $d^{-3}$, and prove passage to a
macroscopic cascade above a fixed relative margin
(Theorem~\ref{thm:cubic-passage}).

Two calculations build on earlier results for thresholds in $\{1,2\}$.
Section~\ref{sec:er-center} extends the independent-edge center expansion
through order $d^{-8}$ in seed-fraction units
\citep[Sec.~6.5]{P1v3} to threshold laws of unbounded support.
Section~\ref{sec:prescribed-windows} extends the prescribed-degree
Gaussian and Brownian laws and their sequential approximation
\citep[Theorems~2.1--2.2 and Corollary~2.3]{FBv1} from half activation
in the binary model to a fixed accessible fraction for general threshold laws.

A single active vertex may start a chain of activations among vertices that
need only one active neighbour. Suppose that on average this chain dies
out, but only just. Several such chains may then meet at a vertex that needs
two active neighbours, starting another round of growth. How many initial
vertices make this reinforcement likely? Two graphs with the same mean
degree and the same proportions of threshold types can give different
answers. Even with the graph law specified, one must decide what counts as
success. A cascade that reaches nearly every vertex of threshold two may
leave a positive fraction of the graph inactive.

We consider an independent uniform set of $a$ seeds, where $a$ is fixed
before observing the graph or the thresholds. The graph is either
$G(n,d/n)$ or a uniform simple graph with prescribed degrees
$d_i=d+O(\sqrt d)$ of mean $d\to\infty$. The thresholds can have
unbounded support and their law can vary with $n$. To see the source of the
barrier, let $F(z)$ denote the response to an exposure level $z$ and
$\alpha=a/n$. The response gives the drift function
\[
 h_\alpha(z)=\alpha+(1-\alpha)F(z)-z.
\]
In the prescribed graph, $z$ is the probability that an original half-edge
clock has rung. After averaging over the seeds, clocks and thresholds, the
deterministic queue reference equals $nd(1-z)h_\alpha(z)$. In the
independent-edge graph the exact normalized mean queue at integer time $t$
is $\alpha+(1-\alpha)Q_n(t)-t/n$, where $Q_n(t)$ is the probability of
reaching threshold in $t$ Bernoulli trials. At $z=t/n$, $h_\alpha(z)$
uses the local Poisson approximation to this finite-binomial response. In the
quadratic regimes of Sections~\ref{sec:fixed-margin}
and~\ref{sec:prescribed-windows}, consider the case $b=1-F'(0)>0$ and $k_2=F''(0)>0$.
On the scale $z=O(b/k_2)$ the higher-order Taylor terms are negligible.
The quadratic drift $\alpha-bz+k_2z^2/2$ then predicts a minimum near
$z=b/k_2$ and a critical seed fraction near $b^2/(2k_2)$. The small
deficit is particularly sensitive to size bias: even on a regular graph
the incoming half-edge removes one possible forward neighbour.

This calculation predicts a leading budget. The stochastic questions
require the queue along a path, its first zero, and control of the process
after the minimum. Table~\ref{tab:regimes} gives the degree ranges and the
observables separately. In its quadratic rows the mass of threshold two
is bounded below. A \emph{fixed margin} means that $a$ differs from the
leading budget by at least a fixed positive fraction of it. A
\emph{window} describes the success probability at seed deviations
comparable with random fluctuations. The prescribed-graph windows permit
the slope deficit to approach zero faster than $1/d$. In the
independent-edge window the deficit has the specified value $c/d$.

\begin{table}[htbp]
\centering\small
\caption{Ranges and observables. Here $T_a$ is terminal size, $\kappa$ is
a fixed accessible fraction, $k_2$ is the quadratic response, and
$\lambda=b(n/k_2)^{1/3}$.
The theorems give the coefficient and endpoint hypotheses for each row.}
\label{tab:regimes}
\begin{tabularx}{\linewidth}{@{}>{\raggedright\arraybackslash}p{.19\linewidth}
 >{\raggedright\arraybackslash}p{.265\linewidth}
 >{\raggedright\arraybackslash}X@{}}
\toprule
Graph and regime & Size or deficit condition & Observable\\
\midrule
Independent edges, quadratic & $d^5/n\to0$ &
Fixed margins about $nb^2/(2k_2)$; exact grid center $C_n$ and one-time variance (Theorems~\ref{thm:fm-er} and \ref{thm:er-center}).\\
Prescribed degrees, quadratic & $d=o(n^{1/7})$, $b\asymp d^{-1}>0$ &
Fixed margins and endpoint counts, also for specified vertex-dependent laws (Theorems~\ref{thm:fm-p} and \ref{thm:typed}).\\
Independent edges, Gaussian & $n^{1/9}\ll d\ll n^{1/7}$ &
Gaussian ignition profile for a fixed accessible target, uniform over seed budgets on the sampled environment (Corollary~\ref{cor:er-curve}).\\
Prescribed degrees, Gaussian & $b>0$, $nb^3/k_2\to\infty$ &
Uniform absolute error for $\Pr(T_a\ge\lceil\kappa n\rceil)$ about the exact center (Theorem~\ref{thm:p-gaussian}).\\
Prescribed degrees, Brownian & $d^4/n\to0$, $\lambda\to\ell\in\mathbb R$ &
Parabolic Brownian survival; for bounded $|\lambda|$ the extreme seed scales give limits zero and one (Theorem~\ref{thm:p-brownian}).\\
Prescribed degrees, sequential & $d^4/n\to0$, $\lambda\ge-L_0$ for fixed $L_0$ &
Uniform approximation across seed sizes, including the Gaussian regime $\lambda\to+\infty$ (Corollary~\ref{cor:p-sequential}).\\
Either graph, cubic & $d^5/n\to0$ for independent edges, $d=o(n^{1/7})$ for prescribed degrees &
Fixed margins at seed fraction of order $d^{-3}$ and endpoint counts (Theorems~\ref{thm:cubic-fold} and \ref{thm:cubic-passage}).\\
\bottomrule
\end{tabularx}
\end{table}

\paragraph{Relation to earlier work.}
Baxter, Dorogovtsev, Goltsev and Mendes already distinguish the
edge and vertex response equations for a distribution of activation
thresholds. Their seed mass is placed at threshold zero
\citep[Sec.~VI, (23)--(24)]{Baxter10}. Amini, Bayraktar and Chakraborty
prove a central limit theorem for the final size of a diffusion on
a configuration model. Condition~1.1 of their preprint includes a limiting
joint law and $\sum_i A^{d_i}=O(n)$ for every fixed $A>1$ \citep{ABCv2}.
Here $n^{-1}\sum_i A^{d_i}\ge A^{d-C\sqrt d}\to\infty$.
Our window estimates concern the probability of crossing a bottleneck as
the exact seed budget varies. In the fractional-threshold
model, Meador-Woodruff and Ghoshal analyze vulnerable branching from
infinitesimal seeds and the effects of degree and threshold heterogeneity at
large connectivity \citep{MWG26}.

For mixed thresholds, Ballen and Guha characterize the critical seed
budget by the sign of the minimum expected queue over an early time
interval \citep[Theorem~1]{BG15}.
For a common threshold in $G(n,p)$ the independent-row exploration and
its maximal estimates appear in the work of Janson, {\L}uczak, Turova
and Vallier \citep[Secs.~2 and 7]{JLLV12}. The binary-threshold comparison
for growing degree uses the pairing-clock and mark explorations in
\citep[Secs.~3--4]{P1v2}. Proposition~16 of the revised preprint
\citep[Appendix~C]{P1v3} already gives the leading fixed-margin seed
budgets in both graph models for a common threshold law with a fixed
upper bound on its support. Section~\ref{sec:fixed-margin} allows
unbounded support and counts the vertices reached even when a positive
fraction remains inactive. Its prescribed-degree result also allows
independent vertex-specific threshold laws. With mass above threshold
two, even half activation can be inaccessible. To determine which targets
can be reached, we count activations at an exposure attained by the
stopped exploration.

Cancellation of nonlinear response coefficients also occurs in heterogeneous
core percolation. Cellai, Lawlor, Dawson and Gleeson exhibit a tricritical
point in the $(2,3)$ mixture and analyze a wider class of mixtures
\citep{Cellai11,Cellai13}. Parisi and Sellitto analyze recursive pruning at
large connectivity with thresholds growing in proportion to connectivity
\citep{PSv2}. \citet{DiMuro19} establish the correspondence between
heterogeneous bootstrap and $k$-core percolation under complementary
thresholds. For a nonseed of degree $j$ and activation threshold $r$,
having fewer than $r$ active neighbours is equivalent to having at least
$j-r+1$ inactive neighbours. Here the control
parameter is the number of seeds: the local cubic calculation is paired
with a finite-graph passage estimate and an explicit terminal event.

\paragraph{Organization.}
Sections~\ref{sec:model} and~\ref{sec:fixed-margin} introduce the two
graph models and locate the quadratic seed barrier at fixed relative
margins. For $G(n,d/n)$, Section~\ref{sec:er-center} determines the center
to the precision needed in Section~\ref{sec:er-window-qc}, where we
first average over the graph and then hold it fixed. The second argument
uses the edge estimates in Appendix~\ref{sec:all-parent-energy}.
Section~\ref{sec:prescribed-windows} returns to the prescribed-degree
exploration: the fluctuations at a single time determine its Gaussian
window, while a whole Brownian path determines the transition when the
slope deficit is smaller. Section~\ref{sec:cubic} treats cancellation of
the quadratic term in both models. Section~\ref{sec:scope} gives the
additional conditions for half, almost-full and full activation.

\section{Graph laws, response functions and events}\label{sec:model}

Let $[n]=\{1,\ldots,n\}$. For a simple graph $G$ on $[n]$, denote its
neighbourhoods by $N_G(i)$. Given thresholds $R_i$ and a seed set $S$,
put $A_0=S$ and
\[
 A_{j+1}=A_j\cup\{i:|N_G(i)\cap A_j|\ge R_i\},\qquad
 T_a=\left|\bigcup_{j\ge0}A_j\right|,\quad |S|=a.
\]
The increasing sequence stabilizes within $n$ additions. Its limit is the
least set containing $S$ which is closed under this activation rule.
Consequently one may add eligible vertices one at a time in any order,
provided every eligible vertex is eventually processed.

\paragraph{The two graph laws.}
In the independent-edge graph, denoted by E, distinct unordered vertex
pairs are present independently with probability $p=d/n$. The parameter
$d=np$ differs from the mean degree of one vertex by $p$. In the
prescribed-degree graph, denoted by P, fix a graphical sequence
$(d_i)_{i\le n}$ of nonnegative integers with even sum $M=nd$ and
\[
 d=\frac1n\sum_i d_i\longrightarrow\infty,\qquad
 \max_i|d_i-d|\le C\sqrt d
\]
for a fixed $C$. Sample uniformly from the labelled simple graphs with
these degrees. The mean $d$ can be nonintegral. Write $D$ for the degree
of a vertex chosen uniformly from this deterministic list, and
$v=\Var(D)/d$. Thus $\E$ applied to a function of $D$ denotes an
empirical average. Write $(j)_r=j(j-1)\cdots(j-r+1)$ and $(j)_0=1$.

\paragraph{Seeds and labels.}
In both models $S$ is uniform among the $\binom na$ subsets of size $a$
and independent of everything else. Except in Theorem~\ref{thm:typed},
the labels $(R_i)$ are independent copies of an almost surely finite
positive integer $R$, independent of $G$. Put $q_j=\Pr(R=j)$ and
$g(j)=\Pr(R\le j)$, $j\ge0$. The law, including its support, can depend on
$n$. Labels larger than the degree are permitted: such a vertex activates
only when seeded. Throughout the nondegenerate iid results we assume, for
fixed $c,q_*>0$,
\begin{equation}\label{eq:model-quadratic}
 q_1=(1-c/d)/d,\qquad q_2\ge q_*.
\end{equation}
In the prescribed fixed-margin result the extra assumption
$c+1-v\ge c_0>0$ ensures that a positive deficit of order $1/d$ survives
size bias. The prescribed window results use the actual signed deficit
and impose their own conditions on it. Theorem~\ref{thm:typed} allows
different independent laws at prescribed vertices. The cubic results
replace \eqref{eq:model-quadratic} by assumptions on derivatives and,
for stochastic passage, $q_3\ge q_*$.

\paragraph{Exposure and residuals.}
Conditional on sampling vertex $i$, draw the auxiliary mark count with
the indicated binomial or Poisson law, independently of $R_i$. For a
vertex-dependent threshold law, mixing over $i$ can make the mark count
and threshold dependent. In the iid case, for $0\le z<1$, set
\begin{align}
 F_E(z)&=\E g(\Poi(dz)),&
 F_P(z)&=\frac1d\E\big[D\,g(\Bin(D-1,z))\big],\label{eq:model-F}\\
 Q_n(t)&=\E g(\Bin(t,d/n)),&
 t&\in\{0,\ldots,n\}.\label{eq:model-Q}
\end{align}
In \eqref{eq:model-F} the binomial is drawn conditionally on $D$, and a
term of weight zero contributes zero. Following a half-edge samples the
endpoint with weight $d_i/M$; one incident edge has already been
reserved. These are the two sources of the factors $D$ and $D-1$ in
$F_P$. With different threshold laws the response averages
$\Pr(\Bin(d_i-1,z)\ge R_i\mid i)$ with the same half-edge weights.
The residual averages failures with uniform vertex weights:
\begin{equation}\label{eq:model-residual}
 \eta_E(z)=\Pr\{\Bin(\lfloor nz\rfloor,d/n)<R\},\qquad
 \eta_P(z)=\frac1n\sum_i\Pr\{\Bin(d_i,z)<R_i\}.
\end{equation}
In E, $t$ counts vertices used to send marks. In P, if $u$ denotes
physical pairing time for rate-one half-edge clocks, $z=1-e^{-u}$
is a probability. The service rank used for the component exploration
in Theorem~\ref{thm:er-qc} counts vertices in a third exploration.
A relation between its rank and a physical deadline is proved there.

\paragraph{The deterministic drift.}
For either response $F$ in \eqref{eq:model-F}, define
\begin{equation}\label{eq:model-barrier}
 b=1-F'(0),\qquad k_2=F''(0),\qquad
 H(z)=\frac{z-F(z)}{1-F(z)},\qquad
 h_\alpha(z)=(1-F(z))(\alpha-H(z)).
\end{equation}
The denominator is positive on the intervals in use since there is a
positive probability of zero hits. For a fixed
$0<\beta<\min(q_*,1/2)$ the restricted deterministic barrier is
$\alpha_\beta=\max_{[0,\beta]}H$. A vertex response at this $\beta$ can be
used for a terminal conclusion once passage to $\beta$ has been proved.
In the discrete E exploration the exact local center $C_n$ of
Theorem~\ref{thm:er-center} is measured in seeds; $A=b^2/(2k_2)$ and
$\alpha_\beta$ are fractions.

For example, the leading quadratic coefficients in \eqref{eq:model-quadratic}
are obtained by exposing just one or two additional marks. Writing
$\Delta g(j)=g(j+1)-g(j)$, differentiation of the binomial mass yields
\[
 \frac{d}{dz}\E g(\Bin(m,z))=m\E\Delta g(\Bin(m-1,z)).
\]
The same identity for a Poisson variable has prefactor $d$ and the
argument $\Poi(dz)$ on the right. It follows by differentiating the
absolutely convergent series, justified by $0\le g\le1$. Iteration at zero
uses $\Delta g(0)=q_1$ and $\Delta^2g(0)=q_2-q_1$; hence
\begin{align}
 b_E&=c/d,& k_{2,E}&=d^2(q_2-q_1),\notag\\
 b_P&=(c+1-v)/d+c(v-1)/d^2,&
 k_{2,P}&=(q_2-q_1)\E(D)_3/d.\label{eq:model-coeff}
\end{align}
Indeed $\E(D)_2/d=d+v-1$, which gives the second deficit exactly.
Near the bottleneck the term $-bz$ is then balanced by $k_2z^2/2$.
In the cubic regime $db$ remains positive and bounded away from zero,
$F''(0)/d$ stays bounded with either sign and $F'''(0)/d^3$ stays
positive and bounded away from zero. At $z\asymp d^{-2}$ the terms
$-bz$, $F''(0)z^2/2$ and $F'''(0)z^3/6$ can now all contribute to a
seed fraction of order $d^{-3}$.

\paragraph{Probability conventions.}
For $0<\kappa<q_*$ write $\mathcal I_a(\kappa)=
\{T_a\ge\lceil\kappa n\rceil\}$. Probabilities average the graph,
thresholds and seeds unless a conditioning field is displayed.
$\Pr_S(\mathcal I_a(\kappa)\mid G,(R_i))$ resamples just $S$.
An assertion uniform over seed sizes bounds the supremum of errors in
these probabilities over deterministic integers $0\le a\le n$. An
assertion at fixed $x$ holds along each prescribed sequence with that
limiting coordinate. Write $f\ll g$ for $f/g\to0$ and $f\asymp g$
for two-sided bounds by positive constants. Limits are as
$n\to\infty$. Denote by $\Phi$ the standard normal distribution
function and by $B$ a standard Brownian motion.

\subsection{Two estimates for the underlying graphs}

The following inputs concern the graph alone. The first is needed both
before and partway through a pairing exploration. The second applies on the
random set of threshold-one vertices, after its size is specified.

\begin{lemma}[Simplicity probability]\label{lem:model-simple}
Suppose a residual degree list $(r_i)$ has even sum $L$, maximum
$\Delta\ge1$, and $\Delta^3=o(L)$. Put $\nu=\sum_i(r_i)_2/L$. For a
uniform pairing of the $L$ ends,
\[
 \log\Pr(\text{simple})=-\nu/2-\nu^2/4+O(\Delta^4/L).
\]
In particular the initial list in P has simplicity probability at least
$\exp(-C_s d^2)$ in the stochastic prescribed-graph results of
Sections~\ref{sec:fixed-margin}, \ref{sec:prescribed-windows} and \ref{sec:cubic}.
\end{lemma}
\begin{proof}
Apply \citet[Lemma~5.1, p.~379]{McKW91} with $M=L$ and
$k_{\max}=\Delta$, deleting isolated vertices. In their expansion
$M_j=\sum_i(r_i)_j\le L\Delta^{j-1}$. Hence the terms of orders
$M_2^4/L^5$, $M_2^2M_3/L^4$ and $M_3^2/L^3$ are each
$O(\Delta^4/L)$, as is the error $O(\Delta^3/L)$. The first two terms give
the formula. For the initial list $L=nd$, $\nu=d-1+v=O(d)$ and
$\Delta=O(d)$. In the terminal theorems of
Sections~\ref{sec:fixed-margin}, \ref{sec:prescribed-windows} and
\ref{sec:cubic}, we have $d=o(n^{1/4})$:
in the Gaussian case $nb^3/k_2\le Cn/d^5$ must diverge.
Thus $\Delta^3/L=O(d^2/n)=o(1)$. After $m=o(n/d)$ pairs
have been exposed, $L=nd-2m\sim nd$ and the same bound holds for the
maximum residual degree. The logarithmic error then remains $O(d^3/n)$.
This application permits loops and repeated edges in the underlying
pairing; the event whose probability is evaluated excludes both.
The early-history comparison in Lemma~\ref{lem:pw-transfer} uses its own
assumption $d^3/n\to0$.
\end{proof}

\begin{lemma}[Moments of the threshold-one components]\label{lem:model-components}
In E let $M_1=|\{i:R_i=1\}|$ and let $S_j$ be the sum of $j$th powers
of the sizes of all components of the subgraph on these vertices.
Suppose \eqref{eq:model-quadratic} and $n^{1/9}\ll d\ll n^{1/7}$ hold.
Uniformly conditional on $M_1=m$ such that
$\delta=1-mp\asymp d^{-1}>0$ (with fixed comparison constants),
\begin{align*}
 \E(S_2\mid m)&=m/\delta+O(d^4),&
 \Var(S_2\mid m)&=O(nd^4),\\
 \E(S_3\mid m)&=m\delta^{-3}[1+O(d^4/n)],&
 \Var(S_3\mid m)&=O(nd^8).
\end{align*}
For each fixed $j\ge2$, $\E(S_j\mid m)=O_j(nd^{2j-4})$.
Moreover, for each fixed $A>0$ the largest component has at most
$C_A d^2\log n$ vertices except with conditional probability $O(n^{-A})$.
In particular $S_2/n\to 1/c$ and $S_3/(nd^2)\to1/c^3$ in probability.
\end{lemma}
\begin{proof}
Conditional on the vertex labels, the induced graph has the law $G(m,p)$.
Here $m\sim n/d$ and $m\delta^3\asymp n/d^4\to\infty$.
Theorem~1.1 of \citet{JL08}, with susceptibility $\chi=S_2/m$,
gives $\E S_2=m/\delta+O(\delta^{-4})$ and
$\Var(S_2)=O(m\delta^{-5})$. For Theorems~3.4 and 4.1 of the same
preprint the time parameter is $t=-\log(1-p)$, so that the probability
of an edge is $1-e^{-t}$. Since $m(t-p)=O(mp^2)=O(d/n)$, we have
$1-mt=\delta[1+O(d^2/n)]>0$, and in particular $t<1/m$.
Theorem~3.4 gives mean $m(1-mt)^{-3}$ for $S_3$ up to relative
error $O([m(1-mt)^3]^{-1})=O(d^4/n)$. Its general moment estimate
is $O_j(m(1-mt)^{-(2j-3)})$. Theorem~4.1 gives
$\Var(S_3)=O(m(1-mt)^{-9})$. Substitution yields the displayed bounds.

For the size bound, explore the component of a given vertex in
breadth-first order. At each step the number of new vertices is dominated
by an independent $\Bin(m,p)$ variable, by filling the untested positions
with independent coins. If exploration is still possible after $k$ steps,
then the sum of the first $k$ such variables is at least $k$. The sum has
mean $k(1-\delta)$, so Bernstein's inequality bounds this probability by
$\exp(-c_1k\delta^2)$. Take $k=\lfloor C_A d^2\log n\rfloor$ and sum over
the at most $n$ starting vertices. Finally $M_1\sim\Bin(n,q_1)$, and
$d(1-M_1p)=c+O_P(\sqrt{d^3/n})$. Chebyshev's inequality conditionally
on the resulting band, and then averaging over $M_1$, proves the two
convergences in probability.
\end{proof}

\section{Fixed margins at the quadratic barrier}\label{sec:fixed-margin}

The exploration has two scales near extinction. An exposure fraction of
order $d^{-3}$ produces a deficit of order $d^{-4}$ in the normalized
exploration drift. The initial seeds must cover that deficit. Immediately beyond the minimum, the drift bound uses thresholds one and
two. From exposure $\varepsilon/d$ up to the fixed target $\beta$,
vertices of threshold two alone give the required positive drift. The threshold distribution
above two then determines how many vertices may still be inactive.

\subsection{Seed budgets and endpoint counts}

Throughout this section $d\to\infty$. Seeds form a uniform set $A_0$ of
deterministic size $a$, independent of the graph and all thresholds.
Thresholds are positive integer valued, almost surely finite, and their
laws may vary with $n$. Fix $0<\gamma<1$ and
$0<\beta<\min(q_*,1/2)$. To describe the two terminal counts, let
$B_i(\beta)$ have the binomial law
\[
 \operatorname{Bin}(\lfloor\beta n\rfloor,d/n)
 \quad\hbox{in }G(n,d/n),\qquad
 \operatorname{Bin}(d_i,\beta)
 \quad\hbox{in the prescribed-degree model}.
\]
Use independent auxiliary binomials and take them independent of the
thresholds. Write $q_{r,i}=\Pr(R_i=r)$ and
\begin{equation}\label{eq:fm-endmeans}
 \eta(\beta)=\frac1n\sum_i\Pr(B_i(\beta)<R_i),\qquad
 \theta_2(\beta)=\frac1n\sum_i q_{2,i}\Pr(B_i(\beta)\ge2).
\end{equation}
For iid thresholds, $\theta_2=q_2(1-\delta)$, where
$\delta=n^{-1}\sum_i\Pr(B_i(\beta)<2)$. Let $T_{a,j}$ count the vertices of threshold $j$ in the final active set.
The two bounds we shall prove
jointly above the barrier are
\begin{equation}\label{eq:fm-terminal}
 n-T_a\le n\eta(\beta)+n^{2/3},\qquad
 T_a\ge T_{a,2}\ge n\theta_2(\beta)-n^{2/3}.
\end{equation}

\begin{theorem}[Independent edges]\label{thm:fm-er}
Let $G\sim G(n,d/n)$ with $d^5/n\to0$. Let the thresholds be iid,
independent of $G$, with $q_1=(1-c/d)/d$, fixed $c>0$, and $q_2\ge q_*>0$.
Put
\[
 A=\frac{c^2}{2(q_2-q_1)d^4}.
\]
There are constants $B,C_0>0$ such that for $a\le(1-\gamma)nA$,
we have $T_a\le Bn/d^3$ except with
probability at most $C_0d^5/n$. For $a\ge(1+\gamma)nA$,
\eqref{eq:fm-terminal} holds except with probability at most
$C_0d^5/n+2\exp(-2n^{1/3})$.
\end{theorem}

For the prescribed model, fix a graphical list of degrees of even sum
$M=nd$ and exact mean $d$, with $\max_i|d_i-d|\le C\sqrt d$ for
fixed $C$. The graph is uniform among simple graphs on the labelled
vertices with this list. Let $D$ be the degree of a uniform label.
For constants $B,C_s,C_p,c_p,c_v>0$ put
\begin{align}
 p_{\rm pass}&=C_p(1+d^2)(1+\log d)\exp(-c_p n/d^5),\nonumber\\
 p_-&=e^{C_sd^2}\{p_{\rm pass}+e^{-c_v n/d^3}\},\qquad
 p_+=e^{C_sd^2}\{p_{\rm pass}+2e^{-2n^{1/3}}\}.
 \label{eq:fm-p-errors}
\end{align}

\begin{theorem}[Prescribed degrees]\label{thm:fm-p}
Suppose $d=o(n^{1/7})$ for the prescribed simple graph above.
Let the thresholds be iid, independent of the graph, with
$q_1=(1-c/d)/d$, fixed $c>0$, and $q_2\ge q_*>0$. Put
$v=\operatorname{Var}(D)/d$ and suppose $c+1-v\ge\xi>0$ eventually.
Define
\begin{equation}\label{eq:fm-prescribed-coeff}
 b=\frac{c+1-v}{d}+\frac{c(v-1)}{d^2},\qquad
 k_2=(q_2-q_1)\frac{\mathbb E(D)_3}{d},\qquad A=\frac{b^2}{2k_2}.
\end{equation}
There are constants as in \eqref{eq:fm-p-errors} such that for
$a\le(1-\gamma)nA$, $T_a\le Bn/d^3$ with failure probability at most $p_-$. For $a\ge(1+\gamma)nA$, \eqref{eq:fm-terminal} holds with
failure probability at most $p_+$. In particular the regular case has
$b=(c+1)/d-c/d^2$ and $k_2=(q_2-q_1)(d-1)(d-2)$.
\end{theorem}

\begin{theorem}[Vertex-dependent thresholds]\label{thm:typed}
Use the same prescribed degree assumptions, including $d=o(n^{1/7})$,
but give vertices independent thresholds of deterministic, possibly
different laws, independent of the graph. Suppose $q_{1,i}\le C_1/d$
for every $i$, $\bar q_2=n^{-1}\sum_iq_{2,i}\ge q_*>0$, and
\begin{equation}\label{eq:fm-weighted}
 b=1-\frac1{nd}\sum_i(d_i)_2q_{1,i}\asymp d^{-1},\qquad
 k_2=\frac1{nd}\sum_i(d_i)_3(q_{2,i}-q_{1,i})\asymp d^2 .
\end{equation}
Here both comparisons have fixed positive lower and upper constants.
With $A=b^2/(2k_2)$ the two assertions of Theorem~\ref{thm:fm-p}
hold with the vertex averages \eqref{eq:fm-endmeans}. Moreover
$\theta_2(\beta)\ge\bar q_2-O_\beta((1+d)e^{-c_\beta d})$ for some
$c_\beta>0$.
\end{theorem}

All three theorems concern each deterministic sequence of seed sizes.
The constants depend only on the fixed hypotheses, including the bounds
implicit in \eqref{eq:fm-weighted} where applicable. There is no
moment bound on $R_i$. The estimates in \eqref{eq:fm-p-errors} vanish
since $n/d^7\to\infty$ and $d^2=o(n^{1/3})$.

\subsection{The response and its minimum}

Set $g_i(j)=\Pr(R_i\le j)$, and write $g$ for the common distribution
function in the independent-edge model. For an exposure probability $z$
in the prescribed model, a uniformly chosen end belongs to vertex $i$
with probability $d_i/M$. Omitting that end leaves $d_i-1$ potential
marks. The two responses are therefore
\[
 F_P(z)=\frac1M\sum_i d_i\,\mathbb E g_i(\operatorname{Bin}(d_i-1,z)),
 \qquad
 F_E(z)=\mathbb E g(\operatorname{Poi}(dz)).
\]
The finite independent-edge exploration will use its exact binomial
response before comparison with $F_E$. Write $F$ for the applicable
response and $h_\alpha(z)=\alpha+(1-\alpha)F(z)-z$.

For $\Delta g(j)=g(j+1)-g(j)$, direct differentiation of the binomial
probabilities gives
\[
 \frac{d^m}{dz^m}\mathbb E g_i(\operatorname{Bin}(j,z))
   =(j)_m\mathbb E\Delta^m g_i(\operatorname{Bin}(j-m,z)),
 \qquad 0\le m\le j .
\]
Indeed one derivative shifts one trial from the binomial coefficient
to a forward difference, and iteration proves the display. Higher
derivatives vanish. For the Poisson response termwise differentiation
gives $d^m\mathbb E\Delta^m g(\operatorname{Poi}(dz))$.
Here $\Delta g_i(0)=q_{1,i}$ and $\Delta^2 g_i(0)=q_{2,i}-q_{1,i}$.
Thus $1-F'(0)=b$ and $F''(0)=k_2$ as in \eqref{eq:fm-weighted}, and in
the independent-edge model $b=c/d$, $k_2=(q_2-q_1)d^2$.
For iid prescribed thresholds $\mathbb E(D)_2/d=d-1+v$ gives
\eqref{eq:fm-prescribed-coeff}. Expanding $(D)_3$ about $d$, using
$\mathbb E(D-d)=0$ and $|D-d|\le C\sqrt d$, yields
$\mathbb E(D)_3/d=d^2(1+O(d^{-1}))$.
In particular the leading equivalent for the prescribed iid seed
fraction is $(c+1-v)^2/(2q_2d^4)$, with relative error $O(d^{-1})$.

For either model, $|\Delta^3g_i|\le8$ gives $|F'''|\le C' d^3$ uniformly.
Choose a fixed $\varepsilon>0$ so that $F''\ge k_2/2$ on
$[0,\varepsilon/d]$. Put $z_*=b/k_2\asymp d^{-3}$ and take reference
seed sizes
\begin{equation}\label{eq:fm-reference}
 a_-=\lfloor(1-\gamma/2)nA\rfloor,\qquad
 a_+=\lceil(1+\gamma/2)nA\rceil,\qquad \alpha_\pm=a_\pm/n .
\end{equation}
Since $nA\to\infty$, rounding changes the fraction by $o(A)$. For fixed
$L$ and $0\le z\le L/d^3$, Taylor expansion gives
\[
 h_\alpha(z)=\alpha-A+\frac{k_2}{2}(z-z_*)^2+
                O(d^3z^3+\alpha F(z)).
\]
At the reference sizes the error is $O(d^{-6})=o(A)$. Hence the upper
reference drift is at least a fixed positive multiple of $d^{-4}$
on this interval, and the lower reference drift at $z_*$ is at most a
negative multiple of $d^{-4}$. Choose $L$ sufficiently large that
$-bz+k_2z^2/4\ge k_2z^2/8$ for $z\ge L/d^3$. Integrating the lower
bound for $F''$ shows $h_\alpha(z)\ge F(z)-z\ge k_2z^2/8$ on
$[L/d^3,\varepsilon/d]$.

On the remaining interval, the half-edge mean of $q_{2,i}$ differs
from $\bar q_2$ by at most $C/\sqrt d$. At $z=\varepsilon/d$, the
chance of at least two marks converges uniformly in $i$ to
$1-(1+\varepsilon)e^{-\varepsilon}$ for $\operatorname{Bin}(d_i-1,z)$,
and equals this expression for $\operatorname{Poi}(dz)$. Thus
$F(\varepsilon/d)\ge a_\varepsilon>0$ eventually. By increasing a fixed
$K$ we similarly obtain $F(K/d)\ge(q_*+\beta)/2$. Monotonicity now gives
a fixed positive lower bound for $F-z$ first on $[\varepsilon/d,K/d]$
and then on $[K/d,\beta]$. Only the mass at threshold two was used.

This also locates the deterministic maximum on the accessible interval.
For $H_0(z)=(z-F(z))/(1-F(z))$ the sign of $H_0'$ is that of
$J=1-F-(1-z)F'$, with $J(0)=b$ and $J'=-(1-z)F''$. On $[0,L/d^3]$,
$J=b-k_2z+O(d^3z^2)$, and its derivative is strictly negative.
Its unique zero is $z_*(1+O(d^{-2}))$. The Taylor expansion there gives
$H_0=A(1+O(d^{-2}))$, and $H_0<0$ on $[L/d^3,\beta]$. This precision
accounts for the fixed margins, while exact window centers require
finer estimates.

\subsection{Independent edge marks}

\begin{lemma}[Mark array and extinction]\label{lem:fm-marks}
In $G(n,p)$ with iid thresholds independent of the graph, let
$\xi_{i,s}$ be independent Bernoulli$(p)$ variables independent of
thresholds and seeds, and put $M_i(t)=\sum_{s=1}^t\xi_{i,s}$,
$Q_n(t)=\Pr(\operatorname{Bin}(t,p)\ge R)$. Define
\[
 S(t)=\sum_{i\notin A_0}\mathbf{1}_{\{M_i(t)\ge R_i\}},
 \qquad L(t)=a+S(t)-t .
\]
The graph and array can be coupled so that $T_a=\min\{t\ge0:L(t)\le0\}$
and $L(T_a)=0$. At deterministic $t$, conditional on the seed labels,
$S(t)$ has law $\operatorname{Bin}(n-a,Q_n(t))$.
\end{lemma}

\begin{proof}
Use one active, unused vertex at each step, chosen from the information
revealed so far. When vertex $v$ is used at step $s$, reveal its edges
to the currently inactive vertices $i$ using their bits $\xi_{i,s}$.
Each corresponding unordered pair is fresh: $v$ was unused, while $i$
has never been used. The conditional edge law is therefore the product
Bernoulli law. Fresh auxiliary bits fill the other entries at step $s$.
One may complete every unexamined graph edge independently when the
exploration stops. Until a vertex first activates, its row counts its
actual marks, and subsequent marks cannot reverse a threshold crossing.
Thus $a+S(t)$ is the active count through stopping and $L(t)$ the
unused active count. Each step decreases $L$ by at most one and $L(n)\le0$;
at its first zero every active vertex has been used and the explored set
is closed. Each activation was justified by previously active neighbors,
so this set is the bootstrap closure. The array continues independently
as a latent construction. Row independence at a deterministic $t$ gives
the claimed law. This construction follows the exploration of
\cite[Secs.~3--4]{P1v2}.
\end{proof}

\begin{proof}[Proof of Theorem~\ref{thm:fm-er}]
Take $p=d/n$ and set $z=t/n$. Coupling each Bernoulli mark to a
Poisson$(p)$ variable with mismatch probability at most $p^2$
(their total variation distance is $p(1-e^{-p})$) gives
$|Q_n(t)-F_E(z)|\le tp^2$. Thus the mean queue differs from
$nh_\alpha(z)$ by at most $d^2z$. A first-moment bound for one mark
and a second factorial-moment bound for two give
\[
 Q_n(t)\le q_1tp+(tp)^2/2\le z+d^2z^2/2 .
\]
For completeness, set $D_t=S(t)-(n-a)Q_n(t)$ and extend the latent
rows indefinitely. The first-hit times of the nonseeds are iid. In
the filtration of their hit indicators, $D_t/(1-Q_n(t))$ is a forward
martingale wherever defined: an unhit row has next-step hazard
$(Q_n(t+1)-Q_n(t))/(1-Q_n(t))$. In the reverse filtration
$D_t/Q_n(t)$ is a reverse martingale since a hit by $t+1$ occurred by
$t$ with conditional probability $Q_n(t)/Q_n(t+1)$. These statements
also follow conditionally on the seed set. For times with $Q_n\le1/2$
apply the $L^2$ maximal probability bound to the forward martingale,
whose second moment is $(n-a)Q_n/(1-Q_n)$. On $Q_n>1/2$ use the reverse
martingale, whose second moment is $(n-a)(1-Q_n)/Q_n$. First take a
finite horizon and then increase it. This gives, with slack constants,
the hitting-time bounds of the type in \cite[Lemmas~7.2--7.3]{JLLV12},
\begin{equation}\label{eq:fm-er-maximal}
 \Pr\{\max_{t\le u}|D_t|>x\}\le16nQ_n(u)/x^2,\qquad
 \Pr\{\sup_t|D_t|>x\}\le8n/x^2 .
\end{equation}
Indeed if $Q_n(u)\le1/2$ the forward estimate costs at most
$2nQ_n(u)/x^2$. If $Q_n(u)>1/2$, use the global estimate. Deterministic
times with $Q_n=0$ or $1$ have $D_t=0$.

Choose a small constant $\rho>0$ compared to the three drift margins.
Up to $Ln/d^3$ use deviation $\rho n/d^4$ in \eqref{eq:fm-er-maximal};
its probability cost is $O(d^5/n)$. On a dyadic interval
$s\le t/n\le \min(2s,\varepsilon/d)$ starting at $s=L/d^3$, take
$x=\rho nd^2s^2$. The cost is at most
\[
 C\{(nd^4s^3)^{-1}+(nd^2s^2)^{-1}\}.
\]
Summing both geometric series gives $O((d^5+d^4)/n)$. For
$\varepsilon/d\le t/n\le\beta$, take $x=\rho n$ in the global inequality,
at cost $O(1/n)$. The deterministic errors $d^2z$ are negligible
compared to these allowances, with ratios $O(d^3/n)$ in the first
two ranges and $O(d^2/n)$ in the last. The nearest integer to $nz_*$
changes the deterministic queue by $O(1)$, since $F_E'$ is bounded
on this early interval. Consequently the lower reference queue is
negative by this test time, forcing $T_{a_-}=O(n/d^3)$. The upper
reference queue stays positive through $\lfloor\beta n\rfloor$.

At this endpoint use all rows, including independent rows for seeds.
The number of rows with $M_i<R_i$ has mean $n\eta$, and the number with
$R_i=2$ and $M_i\ge2$ has mean $n\theta_2$. Each count is a sum of
independent indicators. On passage every ultimately inactive vertex
is in the former count and every vertex in the latter count is active.
One-sided Hoeffding bounds at deviation $n^{2/3}$ cost $e^{-2n^{1/3}}$
each. Intersecting these events with passage gives \eqref{eq:fm-terminal}
at $a_+$. Finally couple the seeds at all sizes as initial segments
of one independent uniform permutation. For large $n$, a lower target
is at most $a_-$ and an upper target at least $a_+$. Monotonicity of
closure under seed inclusion transfers the asserted size bounds.
\end{proof}

\subsection{Exponential clocks for the prescribed graph}

\begin{lemma}[A uniform completed pairing]\label{lem:fm-clocks}
For a fixed degree list with $M=\sum_i d_i=nd$, give all original
half-edges independent rate-one exponential clocks, independent of the
thresholds and the uniform seed set. Suppose the seeds have an incident
half-edge. There is a pairing exploration stopped at time $\tau$ whose
completed pairing is uniform conditional on each threshold and seed
assignment. Write $X_i(u)$ for the number of original clocks at $i$
expiring by time $u$, and put $z=1-e^{-u}$. The variables $X_i(u)$
are independent $\operatorname{Bin}(d_i,z)$ in the unconditioned pairing
construction. With the unreserved-end count $W$ specified below, set
\begin{align}
 H(u)&=\sum_{i\notin A_0}(d_i-X_i(u))\mathbf{1}_{\{X_i(u)<R_i\}},&
 Q(u)&=W(u)-H(u).\label{eq:fm-p-queue}
\end{align}
Then $W(0)=M-1$, each pairing changes $W$ by $-2$, $Q(u)\ge0$ for
$u<\tau$, and $Q(\tau)=-1$. On the simple-graph event the active set
at $\tau$ equals the final bootstrap closure. With $\bar H=\mathbb EH$
and $\alpha=a/n$,
\begin{equation}\label{eq:fm-p-drift}
 \bar H(u)=(1-\alpha)M(1-z)(1-F_P(z)),\qquad
 D_\alpha(u):=Me^{-2u}-\bar H(u)=M(1-z)h_\alpha(z).
\end{equation}
\end{lemma}

\begin{proof}
Reserve an active unpaired end using only information revealed so
far, and pair it with the first ringing unreserved end. Give a mark to
the partner vertex, activating it if it has just reached its threshold.
Reserve the next active end if possible. When there is none, stop
and match all remaining ends uniformly. This is the pairing exploration
of \cite[Sec.~3]{P1v2}. To check its conditional law, fix thresholds
and seeds. Given the physical transcript up to each reservation, the
residual lifetimes of all unreserved ends are independent exponentials.
Their minimum has uniform argmin, independent of the waiting time.
These are exactly the partner probabilities obtained by exposing
the mate of an adaptively chosen end in a uniform pairing. After its
mate is exposed, the remaining pairing in that construction is uniform;
induction, including the uniform completion, proves the assertion.
It follows in particular that conditioning the completed pairing to be
simple preserves the original seed and threshold laws.

Before activation no end of a nonseed has been manually reserved. Its
expired original clocks count precisely its received marks until first
activation. From then on its latent $X_i$ stays at least $R_i$, even
though the future clocks of its manually removed ends need never be
seen by the exploration. This proves that $H$ counts inactive unpaired
ends through $\tau$. On a simple completed graph each mark before
activation represents a distinct active neighbor. All activations are
therefore justified. At $\tau$ all ends of active vertices have been
paired, and every inactive vertex has fewer than its threshold many
active neighbors. Completion pairs inactive ends to one another, so the
active set is closed and equals the bootstrap closure. On a general
pairing the exploration counts incident marks with multiplicity.

After a reservation, $W$ counts all other unpaired ends. At each
pairing remove the partner and the next reservation; at the last
pairing subtract a fictitious reservation for this accounting only.
Thus $W$ drops by two also at $\tau$, where $W=H-1$. Earlier $W-H$
counts unreserved active ends. Finally for $X\sim\operatorname{Bin}(j,z)$
independent of $R_i$, summing
$(j-x)\binom jx=j\binom{j-1}x$ gives
\[
 \mathbb E[(j-X)\mathbf{1}_{\{X<R_i\}}]
   =j(1-z)\Pr(\operatorname{Bin}(j-1,z)<R_i).
\]
Averaging over the uniform seed labels yields \eqref{eq:fm-p-drift}.
This last mean includes seed randomness even for a nonconstant degree
or threshold list.
\end{proof}

\begin{lemma}[Stopped queue concentration]\label{lem:fm-concentration}
Before conditioning on simplicity, write $\Delta_*=\max_i d_i$.
For independent threshold laws let
\[
 V(z)=\min\left\{n\Delta_*^2,\,
 \sum_i\left[q_{1,i}d_i^3z+d_iz+d_i^4z^2/2\right]\right\}.
\]
Fix $0\le l\le r\le U_\beta=-\log(1-\beta)$, $e\ge1$, and put
$N=\lceil4(r-l)n\Delta_*^2/e\rceil+1$, $z_r=1-e^{-r}$.
Except on an event of probability at most
\begin{align}
 &2\exp\left\{-\frac{e^2}{2(4e^{4r}Mr+2e^{2r}e/3)}\right\}\nonumber\\
 &\quad +2N\left[\exp\left\{-\frac{e^2}{2(V(z_r)+\Delta_*e/3)}\right\}
            +\exp\left\{-\frac{e^2}{2a\Delta_*^2}\right\}\right],
 \label{eq:fm-grid}
\end{align}
one has $|Q-D_\alpha|\le4e+1$ throughout $[l,r]\cap[0,\tau]$.
For $a=n$ the seed-error term vanishes.
\end{lemma}

\begin{proof}
For one vertex of degree $j$, write $X=X_i(u)$ and
$Y=(j-X)\mathbf{1}_{\{X<R_i\}}$. Lowering $R_i$ to $R'_i=\min(R_i,2)$
can only increase the loss $j-Y$. With $R'_i$ the loss is
$j\mathbf{1}_{\{X\ge R'_i\}}+\mathbf{1}_{\{R'_i=2,X=1\}}$. The two terms have
disjoint support; applying the factorial-moment bounds for $X$ gives
\[
 \operatorname{Var}Y\le\mathbb E(j-Y)^2\le q_{1,i}j^3z+jz+j^4z^2/2 .
\]
Conditional on the seed labels, the remaining vertex terms are
independent, take values in $[0,\Delta_*]$, and have summed variance
at most $V(z)$. Under the hypotheses of Theorem~\ref{thm:typed} this
is at most $\min\{C'n(d^2z+d^4z^2),n\Delta_*^2\}$. This argument uses
the truncated threshold solely to bound a variance.

Write $g_i^0(u)=\mathbb E Y_i(u)$ and
$m_{A_0}(u)=\sum_{i\notin A_0}g_i^0(u)$. Reveal the $a<n$ seeds in
random order. If label $I_j$ is drawn at step $j$ and $\bar g_{j-1}$
is the mean of the labels remaining before the draw, the Doob increment
for the sampled sum is
\[
 \frac{n-a}{n-j}\left(g^0_{I_j}(u)-\bar g_{j-1}\right).
\]
Indeed the conditional expectation consists of the values already
sampled plus $a-j$ times the new remaining mean. The increment has
absolute value at most $\Delta_*$, and the complement sum has its
negative. Azuma's inequality gives
$\Pr(|m_{A_0}(u)-\bar H(u)|>e)\le2\exp(-e^2/(2a\Delta_*^2))$.
For $a=n$ the discrepancy vanishes.

In the physical filtration keep the future clocks of reserved ends
unobserved. If $J(u)$ counts actual pairings up to $u\wedge\tau$, its
compensator is $\int_0^{u\wedge\tau}W(s-)\,ds$. Integration by parts gives
\begin{align*}
 Z(u)&=e^{2(u\wedge\tau)}W(u\wedge\tau)-(M-1)\\
     &=-2\int_0^{u\wedge\tau}e^{2s}\bigl(dJ(s)-W(s-)\,ds\bigr).
\end{align*}
Up to $r$, this martingale has jump bound $2e^{2r}$ and predictable
quadratic variation bounded by $4e^{4r}Mr$. The integrand of the
bracket uses the preterminal nonnegative intensity even in the case
$W(\tau)=-1$. The two-sided exponential martingale inequality gives the
first term in \eqref{eq:fm-grid} for the event
$\sup_{u\le r\wedge\tau}|W(u)-Me^{-2u}|>e+1$. Indeed for jump bound
$B$ and bracket bound $v$, exponentiation of the compensated count and
$e^t-1-t\le t^2/(2(1-|t|/3))$ give, for
$0<\lambda<3/B$, the one-sided maximal bound
$\exp(-\lambda e+\lambda^2v/(2(1-\lambda B/3)))$.
For $r>0$ take $v=4e^{4r}Mr$ and $\lambda=e/(v+Be/3)$ and apply both
signs. At $r=0$ the initial value $W(0)=M-1$ gives
$|W(0)-M|=1$, so the stated deviation event is empty.

At the $N$ grid points of mesh at most $e/(4n\Delta_*^2)$ (one point
if $l=r$), scalar Bernstein conditional on the seeds bounds
$|H-m_{A_0}|$ by $e$ with the first failure probability inside the
square brackets of \eqref{eq:fm-grid}, multiplied by two. The
seed estimate bounds the other discrepancy by $e$. The paths $Y_i$
are nonincreasing, and $g_i^0$ has Lipschitz constant at most $d_i^2$:
in a time interval of length $h$ the chance of a clock ring is at most
$d_i h$, and the total loss at this vertex is at most $d_i$. Bracketing
$H$ by its two adjacent grid values and using
$|\bar H(u)-\bar H(v)|\le n\Delta_*^2|u-v|$ gives
$|H-\bar H|\le 2e+e/4$ on the whole interval. Adding the stopped
bound for $W$ finishes the proof. The estimates on $H$ are made in the
original independent-clock space, and the estimate on $W$ in the
physical filtration. Their intersection requires no independence.
\end{proof}

\begin{proof}[Proof of Theorems~\ref{thm:fm-p} and \ref{thm:typed}]
We prove the vertex-dependent result; \eqref{eq:fm-prescribed-coeff}
and the near-regular moment expansion verify all its hypotheses in the
iid case. Take the two reference sizes \eqref{eq:fm-reference}, so
$a\Delta_*^2=O(n/d^2)$. Use the three intervals in the drift argument,
passing from $z$ to $u=-\log(1-z)$. On the upper reference path
\eqref{eq:fm-p-drift} has respective lower bounds proportional to
$n/d^3$, $nd^3z^2$, and $nd$. At $u_*=-\log(1-z_*)$ the lower
reference drift is at most $-c'n/d^3$.
In \eqref{eq:fm-grid} use budgets $e=\rho n/d^3$ early,
$e=\rho nd^3s^2$ on each middle interval
$[s,\min(2s,\varepsilon/d)]$, and $e=\rho nd$ late, choosing fixed
$\rho$ small compared to these margins.

We give the probability costs because conditioning on simplicity will
use their exponential scale. Early $V=O(n/d)$ and $Mr=O(n/d^2)$,
so the exponents of the vertex, seed and pairing estimates are at least
constant multiples of $n/d^5,n/d^4,n/d^4$, respectively. In a
middle interval $r=O(s)$ and
\[
 V(z_r)+\Delta_* e\le C'n(d^2s+d^4s^2),\qquad
 Mr+e\le C'nds(1+d^2s).
\]
The three corresponding lower bounds, up to positive constant factors,
are
\[
 \frac{nd^4s^3}{1+d^2s},\qquad nd^8s^4,\qquad
 \frac{nd^5s^3}{1+d^2s}.
\]
They increase in $s$, and their values at $s=L/d^3$ have the same
orders as the early bounds. Late use $V\le n\Delta_*^2$ to obtain
all exponents at least of order $n$. The early grid has $O(1+d^2)$
points, the middle grids $O(1+1/(ds))=O(1+d^2)$ points each, and
the late grid $O(1+d)$ points. There are $O(1+\log d)$ intervals.
The resulting failure probability is at most $p_{\rm pass}$ at each
reference size. As the smallest budget diverges, the additive one in
the queue estimate and the terminal value $-1$ are absorbed in the
chosen margins. If $\tau\ge u_*$ at $a_-$, then $Q(u_*)<-1$,
contrary to Lemma~\ref{lem:fm-clocks}; if $\tau\le U_\beta$ at $a_+$,
that lemma gives $Q(\tau)=-1$ despite a strictly positive queue
estimate. This proves early stopping and late passage, respectively.

At $a_-$ every active nonseed at stopping has $X_i(u_*)\ge R_i$ on
early stopping. The sum of these latent indicators over all vertices
has mean at most
\[
 \sum_i\{q_{1,i}d_i z_*+(d_i z_*)^2/2\}=O(n/d^3).
\]
Their independence and scalar Bernstein at deviation $n/d^3$ give
failure at most $\exp(-c_vn/d^3)$. Adding $O(n/d^4)$ seeds proves
the lower-budget bound in the pairing. For $a_+$ use instead the
all-vertex endpoint counts of $X_i(U_\beta)<R_i$ and of
$\{R_i=2,X_i(U_\beta)\ge2\}$. The former bounds from above the
number of ultimately inactive vertices, the latter from below the
number of active vertices, on passage. Their means are $n\eta$ and
$n\theta_2$; for vertex-dependent laws the latter retains the individual
$q_{2,i}$ inside the sum. Each count is a sum of independent indicators
in the unconditioned construction. Hoeffding at deviation $n^{2/3}$
gives the two endpoint costs in \eqref{eq:fm-p-errors}.
Also $\Pr(\operatorname{Bin}(d_i,\beta)<2)\le
 C_\beta(1+d)e^{-c_\beta d}$ uniformly in $i$; the same estimate holds
in the independent-edge case by the exact zero- and one-mark probabilities.

By Lemma~\ref{lem:model-simple}, the simplicity probability is at least
$\exp(-C_sd^2)$. Specifically, in Lemma~5.1 of \cite{McKW91},
$\Delta_*^3/M=O(d^2/n)=o(1)$ and
$\nu=\sum_i(d_i)_2/M=O(d)$, giving
$\log\Pr(\mathrm{simple})=-\nu/2-\nu^2/4+O(d^3/n)$.
Every labelled simple graph with this degree list has $\prod_i d_i!$
pairings. Lemma~\ref{lem:fm-clocks} thus identifies the law after
conditioning, with unchanged independent thresholds and seeds. Dividing
the joint bad-event probabilities by the simplicity probability gives
exactly \eqref{eq:fm-p-errors}. The latent clocks need no longer be
independent under this conditioning; the deterministic endpoint means
in \eqref{eq:fm-endmeans} continue to specify the size bounds.
Finally use initial segments of one independent uniform permutation
on the simple graph to transfer the final closure bounds to each
target seed size as in Theorem~\ref{thm:fm-er}. This invokes the clock
passage estimate only at the reference sizes, where its seed variance
was proved.
\end{proof}

\subsection{From ignition to terminal size}

The lower bound involving $\theta_2$ guarantees at least
$(\bar q_2-o(1))n$ active vertices above the barrier, with
$\bar q_2=q_2$ in the iid case. Either $\liminf\bar q_2>1/2$ or
$\limsup\eta(\beta)<1/2$ implies half activation with probability
tending to one. An accessible $\beta$ with $\eta(\beta)\to0$ gives
$n-T_a=o(n)$ with the stated probability bounds. For an explicit tail
condition choose $0<r_0<\beta$ and write
$\pi_n(r_0)=n^{-1}\sum_i\Pr(R_i>r_0d)$. For large $n$ the mean
$\mu_i=\mathbb EB_i(\beta)$ lies between $(\beta+r_0)d/2$ and $2\beta d$,
uniformly in $i$. Splitting at $R_i=r_0d$ and applying the binomial
lower-tail bound gives
\begin{equation}\label{eq:fm-proportional}
 \eta(\beta)\le\pi_n(r_0)+\exp[-(\beta-r_0)^2d/(16\beta)].
\end{equation}
In particular $\pi_n(r_0)\to0$ suffices, as does $R/d\to0$ in
probability for iid thresholds. Under the theorem's uniform parameter
bounds, if $\eta(\beta)$ tends to zero uniformly over a class, the residual
estimate gives uniform almost-complete activation. In particular it suffices
that the upper bound in \eqref{eq:fm-proportional} tend to zero uniformly.

\begin{lemma}[Completion on a regular graph]\label{lem:fm-cut}
Let a simple $d$-regular graph have adjacency eigenvalues
$d=\lambda_1\ge\cdots\ge\lambda_n$, and put
$\lambda_*=\max(\lambda_2,-\lambda_n)$. If at most $r_n<n$ vertices
are finally inactive and the maximum threshold satisfies
\[
 R_{\max}-1<(d-\lambda_*)(1-r_n/n),
\]
then all vertices are active.
\end{lemma}

\begin{proof}
If the final inactive set $U$ has size $m>0$, stability gives
$e(U,U^c)\le(R_{\max}-1)m$. For the centered vector
$x=\mathbf{1}_U-(m/n)\mathbf{1}$ and the adjacency matrix $P$,
\[
 e(U,U^c)=x^{\mathsf T}(dI-P)x\ge
       (d-\lambda_*)\|x\|^2=(d-\lambda_*)m(1-m/n).
\]
Since $m\le r_n$ the two inequalities contradict the hypothesis.
\end{proof}

In the regular case of Theorem~\ref{thm:typed}, suppose
$\eta(\beta)\to0$ and for a fixed $\epsilon_0>0$,
$\sum_i\Pr(R_i>\lfloor(1-\epsilon_0)d\rfloor)\to0$.
Then $T_a=n$ above the fixed margin with failure probability at most
\[
 p_++n^{-1}+\sum_i\Pr(R_i>\lfloor(1-\epsilon_0)d\rfloor).
\]
Indeed \cite[Theorem~1.1]{CGJ}, with $C_0=K=1$, bounds $\lambda_*$
by $C_{\rm sp}\sqrt d$ with failure probability $n^{-1}$ for the
uniform simple regular graph when $1\le d\le n^{2/3}$. Our degree range
lies inside this one. The threshold cap has the asserted union bound.
On their intersection with \eqref{eq:fm-terminal}, take
$r_n=n\eta+n^{2/3}=o(n)$ in Lemma~\ref{lem:fm-cut}. Its strict inequality
then holds because $d\to\infty$ and $\epsilon_0$ is fixed. The spectral
and cap estimates are taken directly in the simple model.

\paragraph{An inaccessible endpoint.}
The residual mean must be evaluated at an exposure the exploration can
reach. In $G(n,d/n)$ set $d=(\log n)^2$, $q_2=1/10$ and
$q_1=(1-c/d)/d$, and place all remaining mass at $\lfloor2d/5\rfloor$.
Then $\eta(1/2)=o(1)$ by a binomial lower-tail bound. At
$t=\lfloor n/4\rfloor$, however,
\[
 Q_n(t)\le q_1+q_2+
    \Pr\{\operatorname{Bin}(t,d/n)\ge\lfloor2d/5\rfloor\}
    =1/10+o(1).
\]
For any deterministic $a=o(n)$, the mean of $S(t)$ is at most $0.12n$
eventually; Hoeffding gives $S(t)\le0.15n$ with failure at most
$e^{-0.0018n}$. Thus $L(t)<0$ and $T_a\le\lfloor n/4\rfloor$
with probability tending to one. In fact every degree is at least $d/2$
with probability tending to one, by a binomial lower tail and a union
bound. The obstruction persists when all thresholds are at most their
vertex degrees. Moving the remaining mass to threshold three keeps
$q_1,q_2$ fixed and makes \eqref{eq:fm-proportional} effective at every
fixed accessible $\beta$.

\paragraph{Stable vertices and pairs.}
For fixed $q_2=q\in(0,1)$ place the remaining mass above two at
$R=n$. Such vertices cannot activate unless seeded on any simple
graph. At $a=\lceil(1+\gamma)nA\rceil=o(n)$ the fraction of active
vertices is at most $q+o_{\Pr}(1)$ by concentration of the number with
threshold at most two. Theorems~\ref{thm:fm-er} and \ref{thm:fm-p}
give the matching lower bound, so the final fraction tends to $q$ in
probability. In particular half activation can fail.

Even on a regular graph with no threshold exceeding $d$, take
$q_2=1/2$ and assign all remaining mass $w_n=1-q_1-q_2$ to $R=d$.
A greedy matching in any simple $d$-regular graph has at least
$|E|/(2d-1)\ge n/4$ edges, since selecting an edge removes at most
$2d-1$ candidates. At least $m_0\ge n/4-a$ disjoint edges avoid the
seeds. Conditional on the graph and seed set, the indicators that both
ends have threshold $d$ are independent Bernoulli$(w_n^2)$. A pair
of this kind stays inactive, because neither endpoint can be the first
to activate. Except with probability at most $\exp(-m_0w_n^2/8)$
there are at least $m_0w_n^2/2$ such pairs; hence
$n-T_a\ge (n/4-a)w_n^2$. For $a=o(n)$ this lower bound is
$(1/16+o(1))n$. Placing the same mass at three instead gives full
activation above the margin with high probability on the uniform simple
regular graph, by the regular completion criterion.

Almost-complete activation also allows rare immutable obstructions.
With $q_2=1/2$, move mass $1/n$ to $R=n$ and put the remaining mass
above two at three. Equation~\eqref{eq:fm-proportional} gives
$\eta(\beta)\to0$, but the probability that no nonseed has threshold
$n$ is $(1-1/n)^{n-a}\to e^{-1}$ when $a=o(n)$, an upper bound for full
activation. Alternatively, on regular graphs put mass $e_n\to0$ at
$R=d$ and the remaining mass above two at three. The matching bound
gives
\[
 \Pr(T_a=n\mid G,A_0)\le (1-e_n^2)^{\lfloor n/4\rfloor-a}
 \qquad(a=o(n)).
\]
If $ne_n^2\to\infty$, full activation consequently fails with probability
tending to one even though the residual fraction tends to zero above
the fixed margin.

\subsection{What the separate marginals miss}

Under the empirical joint law obtained by first choosing a uniform
vertex and then sampling its threshold, \eqref{eq:fm-weighted} reads
\[
 b=1-\{\mathbb E[(D)_2]\Pr(R=1)+
          \operatorname{Cov}((D)_2,\mathbf{1}_{\{R=1\}})\}/d .
\]
The covariance can change the leading constant without changing either
marginal. To see this within the positive-deficit class, take even $n$
and integer $d\to\infty$ with $d=o(n^{1/7})$. Give half the vertices
degree $d+1$ and half degree $d-1$. Fix $q\in(0,1)$, take $c=1$,
$t_0=1/4$, and write $p=(1-c/d)/d$. In the first assignment the
degree classes in this order receive probabilities $p+t_0/d,p-t_0/d$
at threshold one; in the second interchange the two. Set $q_{2,i}=q$
and place each vertex's remaining mass at three. Both assignments give
the exact marginal threshold law $(p,q,1-p-q)$ and the same degrees.
With $b_{\rm base}=1-p(d-1+1/d)$, \eqref{eq:fm-weighted} gives
\[
 b_\pm=b_{\rm base}\mp\frac{t_0(2d-1)}{d^2},\qquad
 d b_+\longrightarrow 3/2,\qquad d b_-\longrightarrow 5/2 .
\]
In both assignments $k_2/d^2\to q$. Theorem~\ref{thm:typed} applies
to each, with $d^4A_+\to(3/2)^2/(2q)$ and $d^4A_-\to(5/2)^2/(2q)$.
Even their limiting laws of $(D/d,R)$ coincide.

The sign can change as well if the positive-deficit hypothesis is
dropped. Take square $d$, equal classes of degrees $d\pm\sqrt d$,
and $p=(1-c/d)/d$ for fixed $c>0$. Compare constant $q_{1,i}=p$ with
$q_{1,i}=2p$ in the higher-degree class and $0$ in the lower. Again
take $q_{2,i}=q$ and put the rest at three. In the constant assignment
$v=1$ and $b=c/d$. The other assignment has exactly the same marginals
and
\[
 b=1-\frac{p(d+\sqrt d)(d+\sqrt d-1)}{d}
   =1-(1-c/d)(1+2/\sqrt d-d^{-3/2})
   =-2/\sqrt d+O(d^{-1}).
\]
The latter assignment falls outside Theorem~\ref{thm:typed}. This
calculation concerns the sign of its local drift. In particular it
assigns no fixed-margin scale to that negative-deficit example.

\section{The finite seed center for independent edges}\label{sec:er-center}

At exploration time $t$, each additional seed increases the expected queue
by $1-Q_n(t)$, where $Q_n(t)$ is the probability that a nonseed has
received enough marks by that time. Solving for the seed count that makes
this expectation zero and maximizing over the early exploration gives
a deterministic center in units of vertices. In the one-cluster case
of \citet[Theorem~1]{BG15}, the same mean-queue criterion applies to
bounded thresholds with a branching deficit bounded below by a fixed
positive constant. Here the deficit is $c/d$. We locate the maximizer
on the integer time grid and estimate the center error in units of the
window width. For thresholds in $\{1,2\}$ the integer-time comparison
with the Poisson response was proved in \citep[Proposition~14]{P1v2}.
The binary Poisson barrier was also expanded through order $d^{-8}$ in
seed-fraction units, with an $O(d^{-9})$ remainder for the integer-time
barrier when $d^8=O(n)$ \citep[Sec.~6.5]{P1v3}. Here $q_3$ and $q_4$
can vary even with $q_1,q_2$ fixed. Theorem~\ref{thm:er-center} gives
their contributions to the expansion and compares the resulting center
error with the queue fluctuations.

Let $p=d/n$, with $d\to\infty$ and $d^5/n\to0$. The thresholds are
independent copies of an almost surely finite positive integer $R$,
independent of $G(n,p)$ and of the uniformly chosen seed set of size $a$.
Write $q_j=\Pr(R=j)$. Assume $q_1=(1-c/d)/d$ and $q_2\ge q_*$, for fixed
$c>0$ and $0<q_*<1$. The law may vary with $n$. Set
\[
 s=q_2-q_1,\qquad r=q_3-2q_2+q_1,\qquad u=q_4-3q_3+3q_2-q_1,
\]
and put $b=c/d$, $k_2=sd^2$, $k_3=rd^3$, $k_4=ud^4$.
Thus $s\ge q_*/2$ eventually. Write $z_0=b/k_2$ for the quadratic
approximation to the bottleneck time divided by $n$, and $A=b^2/(2k_2)$
for the corresponding seed fraction.

Fix $L>1+16c/q_*$ and put $M=\lfloor Ln/d^3\rfloor$. With the binomial
and Poisson variables in the following definitions independent of $R$, set
\begin{align}
 Q_n(t)&=\Pr\{\operatorname{Bin}(t,p)\ge R\},&
 B_n(t)&=\frac{t-nQ_n(t)}{1-Q_n(t)},&
 C_n&=\max_{t\in\{0,\ldots,M\}} B_n(t),\label{eq:er-grid-center}\\
 F(z)&=\Pr\{\operatorname{Poi}(dz)\ge R\},&
 H(z)&=\frac{z-F(z)}{1-F(z)},&
 \alpha_{\rm Pois}&=\max_{0\le z\le L/d^3} H(z).\label{eq:er-pois-center}
\end{align}
Both denominators are positive by the event of zero marks. The restriction
on $t$ selects the early bottleneck. For large thresholds there may be
further obstructions to activation elsewhere in the exploration.

\begin{theorem}[Exact grid center and one-time variance]\label{thm:er-center}
Under the assumptions above, for all sufficiently large $n$, $C_n>0$
and its maximizing times are either one interior integer or two adjacent
interior integers. Each such time $t_n$ satisfies
$t_n/n=z_0+O(d^{-5}+n^{-1})$. The maximizer $z_{\rm Pois}$ of $H$ is
unique and interior, with
\begin{equation}
 z_{\rm Pois}=z_0-\frac{k_3 z_0^2}{2k_2}+\frac{A}{k_2}+O(d^{-7}).
 \label{eq:er-max-location}
\end{equation}
Set $E_n=d^{-1}+d^2/n$. Then $|C_n-n\alpha_{\rm Pois}|=O(E_n)$ and
\begin{equation}
 C_n=n(A+D_6+D_7+D_8)+O(nd^{-9}+E_n),\label{eq:er-center-exp}
\end{equation}
where
\begin{align}
 D_6&=-\frac{r c^3}{6s^3d^6},&
 D_7&=\frac{c^3}{2s^2d^7},&
 D_8&=\frac{c^4}{d^8}
 \left(-\frac1{4s^2}+\frac{r^2}{8s^5}-\frac{u}{24s^4}\right).
 \label{eq:er-corrections}
\end{align}
The coefficients use the actual probabilities at $n$.

Let $S_a(t)$ count the nonseed rows that have reached their thresholds
in the latent mark array of Lemma~\ref{lem:fm-marks}, including its
continuation past stopping. At each deterministic $0\le t\le M$, with
$Q=Q_n(t)$, its variance in seed units is
\begin{equation}
 \operatorname{Var}\!\left(\frac{S_a(t)-(n-a)Q}{1-Q}\right)
 =\frac{(n-a)Q}{1-Q}.\label{eq:er-one-time-var}
\end{equation}
In particular, take $a_n=\lfloor C_n+1/2\rfloor$, let $t_n$ be the
least maximizer and now write $Q=Q_n(t_n)$. The resulting variance is
\begin{equation}
 \sigma_n^2=\frac{t_n-C_n+(C_n-a_n)Q}{1-Q}
 =\frac{nc}{sd^3}\bigl\{1+O(d^{-1}+d^3/n)\bigr\}.
 \label{eq:er-reference-var}
\end{equation}
All error constants depend only on $c,q_*,L$.
\end{theorem}

\begin{proof}
\emph{Shape of the Poisson response.}
Write $g(j)=\Pr(R\le j)$, so $g(0)=0$ and $0\le g\le1$, and let
$\Delta g(j)=g(j+1)-g(j)$. For each fixed $h\ge1$,
\[
 F^{(h)}(z)=d^h\mathbb E\,\Delta^h g(\operatorname{Poi}(dz)),
 \qquad |F^{(h)}(z)|\le 2^h d^h.
\]
Indeed the exponential series for the Poisson expectation and its
derivatives converge absolutely and locally uniformly in $dz$. Shifting
the summation index after differentiation gives one forward difference
at each step. At zero the first four derivatives are $1-b,k_2,k_3,k_4$.
On $I=[0,L/d^3]$ we therefore have $F'=1+O(d^{-1})$,
$F''=k_2+O(d^3z)=k_2\{1+O(d^{-2})\}$, $F=O(d^{-3})$ and
$N(z):=z-F(z)=O(d^{-4})$.

The sign of $H'$ is the sign of $J=1-F-(1-z)F'$. Since $J(0)=b$ and
$J'=-(1-z)F''$, it decreases strictly to
$J(L/d^3)=b-k_2L/d^3+O(d^{-3})<0$. This proves uniqueness and interiority.
Moreover, uniformly on $I$,
\begin{equation}
 H''=-\frac{(1-z)F''}{(1-F)^2}+\frac{2JF'}{(1-F)^3}
     =-k_2\{1+O(d^{-2})\}.\label{eq:er-curvature}
\end{equation}
At $z_0=b/k_2$,
$N(z_0)=A+O(d^{-6})$, $N'(z_0)=-k_3z_0^2/2+O(d^{-5})$, and
$F'(z_0)=1+O(d^{-3})$. Thus
$H'(z_0)=N'(z_0)/(1-F(z_0))+N(z_0)F'(z_0)/(1-F(z_0))^2
=-k_3z_0^2/2+A+O(d^{-5})$.
Equation~\eqref{eq:er-curvature} and the mean value theorem give
\eqref{eq:er-max-location}.

\emph{Value at the maximum.}
Taylor expansion throughout $I$ gives
\[
 N(z)=bz-\tfrac12 k_2 z^2-\tfrac16 k_3 z^3
               -\tfrac1{24}k_4 z^4+O(d^5z^5).
\]
Put $\delta=z_{\rm Pois}-z_0$ and $\delta_3=-k_3 z_0^2/(2k_2)$.
Equation~\eqref{eq:er-max-location} gives $\delta=O(d^{-5})$ and
$\delta-\delta_3=O(d^{-6})$. The quadratic part of $N$ at
$z_0+\delta$ is $A-k_2\delta^2/2$. Combining its loss with the term
linear in $\delta$ from the cubic gives
\[
 -\tfrac12 k_2\delta^2-\tfrac12 k_3z_0^2\delta
 =\frac{k_3^2 z_0^4}{8k_2}-\tfrac12 k_2(\delta-\delta_3)^2.
\]
The last term, the remaining cubic terms, the change in the quartic term,
and the fifth-order Taylor remainder are all $O(d^{-10})$.
Consequently
\[
 N(z_{\rm Pois})=A-\frac{k_3 z_0^3}{6}
                  -\frac{k_4 z_0^4}{24}+\frac{k_3^2 z_0^4}{8k_2}
                  +O(d^{-10}).
\]
Now $F(z_{\rm Pois})=z_0-A+O(d^{-5})$.
In $H=N+NF+O(NF^2)$ the product $NF$ contributes
$Az_0-A^2+O(d^{-9})$, while $NF^2=O(d^{-10})$.
Substitution of $z_0,A,k_2,k_3,k_4$ gives
$\alpha_{\rm Pois}=A+D_6+D_7+D_8+O(d^{-9})$.
In particular $D_7=Az_0$ comes from conversion to seed units, and the
positive $k_3^2$ term in $D_8$ comes from the displacement of the
maximizer.

\emph{Location on the binomial grid.}
Write $h_t=Q_n(t)$ and $e_t=h_{t+1}-h_t$.
Adding an independent Bernoulli trial gives
\[
 e_t=p\mathbb E\,\Delta g(\operatorname{Bin}(t,p)),\qquad
 e_{t+1}-e_t=p^2\mathbb E\,\Delta^2g(\operatorname{Bin}(t,p)).
\]
Here $\Delta^2g(0)=s$. Since
$\Pr(\operatorname{Bin}(t,p)>0)\le tp$, the second expectation is
$s+O(tp)>0$ uniformly for $t\le M$. The increment of $B_n$ has sign
equal to that of $J_t=1-h_t-(n-t)e_t$. Direct subtraction yields
\[
 J_0=b,\qquad J_{t+1}-J_t=-(n-t-1)(e_{t+1}-e_t).
\]
Thus $J_t$ is strictly decreasing. Summing its increments gives
\[
 J_t=b-\frac{k_2 t}{n}
       +O\!\left(d^3(t/n)^2+d^2t/n^2\right).
\]
Indeed the constant part $s$ of the second expectation contributes
$-p^2s[nt-t(t+1)/2]$ and the rest contributes $O(np^3t^2)$.
The choice of $L$ gives $J_{M-1}<0$ eventually, whereas $J_0>0$.
There can be at most one zero increment of $B_n$, so the asserted
description of its maximizers follows, and $B_n(1)>B_n(0)=0$.
At a maximizer $J_{t_n-1}\ge0\ge J_{t_n}$ and
$J_{t_n-1}-J_{t_n}=O(k_2/n)$. Inserting $t_n\le M$ in the expansion
of $J_t$ yields $t_n/n=z_0+O(d^{-5}+n^{-1})$.

\emph{Height on the binomial grid.}
Couple $Y\sim\operatorname{Poi}(p)$ to a Bernoulli$(p)$ variable $X$
by setting $X=1$ on $\{Y\ge1\}$ and, independently at random, on a
fraction $(p-1+e^{-p})/e^{-p}$ of the zero outcomes. Then
$\Pr(X\ne Y)=p(1-e^{-p})\le p^2$. Using $t$ independent copies and a
common threshold gives, for $0\le t\le M$,
\[
 |h_t-F(t/n)|\le tp^2\le L/(nd).
\]
For $z=t/n$ the difference $B_n(t)/n-H(z)$ equals
$-(1-z)(h_t-F(z))/[(1-h_t)(1-F(z))]$. Both denominators tend to one
uniformly. The nearest integer to $nz_{\rm Pois}$ belongs to the allowed
grid by \eqref{eq:er-max-location} and $n/d^3\to\infty$.
At this grid point $H$ is within $O(d^2/n^2)$ of its maximum by
stationarity and \eqref{eq:er-curvature}. Comparing at that point for
the lower bound and at $t_n$ for the upper bound gives
$|C_n-n\alpha_{\rm Pois}|=O(d^{-1}+d^2/n)$ and proves
\eqref{eq:er-center-exp}.

\emph{Conversion of the one-time variance.}
Conditional on the choice of the seed set, the rows of the latent array
are independent of one another and of the thresholds by
Lemma~\ref{lem:fm-marks}. At deterministic $t$, threshold crossing
therefore has the Bernoulli$(Q_n(t))$ law independently in each of the
$n-a$ rows. The conditional binomial law of $S_a(t)$ is the same for
every seed set of size $a$, hence holds unconditionally. The mean queue is
\begin{equation}
 a+(n-a)Q_n(t)-t=(1-Q_n(t))(a-B_n(t)).\label{eq:er-mean-seed}
\end{equation}
Division by $1-Q_n(t)$ converts queue fluctuations to seed units and
gives \eqref{eq:er-one-time-var}. At $t_n$, the definition of $C_n$
gives $t_n-C_n=(n-C_n)Q$. Splitting $n-a_n=(n-C_n)+(C_n-a_n)$ proves
the exact equality in \eqref{eq:er-reference-var}.
Finally, for $z=t_n/n$, Taylor expansion and the coupling above give
\[
 Q=(1-b)z+\tfrac12 k_2 z^2+O(d^3z^3+(nd)^{-1})
   =z_0\{1+O(d^{-1}+d^3/n)\}.
\]
Also $a_n/n=O(d^{-4}+n^{-1})$ by \eqref{eq:er-center-exp}.
Substitution gives the claimed asymptotic variance. The same leading
equivalent follows from \eqref{eq:er-one-time-var} at the nearest integer
to $nz_{\rm Pois}$ or $nz_0$, with the rounded $nA$ or $n\alpha_{\rm Pois}$
as seed reference.
\end{proof}

\subsection{Accuracy of simpler seed centers}

The scale $\sigma_n\asymp\sqrt{n/d^3}$ diverges in the degree range
of Theorem~\ref{thm:er-center}. Thus rounding a proposed seed count
costs $o(\sigma_n)$. The binomial and integer-time errors also satisfy
$E_n=o(\sigma_n)$, since their ratios to $\sqrt{n/d^3}$ are
$\sqrt{d/n}$ and $d^{7/2}/n^{3/2}$. For the four successive truncations
in \eqref{eq:er-center-exp}, the following bounds hold uniformly in the
threshold law. The error in the middle column is in addition to
$O(E_n/\sigma_n)$.
\[
\begin{array}{lll}
 \text{Seed count }a' & \text{Bound on }|C_n-a'|/\sigma_n
                 & \text{Sufficient condition for }o(\sigma_n)\text{ error} \\ \hline
 nA                         & O(\sqrt{n/d^9})    & n/d^9\to0 \\
 n(A+D_6)                   & O(\sqrt{n/d^{11}}) & n/d^{11}\to0 \\
 n(A+D_6+D_7)               & O(\sqrt{n/d^{13}}) & n/d^{13}\to0 \\
 n(A+D_6+D_7+D_8)           & O(\sqrt{n/d^{15}}) & n/d^{15}\to0
\end{array}
\]
These bounds follow by dividing the first omitted order in
\eqref{eq:er-center-exp} by $\sqrt{n/d^3}$. Using the full threshold
law in $n\alpha_{\rm Pois}$ leaves only $O(E_n/\sigma_n)$ throughout
the degree range, including logarithmic degrees. All comparisons here
refer to the queue at the specified deterministic time. Passage through
the bottleneck also depends on the fluctuations at nearby times.

For the quadratic seed count the signed error satisfies
\begin{equation}
 \frac{C_n-nA}{\sigma_n}
 =-\frac{c^{5/2}r}{6s^{5/2}}\sqrt{\frac{n}{d^9}}
 +O\!\left(\sqrt{\frac{n}{d^{11}}}+\frac{E_n}{\sigma_n}\right).
 \label{eq:er-budget-sharp}
\end{equation}
This follows from \eqref{eq:er-corrections} and
\eqref{eq:er-reference-var}, since $d^3/n=o(d^{-1})$. In fact
$E_n=o(n/d^6)$ by $d^5/n\to0$. Hence whenever $|r|$ is bounded below by
a positive constant, $n/d^9\to0$ is necessary and sufficient for
$C_n-nA=o(\sigma_n)$. Taking $q_2=1-q_1$ gives $s\to1$, $r\to-2$,
and makes the left side of \eqref{eq:er-budget-sharp} equal to
$(c^{5/2}/3)\sqrt{n/d^9}\{1+o(1)\}$. This proves necessity for a
guarantee uniform over all feasible threshold laws. For a law with
$r=0$, the $D_6$ term vanishes and $n/d^{11}\to0$ already suffices.
For example, if $q_*<1/3$, one can take $q_2\in(q_*,1/3)$ fixed,
$q_3=2q_2-q_1$, and the remaining mass at four.

Even thresholds of bounded support can have the same leading barrier
and different first corrections. Fix $q\in(q_*,1)$, set $q_2=q$,
and place the remaining mass $w_n=1-q_1-q$ at three in one law and at
four in the other. The two laws have the same $s,A,D_7$. Their $r$'s
differ by $w_n$. Subtracting \eqref{eq:er-center-exp} gives
\[
 C_n^{(3)}-C_n^{(4)}
 =-\frac{n w_n c^3}{6s^3 d^6}+O(nd^{-8}+E_n).
\]
Since $w_n\to1-q>0$, the displayed leading term survives.
For fixed $q_1,q_2,q_3$, the first dependence on $q_4$ is through
$u$ in $D_8$.

\section{The window on a fixed independent-edge graph}\label{sec:er-window-qc}

Consider $G(n,p)$ with $p=d/n$, independent of the i.i.d. positive integer
thresholds. Throughout this section $c>0$ is fixed,
$q_1=(1-c/d)/d$, $q_2\ge q_*>0$, and
\[
                 n^{1/9}\ll d\ll n^{1/7}.
\]
No bound on the support of $R$ is required. Fix $0<\kappa<q_*$ and let
$\mathcal A_k=\{T_k\ge\lceil\kappa n\rceil\}$ for a uniform seed set
of size $k$. Use the exact center of Theorem~\ref{thm:er-center}:
with $Q_n(t)=\Pr(\Bin(t,p)\ge R)$ and $M_0=\lfloor L_0n/d^3\rfloor$,
\begin{equation}\label{eq:qc-center}
 C_n=\max_{0\le t\le M_0,\ t\in\mathbb Z}
       \frac{t-nQ_n(t)}{1-Q_n(t)},\qquad
 w_q^2=\frac{n}{q_2d^3},\qquad a=\lfloor C_n+xw_q\rfloor .
\end{equation}
Here $L_0$ is a sufficiently large fixed constant depending on $c,q_*$,
and $x\in\mathbb R$ is fixed.

\begin{theorem}[Annealed independent-edge window]\label{thm:er-window}
At the budget in \eqref{eq:qc-center},
$\Pr(\mathcal A_a)\to\Phi(x/\sqrt c)$ and
$\Pr(T_a\le\lceil L_0n/d^3\rceil\text{ or }\mathcal A_a)\to1$.
\end{theorem}

\begin{theorem}[Conditional independent-edge window]\label{thm:er-qc}
Under the same assumptions let $P_a(G,R)=\Pr_S(\mathcal A_a\mid G,R)$,
where only the uniform exact-size seed set is drawn again. Then
\[
             \E\!\left[(P_a(G,R)-\Phi(x/\sqrt c))^2\right]\longrightarrow0.
\]
\end{theorem}

\begin{corollary}[The full ignition curve and an explicit center]\label{cor:er-curve}
Under the assumptions of Theorem~\ref{thm:er-qc}, put
$C_n^{(2)}=nc^2/[2(q_2-q_1)d^4]$. Then $C_n=C_n^{(2)}+o(w_q)$ and
\[
 \E_{G,R}\!\left[\max_{a\in\{0,\ldots,n\}}
 \left|P_a(G,R)-\Phi\!\left(\frac{a-C_n}{\sqrt c\,w_q}\right)\right|^2
 \right]\longrightarrow0 .
\]
The same conclusion holds with $C_n^{(2)}$ in the Gaussian profile.
\end{corollary}

\begin{proof}
The first truncation in Section~\ref{sec:er-center} gives
$|C_n-C_n^{(2)}|/w_q=O(\sqrt{n/d^9}+E_n/w_q)=o(1)$,
since $n^{1/9}\ll d$, $E_n=d^{-1}+d^2/n$ and $w_q\asymp\sqrt{n/d^3}$.
The cost of replacing $q_2-q_1$ by $q_2$ is much larger:
\[
 C_n^{(2)}-\frac{nc^2}{2q_2d^4}
 =\frac{nc^2 q_1}{2d^4 q_2(q_2-q_1)}
 \asymp\frac{n}{d^5}.
\]
In units of $w_q$ this difference is of order $\sqrt{n/d^7}\to\infty$.

On each fixed $(G,R)$, use the prefixes of one uniform vertex permutation
as seed sets. Their closures are nested, so $P_a(G,R)$ is nondecreasing
in $a$. Write $F(x)=\Phi(x/\sqrt c)$. Given $\epsilon>0$, choose a finite
grid $x_0<\cdots<x_m$ so that $F(x_0)$, $1-F(x_m)$ and all successive
increments of $F$ are at most $\epsilon$. The budgets
$a_j=\lfloor C_n+x_j w_q\rfloor$ lie in $[0,n]$ eventually, since
$C_n/w_q\asymp\sqrt{n/d^5}\to\infty$ and $(n-C_n)/w_q\to\infty$.
By Theorem~\ref{thm:er-qc}, $\max_j|P_{a_j}-F(x_j)|\to0$ in $L^2$,
as its square is bounded by the sum of the squared grid errors.
Between consecutive budgets, monotonicity bounds the error by this
maximum plus $\epsilon+O(1/w_q)$, using the bounded derivative of $F$
for rounding. The same bound holds on the two tails by comparison with
$0$ and $1$. Taking $n\to\infty$ and then $\epsilon\downarrow0$ gives
the claim. The bounded derivative also makes the change from $C_n$ to
$C_n^{(2)}$ uniformly negligible.
\end{proof}

The annealed law gives the first moment of $P_a(G,R)$. Its second
moment is the probability that two independent seed sets both ignite on
the same graph with the same thresholds. To prove
Theorem~\ref{thm:er-window}, we locate the minimum of the queue of
independent marking rows. For Theorem~\ref{thm:er-qc}, we first expose
the components of threshold-one vertices. This gives a Gaussian reference
variable for a single trial. We then compare it with a variable on the
original edges, whose sensitivity to changing one edge is bounded in
Appendix~\ref{sec:all-parent-energy}. This comparison lets us evaluate
the joint success probability while keeping the edges common to both trials.

\subsection{The minimum of the mark queue}
\begin{proof}[Proof of Theorem~\ref{thm:er-window}]
Write $s=q_2-q_1$, $\ell=\log n$, and let $t_n$ be the first maximizer
in \eqref{eq:qc-center}. Put $\mu_k(t)=k+(n-k)Q_n(t)-t$ and
$\mu_*=\mu_{C_n}$. For $g(j)=\Pr(R\le j)$, adding a trial to a
binomial variable gives $\Delta^2Q_n(t)=p^2\E\Delta^2g(\Bin(t,p))
=p^2[s+O(tp)]$. Also $\Delta Q_n(0)=p q_1$. Hence on $[0,M_0]$,
$\Delta Q_n(t)=O(1/n)$, $Q_n(t)=O(d^{-3})$, and
$\Delta^2\mu_*(t)\asymp d^2/n$. Theorem~\ref{thm:er-center} gives
$t_n\sim cn/(q_2d^3)$, $C_n\sim c^2n/(2q_2d^4)$ and
$Q_n(t_n)\sim c/(q_2d^3)$, with all equivalences valid along sequences
of varying $q_2$. The minimum of $\mu_*$ is zero at $t_n$.
The two adjacent first differences have opposite weak signs and differ
by $O(d^2/n)$. Summing the curvature bound on either side yields
\[
 \mu_*(t)\ge c_0(d^2/n)(t-t_n)^2-C_0(d^2/n)|t-t_n|,\qquad
 \mu_k(t)=\mu_*(t)+(k-C_n)(1-Q_n(t)).
\]

In the completed array of Lemma~\ref{lem:fm-marks}, the queue is
$L_k(t)=k+S_k(t)-t$, with $S_k(t)\sim\Bin(n-k,Q_n(t))$ for each
deterministic rank, and $T_k$ is its first zero.
Set $Z_k=S_k-(n-k)Q_n$. A Bernstein bound at each of the at most $n+1$
early ranks gives $\max_{t\le M_0}|Z_a(t)|=O_P(w_q\sqrt\ell+\ell)$.
For $|t-t_n|\le u=n/(d^3\ell^2)$ the number of rows changing state
between $t_n$ and $t$ has binomial mean at most $Cu$. Thus
\[
 \max_{|t-t_n|\le u}|Z_a(t)-Z_a(t_n)|
   =O_P(\sqrt{u\ell}+\ell)=o_P(w_q).
\]
Outside this strip the curvature excess divided by the global noise bound
is at least a constant times $\sqrt{n/d^5}/\ell^{9/2}\to\infty$.
Inside, $\mu_*\ge0$ and evaluation at $t_n$ attains zero. Consequently
$\min_{t\le M_0}L_a(t)=xw_q+Z_a(t_n)+o_P(w_q)$. At this one rank
the variance is $(n-a)Q_n(t_n)(1-Q_n(t_n))\sim cw_q^2\to\infty$,
so the independent bounded-summand central limit theorem applies.

It remains to rule out intermediate terminal sizes, also at budgets that
will later depend on exposed components. With $F(z)=\Pr(\Poi(dz)\ge R)$,
$F'(0)=1-c/d$, $F''(0)=sd^2$, and $|F'''|\le8d^3$ by the Poisson
difference formula. For some fixed $e>0$, $F(z)-z\ge-cz/d+c_1d^2z^2$
on $[0,e/d]$. This exceeds $c_2d^2z^2$ for $z\ge M_0/n$, by the choice
of $L_0$. On $[e/d,M/d]$ we have $F(z)\ge q_*\Pr(\Poi(e)\ge2)>0$.
Choose $M$ fixed so large that $q_*\Pr(\Poi(M)\ge2)>(q_*+\kappa)/2$.
The drift is then bounded below by a positive constant on
$[e/d,\kappa]$ for large $n$. Coupling the $t$ Bernoulli trials to $t$
Poisson variables gives $|Q_n(t)-F(t/n)|\le tp^2$. At $z=t/n$ the
resulting count error $d^2z$ is negligible compared with $nd^2z^2$
on the first interval and with $n$ on the others. Thus $nQ_n(t)-t$
has these same lower bounds up to constants. Use
$Q_n(t)\le q_1tp+\binom t2p^2\le z+d^2z^2/2$. Bernstein's lower-tail
exponent at the first interval is at least a constant times
$n(d^2z^2)^2/(z+d^2z^2)\ge c_3 n/d^5$, and elsewhere at least $c_4n$.
Since $\mu_k\ge nQ_n-t$, for every deterministic $0\le k\le n$,
\begin{equation}\label{eq:qc-late}
 \Pr\{\exists\, M_0\le t\le\lfloor\kappa n\rfloor:L_k(t)\le0\}
 \le 2(n+1)e^{-c_5 n/d^5}.
\end{equation}
The first-zero identity and Gaussian continuity prove both assertions.
In particular, on any fixed enlargement of the early range the added
ranks have negative barrier for large $n$ and leave $C_n$ unchanged.
\end{proof}

\subsection{Exposing the threshold-one components}
Call the threshold-one vertices \emph{ordinary}. Let $V_1=\{v:R_v=1\}$,
$M_j=|\{v:R_v=j\}|$, $L=n-M_1$,
$H=G[V_1]$, and $\mathcal H=\sigma(R,H)$. Write $z_C=|C|$ for
each component of $H$, including components containing cycles, and
$S_j=\sum_C z_C^j$. The as yet unexposed original edge bits $B$ have
product Bernoulli$(p)$ law given $\mathcal H$.

Lemma~\ref{lem:model-components} gives $S_2/n\to1/c$,
$S_3/(nd^2)\to1/c^3$, and controls the largest component. Its count
band $|d(1-M_1p)-c|\le c/8$ fails with probability at most
$2\exp(-c_6n/d^3)$, by binomial Bernstein at width $cn/(8d^2)$.
We will also use its conditional $S_4$ bound to control the error in
the component profile.

Give each vertex outside $V_1$ a finite positive duration $E_v$.
At time zero serve every seeded component in a legal breadth-first order.
A seed outside $V_1$ is born at zero. Another vertex $v$ outside $V_1$
is born when its $R_v$th distinct neighbour serves. It serves at birth time
plus $E_v$. Complete all components newly hit by a service immediately,
in fixed label and legal breadth-first order, before the next service
outside $V_1$. This gives every vertex in a component its own service.
Thus vertices of a common component may be distinct parents at one time.
If births or services tie, fix label order throughout. At exhaustion,
an unentered component has neither a seed nor an edge from any served
outside vertex, and each unborn outside vertex has too few served
neighbours. The served set is closed. Legality gives the opposite inclusion
in the bootstrap closure, so the terminal set is independent of durations.

For fixed $(\mathcal H,S,E)$ complete two arrays. At the $h$th outside
service, the $U$ column has one cell per ordinary vertex, using fresh
bits to the components still unentered. Each original source in its
service order gives a $J$ column against every outside nonseed target,
using genuine edges until its birth. Assign an edge to its first
relevant service, use private independent bits for self-cells, cells
after birth or entry, and all irrelevant or poststop cells. In particular
an ordinary endpoint used first transmits to an unborn outside vertex
in $J$ and its component is already active on any later reverse scan in
$U$. An outside endpoint used first can contact an inactive component
in $U$ and has been born before its reverse cell in $J$. Outside pairs
also transmit at most once. Each address is chosen before seeing its
value. For any specified completed array, its adaptive filling order can
be reconstructed from preceding cells and initial data. Multiplication of
the conditional Bernoulli probabilities shows that all cells in both
arrays are jointly independent, even with fixed numerical durations.
This argument concerns a single trial.

For a uniform seed set of size $k$, let $F_0$ be the mass of its seeded
components and $k_+=|S\setminus V_1|$. Write $I_C(h)$ for a hit in the
first $h$ outside columns into an unseeded component $C$, and $B_J(r)$ for
the number of outside nonseed $J$ rows with at least $R_v$ marks by rank $r$.
At integer ranks set
\begin{equation}\label{eq:qc-hybrid}
 F(h)=F_0+\sum_{C\text{ unseeded}}z_C I_C(h),\quad
 r(h)=h+F(h),\qquad Q(h)=k_++B_J(r(h))-h .
\end{equation}
At component-complete checkpoints $Q(h)$ is the number of born unserved
outside vertices. This holds initially and advances by one column and its
component completions whenever $Q(h)>0$. Rows filled after birth cannot
reverse an earlier birth. Since $Q(0)\ge0$, $Q(L)\le0$, and downward
jumps are at most one, $T_k=r(\sigma)$ for the first zero $\sigma$ of
$Q$. After that time the arrays describe latent ranks only.

\subsection{The center after exposing the components}
To define a center for every $\mathcal H$, project $M_1$ onto the
count band, $S_2$ onto $[n/(2c),2n/c]$, $S_3$ onto
$[nd^2/(2c^3),2nd^2/c^3]$, and $M_2$ onto $[nq_2/2,3nq_2/2]$.
Use the projected coefficients, including $L=n-M_1$, only in the
following deterministic functions and their derivatives:
\begin{align}
 H_0&=B_0n/d^4,\qquad
 \rho(h,k)=(1+pS_2)h+(S_2/n)k-\tfrac12p^2S_3 h^2,\notag\\
 \Psi(h,k)&=kL/n+\tfrac12 M_2p^2\rho(h,k)^2-h,\qquad
 \alpha(h,k)=M_2p^2\rho(h,k).\label{eq:qc-retained}
\end{align}
Integers in intervals with a real endpoint are understood throughout.
Let $\mathcal G$ be the event that no projection changes a coefficient
and $D:=\max_C z_C\le C_A d^2\ell$ with $A>20$. Its probability tends
to one by Lemma~\ref{lem:model-components} and the binomial bound for
$M_2$. Take $B_0$ sufficiently large, fixed independently of $n$.

There is a unique $k_H$ of order $n/d^4$ for which
$\min_{0\le h\le H_0}\Psi(h,k_H)=0$. Denote its minimizing real
rank by $h_H$. To see this, on $0\le h\le H_0$, $0\le k\le C_0n/d^4$
for any fixed $C_0$, we have $\rho_h=1+pS_2-p^2S_3h\asymp d$ and
$\rho=O(n/d^3)$. It follows that
\[
 \Psi_{hh}=M_2p^2(\rho_h^2-p^2S_3\rho)\asymp d^4/n,\qquad
 \Psi_k=L/n+\alpha S_2/n=1+O(1/d).
\]
The error on replacing $\rho$ by $(1+pS_2)h$ in $\Psi$ is $O(n/d^5)$.
The simpler quadratic has its minimum at
$h=[M_2p^2(1+pS_2)^2]^{-1}\asymp n/d^4$, inside $[0,H_0]$.
Its minimum equals $kL/n-h/2$ there. Two positive fixed multiples of
$n/d^4$ thus bracket the root uniformly on the coefficient rectangle.
Strict convexity, $\Psi_h(0,k)=-1+O(1/d)$, and the positive slope at
$H_0$ give uniqueness of the minimizer. Using stationarity and the
component limits gives the following equivalences in probability:
\begin{align}
 h_H&\sim\frac{c^2n}{q_2d^4},&
 k_H&\sim\frac{c^2n}{2q_2d^4},&
 \rho_*:=\rho(h_H,k_H)&\sim\frac{cn}{q_2d^3}.\label{eq:qc-center-scales}
\end{align}
For $|k-k_H|\le X w_q$ with fixed $X$, $\alpha(h_H,k)\sim c/d$.
Since $\Psi_{hk}=O(d^3/n)$, the minimizer moves by
$O(|k-k_H|/d)$, by implicit differentiation. Integrating $\Psi_k$
at the minimizing rank gives
$\min_h\Psi(h,k)=k-k_H+O(|k-k_H|/d)$; restricting to integer ranks
costs a further $O(d^4/n)=o(w_q)$.

\begin{lemma}[Approximation through all early service ranks]\label{lem:qc-queue}
For $k\le C_0n/d^4$, possibly $\mathcal H$-measurable, let
$f_S(h)=\E_U F(h)$, $Z_S=F-f_S$, and $e_S(h)=h+f_S(h)-\rho(h,k)$.
Then
\begin{align}
 \E\left[\ind_{\mathcal G}\sup_{h\le H_0}|e_S(h)|\right]
    &\le C(\sqrt n/d+n/d^5+1),\label{eq:qc-profile}\\[-2pt]
 \E_U\sup_{u\le h\le u+v}|Z_S(h)-Z_S(u)|^2
    &\le 16pvS_3 \quad (u,v\text{ nonnegative integers}).\label{eq:qc-modulus}
\end{align}
The second bound holds for each fixed $\mathcal H,S,E$ through the
available rows. On the original probability space,
\begin{align}
 &\E\left[\ind_{\mathcal G}\min\left\{1,\frac{
 \sup_{h\le H_0}|Q(h)-\Psi(h,k)-\alpha(h,k)Z_S(h)|}{w_q}\right\}\right]
 \notag\\[-2pt]
 &\hspace{25mm}\le C\left(d^{-1/2}+\frac{\sqrt n}{d^{9/2}}
 +\sqrt{\frac{d^5}{n}}+w_q^{-1}+\frac{d^5}{n}\right)=o(1).
 \label{eq:qc-sup}
\end{align}
\end{lemma}
\begin{proof}
Write $\gamma=k/n$. Inclusion probabilities for one and two distinct seed
labels give
$0\le\gamma S_2-\E_S F_0\le\gamma^2 S_3/2$ and
$\Var_S F_0\le\gamma S_3$. For the variance, two disjoint components
have nonpositively correlated seed-hit indicators: given avoidance of
the first, all $k$ draws use the smaller complement, so avoidance of the
second is less likely. The expected hit mass removed when seeded
components are excluded from the subsequent columns is bounded by
$\sum_C z_C(\gamma z_C)(pH_0z_C)\le\gamma pH_0 S_3$.
For the all-unseeded mean $f_{\varnothing}(h)=\sum_C z_C
[1-(1-p)^{hz_C}]$, inclusion--exclusion through three terms gives
\[
 \left|f_{\varnothing}(h)-ph S_2+(ph)^2S_3/2\right|
 \le p^2H_0S_2/2+(pH_0)^3S_4/6 .
\]
Integrate $S_4$ on the count band, where its mean is $O(nd^4)$, and
combine the preceding bounds. This proves \eqref{eq:qc-profile},
uniformly also for budgets fixed after $\mathcal H$ is revealed.

For independent times $T_i$ and weights $v_i$, the centered partial
sums of $v_i\ind_{u<T_i\le h}$ have expected squared supremum on
$[u,u+v]$ bounded by $16\sum_i v_i^2\Pr(u<T_i\le u+v)$.
Indeed subtract independent copies by conditional Jensen, swap the
two observations independently in each pair with fair signs, and
split by the squared triangle inequality. Each resulting signed sum
is a partial sum in the order of the observed times, conditional on
those times. Doob's squared maximal inequality supplies the remaining
factor four. Apply this to the unseeded component hit times, for
which the interval hit probability is at most $pvz_C$.
This proves \eqref{eq:qc-modulus}; in particular
$\E_U\sup_{h\le H_0}|Z_S(h)|^2\le CpH_0S_3=O(n/d)$ on $\mathcal G$.

Take $R_0=\lceil C_1n/d^3\rceil$ with $C_1$ large. Since
$f_S(H_0)\le F_0+pH_0S_2$, the seed variance bound and the last
maximal inequality imply
$\Pr(\mathcal G,\ r(\lfloor H_0\rfloor)>R_0)\le C d^5/n$ by
Chebyshev, taking fixed margins of order $n/d^3$ for both terms.
Charge this probability once in the truncated left side of
\eqref{eq:qc-sup}. In the independent $J$ array, let $N_2$ be the
number of threshold-two nonseeds and
$P_2(r)=\Pr(\Bin(r,p)\ge2)$. The centered number of threshold-two
births through $R_0$ satisfies
$\E\max_{r\le R_0}|B_{J,2}(r)-N_2P_2(r)|^2\le Cn/d^4$,
by the same inequality with unit weights.
All higher thresholds together give a nondecreasing count with expected
maximum at most $n\binom{R_0}3 p^3=O(n/d^6)$.
The bounds are taken without conditioning on the rank cap and then
used at any rank below it.

For $r\le R_0$, $|P_2(r)-p^2r^2/2|\le C(p^3r^3+p^2r)$, and
$0\le M_2-N_2\le k$. The total deterministic replacement error on
these ranks is $O(n/d^6+d^{-1}+n/d^8)$. Also
$\E_S k_+=kL/n$, $\Var_S(k_+)\le k M_1/n=O(n/d^5)$.
It remains to expand $r^2$ at $\rho$. On the rank-cap event
$F_0\le R_0$, so $|e_S|\le C R_0$ by $f_S\le F_0+pH_0S_2$.
As $r=\rho+e_S+Z_S$ and $np^2R_0=O(d^{-1})$,
\[
 np^2|r^2-\rho^2-2\rho Z_S|
   \le C d^{-1}|e_S|+Cnp^2 Z_S^2 .
\]
The expected supremum of the last term on $\mathcal G$ is $O(d)$.
The first is bounded by \eqref{eq:qc-profile} times $C/d$. Dividing
these errors, the row errors, and the seed-count error by $w_q$ gives
\eqref{eq:qc-sup}. In particular the contribution $n/(d^6 w_q)$
vanishes precisely under the lower growth restriction used here.
\end{proof}

\subsection{The reference Gaussian variable and the matching of centers}
Put $a_H=\lfloor h_H\rfloor$ and
$D_k^*=\ind_{\mathcal G}\alpha(h_H,k) Z_S(a_H)$. For every fixed $X$,
and any $\mathcal H$-measurable integer $k$ in $|k-k_H|\le Xw_q$,
\begin{equation}\label{eq:qc-reference}
 \min_{0\le h\le H_0}Q(h)=k-k_H+D_k^*+o_P(w_q),\qquad
 \mathcal L(D_k^*/w_q\mid\mathcal H)\ \Longrightarrow\ N(0,c)
 \quad\text{in probability}.
\end{equation}
Indeed outside $|h-h_H|\le\Delta:=H_0/\ell^2$ the deterministic
excess is at least a fixed multiple of $H_0/\ell^4$ by curvature and
the displacement estimate. This is much larger than $w_q$.
The projected noise is $O_P(w_q)$ globally by \eqref{eq:qc-modulus},
and the remainder is $o_P(w_q)$ by \eqref{eq:qc-sup}. In the strip,
$|\alpha(h,k)-\alpha(h_H,k)|=O(d^{-1}\ell^{-2})$. By anchoring at
the left endpoint and using the triangle inequality, the expected
squared maximum of the projected increments from $a_H$ on
$\mathcal G$ is $O(w_q^2/\ell^2)$. Evaluating the deterministic
minimum and then bounding in both directions proves the first assertion.

At $a_H$ the component hit indicators are independent at fixed
$\mathcal H,S,E$. Their survival probabilities are
$s_C(a_H)=(1-p)^{z_Ca_H}$. Uniformly on $\mathcal G$,
$p a_H D=O(\ell/d)=o(1)$; hence
$s_C(a_H)(1-s_C(a_H))=(1+o(1))p a_H z_C$. The missing cubic
mass in the seeded components has expectation on $\mathcal G$ at most
$(C_0/d^4)\E[\ind_{\mathcal G} S_4]=O(n)=o(nd^2)$.
Consequently the conditional variance of $D_k^*$ is asymptotic
in probability to $\alpha(h_H,k)^2 p a_H S_3\sim cw_q^2$.
The largest normalized summand on $\mathcal G$ is bounded by
$C\sqrt{d^5/n}\,\ell=o(1)$.
For each fixed characteristic-function argument, expansion of the
independent centered factors has total third-order error bounded by a
constant times this maximum times the sum of normalized variances.
This proves the conditional CLT given $\mathcal H,S,E$ in probability.
The conditional characteristic functions are bounded, so averaging over
$S$ and applying conditional Markov to the errors gives
\eqref{eq:qc-reference}. All bounds were uniform on the stated band.

If $Q$ first vanishes by $\lfloor H_0\rfloor$, then
$T_k\le H_0+M_1<\kappa n$ on $\mathcal G$ for large $n$. If instead
$Q$ remains positive there, the process reaches $\lfloor H_0\rfloor$.
At that rank the expected component mass with no seeds is at least
$phS_2-(ph)^2S_3/2$, hence exceeds $M_0$ by a fixed multiple of $n/d^3$
for $B_0$ large on the coefficient bands. Seeding a component only
increases this mass in the hit-array coupling; the all-unseeded variance
is $O(n/d)$. Thus the joint probability that $\mathcal G$ holds, the
process reaches $h=\lfloor H_0\rfloor$, and $r(h)\le M_0$ is $O(d^5/n)$:
on that event the all-unseeded mass is at most $M_0$, to which we
apply Chebyshev before restricting to passage. To apply
\eqref{eq:qc-late} at an environment-dependent budget,
sample a single independent uniform permutation of the vertices and
use its prefixes as seed sets. Union over its $n+1$ budgets gives at
most $2(n+1)^2e^{-c_5n/d^5}$ for the event that some closure size is in
$[M_0,\lceil\kappa n\rceil)$. This compares terminal sizes between
policies; no equality of their individual service orders is required.

Let $K_{\rm hit}$ be the first prefix size reaching the target. By
monotonicity $\{K_{\rm hit}\le k\}=\mathcal A_k$. The preceding bounds,
\eqref{eq:qc-reference}, and Gaussian continuity imply, for each fixed
$y$, that
$\Pr(K_{\rm hit}\le\lfloor k_H+yw_q\rfloor\mid\mathcal H)
\to\Phi(y/\sqrt c)$ in probability. Indeed each unconditional error
probability tending to zero also tends to zero conditionally in
probability. Write $U=(K_{\rm hit}-k_H)/w_q$, $V=(k_H-C_n)/w_q$.
Approximating $e^{itU}$ by step functions on a bounded interval and
then taking the Gaussian tail bound gives
$\E(e^{itU}\mid\mathcal H)\to\gamma(t):=e^{-ct^2/2}$ in $L^1$.
By Theorem~\ref{thm:er-window} applied for every fixed $x$,
$U+V\Rightarrow N(0,c)$. Since $V$ is $\mathcal H$-measurable,
\[
 |\E e^{it(U+V)}-\gamma(t)\E e^{itV}|
 \le\E|\E(e^{itU}\mid\mathcal H)-\gamma(t)|\longrightarrow0 .
\]
Now $\gamma(t)\ne0$, so the characteristic functions of $V$ tend to
one. Thus $(k_H-C_n)/w_q\to0$ in probability. In particular
\eqref{eq:qc-reference} and its terminal sign comparison apply at the
deterministic budget $a$ of \eqref{eq:qc-center}, by restriction to
$|a-k_H|\le Xw_q$ with $X>|x|+1$.

\subsection{A deadline before the minimum}
We now take independent $E_v\sim\mathrm{Exp}(1)$, independent of the
graph, thresholds, and seeds. A common physical time will allow two
edge configurations to be compared even if their service orders differ.
Keep $k=a$, $\ell=\log n$, $\Delta=H_0/\ell^2$ and put $A_0=H_0/\ell^5$.
For a fixed $J>3$, to be chosen large, set
\begin{gather*}
 \bar h=\lfloor h_H-J\Delta\rfloor,\quad
 h_l=\lfloor h_H-(J+1)\Delta\rfloor,\quad
 h_u=\lceil h_H-(J-1)\Delta\rceil,\\
 \psi(s)=\Psi(s,k_H),\qquad
 \tau=\sum_{0\le s<\bar h}\frac1{\psi(s)} .
\end{gather*}
These depend on $\mathcal H$ alone. By stationarity and the curvature
bounds, $\psi(s)\asymp(h_H-s)^2/H_0$ for $0\le s<h_H$.
For large $n$, $0<h_l<\bar h<h_u\le a_H$. Summing the inverse squares
and inverse fourth powers of the distances to $h_H$ gives
\begin{equation}\label{eq:qc-clockscales}
 \tau\asymp\ell^2,\qquad
 \min_{s\le h_u}\psi(s)\asymp H_0/\ell^4,\qquad
 \sum_{s<h_u}\psi(s)^{-2}=O(\ell^6/H_0).
\end{equation}
The two nominal clock sums between $h_l,\bar h,h_u$ are each at least
$c_J\ell^2$: each contains order $\Delta$ terms of order
$H_0/\Delta^2$. Constants may depend on the fixed $J$.

We retain only initial data for which these scales describe the individual
seed sample accurately. Define a mask $m=m(\mathcal H,S)$ to be one on
$\mathcal G$ when all the following inequalities hold, and zero otherwise:
\begin{align}
 |M_1-nq_1|&\le a_0 n/(C d^2\ell^2),&
 |S_2/n-1/c|&\le a_0/\ell^2,&
 |M_2/(nq_2)-1|&\le a_0/\ell^2,\notag\\
 |a-k_H|&\le A_0/C_m,&
 |k_+-aL/n|&\le A_0/C_m,&
 \sup_{h\le H_0}|e_S(h)|&\le d A_0/C_m.\label{eq:qc-mask}
\end{align}
Here $a_0>0$ is sufficiently small, and $C,C_m$ sufficiently large
and fixed. In particular the two relative errors $|cS_2/n-1|$ and
$|M_2/(nq_2)-1|$ can be bounded by $1/(64\ell^2)$.
Then $\mu_n:=\Pr(m=0)=o(1)$. Indeed
$\Var(M_1)=O(n/d)$ and $\Var(M_2)\le n$. Within the refined count
band, $\delta_{M_1}=c/d+O(a_0/(Cd\ell^2))$.
The conditional mean of $S_2/n$ is within
$O(a_0/(C\ell^2)+1/d+d^4/n)$ of $1/c$, and its conditional variance
is $O(d^4/n)$ by Lemma~\ref{lem:model-components}. This gives the
refined susceptibility band by Chebyshev, choosing $C$ first.
For the last three conditions use the center matching and
$A_0/w_q\asymp\sqrt{n/d^5}/\ell^5\to\infty$, the variance
$O(n/d^5)$ of $k_+$ on the initial bands, and \eqref{eq:qc-profile},
whose right side is $o(d A_0)$.

Let $h(t)$ and $r^{\rm act}(t)$ be the actual numbers of outside and
total original-vertex services by time $t$, including all component
completions at that time. Use exactly the caps of
\eqref{eq:ae-common-cap}:
\[
 t_0=\frac{cn}{q_2d^3},\qquad
 b_{\rm cap}=\left\lfloor(1-4/\log^2 n)
                  \min\!\left\{\rho_*,\frac{cn}{q_2d^3}\right\}
              \right\rfloor,\qquad
 K=\left\lceil\frac{K_0 n}{q_2d^4}\right\rceil ,
\]
with fixed $K_0$ sufficiently large that $K>H_0$. These quantities
and the deadline keep their original values in every deletion comparison.

\begin{lemma}[Counts at the common deadline]\label{lem:qc-deadline}
For every $(\mathcal H,S)$ passing \eqref{eq:qc-mask}, with probability
at least $1-\eta_n$ over $B,E$,
\[
       h_l\le h(\tau)<h_u<K,\qquad r^{\rm act}(\tau)\le b_{\rm cap},
\]
where
\[
 \eta_n=C(n+1)\exp[-c_7 n/(d^5\ell^{10})]
        +C\exp[-c_8 n/(d^4\ell^2)].
\]
In particular $n^j\eta_n\to0$ for every fixed $j$.
\end{lemma}
\begin{proof}
First keep $E$ fixed. Use the completed one-copy arrays. At any
$h\le h_u$, $Z_S(h)$ is a sum of independent centered component
variables of total variance at most $CpH_0S_3\le Cn/d$ and jump bound
$D\le C_A d^2\ell$. Bernstein at level $dA_0/C_m$, and a union over
ranks, bound its maximal failure by
$2(n+1)\exp[-c_9 n/(d^5\ell^{10})]$.
On its complement and the initial mask,
\[
  \sup_{h\le h_u}|r(h)-\rho(h,k_H)|\le C d A_0,\qquad
  r(h_u)\le R_0
\]
after taking $C_1$ in $R_0$ large enough. The term due to replacing
$a$ by $k_H$ in $\rho$ is at most $C A_0$. In the $J$ array, for
$r\le R_0$ the threshold-two count has variance at most $Cn/d^4$.
At level $A_0/C_m$, its centered maximum has failure probability
at most $2(n+1)\exp[-c_{10}n/(d^4\ell^{10})]$ by Bernstein and a union
over ranks. For thresholds at least three the endpoint count
is a sum of independent indicators with mean at most $Cn/d^6=o(A_0)$.
Bernstein bounds its probability of exceeding $A_0/C_m$ by
$2\exp(-c_{11}A_0)$, and monotonicity covers the whole interval.
All these tail bounds were obtained at deterministic ranks.

Off these exceptions, insert the bounds in \eqref{eq:qc-hybrid}.
The error from replacing $P_2(r)$ by $p^2r^2/2$ and including
the seeded threshold-two rows is $O(n/d^6+d^{-1}+n/d^8)=o(A_0)$.
Replacing $r$ by $\rho(h,k_H)$ in the quadratic costs
$O(np^2 R_0 d A_0)=O(A_0)$. The seed terms use both
$|k_+-aL/n|$ and $|a-k_H|$ from the mask. This gives
\[
           \sup_{h\le h_u}|Q(h)-\psi(h)|\le C' A_0 .
\]
By \eqref{eq:qc-clockscales}, the relative error is $O(1/\ell)$.
In particular all queues through $h_u$ are positive and these ranks are
actually reached.

For the timing step, keep the one-copy discrete service and mark history
but forget the numerical durations and times. Immediately after a service
and its component completions, active outside vertices have independent
rate-one residual exponential clocks. Indeed the minimum of independent
rate-one exponentials at a stage with $Q(s)$ such vertices is exponential
of rate $Q(s)$, independent of the uniform winning label. After removing
the winner, the other residuals are again independent rate-one
exponentials. New births at this same timestamp receive independent
durations. The next discrete update depends on the winner and the edge
marks, and does not inspect the waiting gap. Induction, or multiplying
these transition kernels, gives the clock times
$\sum_{s<h}Y_s/Q(s)$ through reached ranks conditional on the discrete
history, with independent $Y_s\sim\mathrm{Exp}(1)$. Independent fillers
may be adjoined to this discrete history. Equivalently, for this step one
may use as the good discrete event just that $h_u$ is reached and the
queue and rank bounds hold at its physical checkpoints: failure of this
event was bounded above using the arrays. This avoids conditioning
the clock on the values of any durations.

At $h_l,h_u$ the relative queue error shifts the nominal mean clock by
$O(\ell)$, while each endpoint has margin $\ge c_J\ell^2$ from $\tau$.
The weights $1/Q(s)$ have squared sum $O(\ell^6/H_0)$ and maximum
$O(\ell^4/H_0)$. For independent centered exponentials,
$\log\E e^{u(Y_s-1)}=-u-\log(1-u)\le C u^2$ for $|u|\le1/2$.
Chernoff therefore bounds either endpoint error by
$2\exp[-c_{12}\min\{\ell^4/(\ell^6/H_0),\ell^2/(\ell^4/H_0)\}]$.
The two endpoints bracket the deadline except with total cost
$4\exp[-c_{12}H_0/\ell^2]$.

It remains to verify the smaller of the two total-rank caps. At the
stationary point $M_2p^2\rho_*\rho_h(h_H,k_H)=1$, where
$\rho_h=1+pS_2-p^2S_3h_H$ and $p^2S_3h_H=O(1)$. The two-sided refined
$M_2,S_2$ bands thus give
$\rho_*/t_0=1+O(a_0/\ell^2+1/d)$. Decrease $a_0$ so that
$|\rho_*-t_0|\le t_0/(8\ell^2)$ for all large $n$. Writing
$u_0=t_0/\ell^2$, we obtain $\rho_*-b_{\rm cap}\le5u_0+1$.
On the above good discrete event, the lower bound $\rho_h\ge c_{13}d$
gives
\[
 r(h_u)\le\rho_*-c_{13}d[(J-1)H_0/\ell^2-1]+O(dA_0).
\]
Choose $J$ with $c_{13}(J-1)B_0q_*/c\ge8$. Since
$d+dA_0=o(u_0)$ and $u_0\to\infty$, $r(h_u)\le\rho_*-7u_0<b_{\rm cap}$.
Monotonicity of service counts now proves the lemma at the stated
deadline. The estimates for the discrete event were uniform in numerical
$E$; only the clock comparison averages the exponential durations.
\end{proof}

\subsection{A field on the original edges}
Write $\alpha=\alpha(h_H,a)$, $q_C(h)=1-s_C(h)$ and
$s_C(h)=(1-p)^{z_Ch}$. Write $I_C^{\rm act}(\tau)$ for actual
entry by time $\tau$. Define the actual and reference fields
\begin{align}
 X&=m\alpha\sum_{C\text{ unseeded}}z_C
   \frac{I_C^{\rm act}(\tau)-q_C(h(\tau))}{s_C(h(\tau))},&
 X^\sharp&=m\alpha Z_S(a_H),&
 Z(t)&=\E_S e^{itX/w_q}.\label{eq:qc-field}
\end{align}
Here $Z(t)$ fixes $\mathcal H,B,E$. There is no clock-success indicator
in $X$. The private array fillers, denoted by $\xi$, enter $X^\sharp$ only.

For each passing $\mathcal H,S$ and fixed $E$, define on the completed
$U$ columns
\[
 V_S(h)=\sum_{C\text{ unseeded}}z_C
          [I_C(h)-q_C(h)]/s_C(h).
\]
This is a martingale: the uncentered hit increment in column $h$,
given previous columns, has mean $(1-I_C(h-1))(1-(1-p)^{z_C})$
and variance at most $p z_C$. Subtract this mean and multiply by
$z_C/s_C(h)$ to get the component's martingale increment.
New columns are orthogonal across components conditionally on the past.
On the mask $\sup_C s_C(2K)^{-1}\le\exp(4KpD)\le2$ for large $n$,
since $p<1/2$ and $KpD=O(\ell/d)$.
Thus each column increment has conditional variance at most $Cp S_3$.

The deadline strip is contained in $[a_H-v,a_H]$ where
$v=\lceil C_J K/\ell^2\rceil=o(a_H)$. Doob's inequality from $a_H-v$
and the triangle inequality bound the expected squared supremum of
$\alpha[V_S(h)-V_S(a_H)]/w_q$ over this interval by
$C\alpha^2 v pS_3/w_q^2\le C_J/\ell^2$. At $a_H$, independence
across components gives
\begin{align*}
 \frac{\alpha^2}{w_q^2}\E|V_S(a_H)-Z_S(a_H)|^2
 &=\frac{\alpha^2}{w_q^2}\sum_{C\text{ unseeded}} z_C^2
   [s_C(a_H)^{-1}-1]^2 q_C(a_H)s_C(a_H)\\
 &\le C(KpD)^2\le C\ell^2/d^2 .
\end{align*}
Here $q_C(a_H)\le p a_H z_C$ and
$\alpha^2pS_3 K/w_q^2=O(1)$. At the reached ranks in the strip the
completed and actual component indicators agree. Outside the strip
bounded phases cost at most four in squared distance; on mask failure
both phases equal one. It follows, writing $\beta_n=\ell^{-2}+\ell^2/d^2$,
that for fixed $t$ and $u>0$,
\begin{align}
 \E|e^{itX/w_q}-e^{itX^\sharp/w_q}|^2
     &\le C_Jt^2\beta_n+4\eta_n=: \theta_n(t),\notag\\
 \Pr(|X-D_a^*|>uw_q)&\le\mu_n+\eta_n+C_J\beta_n/u^2 .
 \label{eq:qc-phasebridge}
\end{align}
These comparisons use the one-copy coupling and never take a derivative
of its error.

For the actual phase, let
$\mathcal D_B(Z)=p(1-p)\sum_e\E_{B_{-e}}|Z(B_{-e},1)-Z(B_{-e},0)|^2$,
at fixed $\mathcal H,E$. Theorem~\ref{thm:finite-energy} in Appendix~A
bounds this quantity using the full set of completing parents at
each birth. We record explicitly how to apply it. The fixed environment
consists of the labels and $H$, its untouched coordinates are the
original undirected $B_e$, and the fixed mask is \eqref{eq:qc-mask}.
A deletion suppresses specified whole components and outside labels,
without resetting seeds, the mask, either cap, the deadline, or durations.
For each passing seed set, Lemma~\ref{lem:qc-deadline} bounds
$\Pr_{B,E}(r^{\rm act}(\tau)>b_{\rm cap}\text{ or }h(\tau)\ge K)$
by $\eta_n$. The inverse bound just proved holds through $2K$.

For completeness let $\Gamma=\sum_{j\ge2} M_j
\binom{b_{\rm cap}-1}{j-1}p^j$. The leading term of
$(1+pS_2)\Gamma$ is at most
$(1-4/\ell^2)(1+pS_2)/\rho_h(h_H,k_H)
=(1-4/\ell^2)[1+O(1/d)]$ by exact stationarity. The sum from $j=3$
is at most $np(b_{\rm cap}p)^2 e^{b_{\rm cap}p}/2$ before multiplying
by $1+pS_2$. Its contribution is $O(d^{-2})$. Thus
$1-(1+pS_2)\Gamma\ge2/\ell^2$ for large $n$.
The appendix bound for the expected total number of additional
outside services, summed with the original-edge weights, is
$\Lambda=\Gamma(b_{\rm cap}+pS_2K)/[1-(1+pS_2)\Gamma]=O(K\ell^2)$.
The finite theorem uses the same uncapped actual field
\eqref{eq:qc-field}. Its right side is
$C_t\alpha^2pS_3(\Lambda+K)/w_q^2+Cn^2\eta_n$
with bounded inverse factors. If every seed set fails the mask, then $Z=1$ identically,
so that environment contributes zero energy.
Averaging over all environments gives
\begin{equation}\label{eq:qc-actualenergy}
          \E_{\mathcal H,E}\mathcal D_B(Z(t))
                  \le C_t(\ell^2+n^2\eta_n).
\end{equation}
In particular no payment proportional to $n^2\mu_n$ arises.

\subsection{Two seed trials on one graph}
\begin{proof}[Proof of Theorem~\ref{thm:er-qc}]
At fixed $\mathcal H,E$ the private input is $S$. The following algorithm
computes the actual phase except on the event already estimated by the
physical clock. Read $S$; if $m=0$, return one. Otherwise simulate the
actual exploration through $\tau$. Abort with output one immediately
before an individual service that would exceed $b_{\rm cap}$ total
services or $K$ outside services, including during a component
completion. Use fixed label rules and cache each original edge once.
A served vertex tests edges into unborn outside targets. An outside
service also tests edges into inactive components up to the first hit
in each. Complete all newly entered components before the next outside
service. On normal termination the read data determine $h(\tau)$ and
every $I_C^{\rm act}(\tau)$ and hence determine the phase exactly.
In case of ties, positive durations prevent any new outside birth from
serving at its own birth time. Components contacted in a batch are all
entered at that time; the fixed order yields the same timed closure.
If $\widehat\phi$ is the returned value and $\phi=e^{itX/w_q}$, then
$|\phi-\widehat\phi|^2\le4m\ind_{\{r^{\rm act}(\tau)>b_{\rm cap}
\ \text{or}\ h(\tau)\ge K\}}$. In particular its expectation over
$\mathcal H,B,E,S$ is at most $4\eta_n$.

We bound the maximum probability of querying any one original coordinate
at fixed $\mathcal H$ and fixed numerical $E$. For a passing sample and
a nonseed outside target $u$, delete $u$ before testing its incident
bits. Up to its own service the target has transmitted nothing. Erasing
its incoming reads, birth, and scheduled service leaves every earlier
exterior service unchanged. The two counters agree until that service,
so its actual completing parents occur in the bounded prefix of the
deleted exterior, including distinct vertices of the same component.
The exterior serves at most $b_{\rm cap}$ vertices, independent of
edges into $u$. Consequently the probability over $B$ that $u$ serves
in the capped query algorithm by the deadline, before abort,
is at most $\binom{b_{\rm cap}}2p^2$ since $R_u\ge2$.
Similarly delete a whole unseeded component $C$. Before first entry its
absence changes no exterior service, and its entering outside source
has already served even if the ensuing component completion aborts.
At most $K$ candidate outside sources occur in the deleted exterior,
independent of all its edges into $C$. The chance of a hit is at most
$Kpz_C$. Use the original mask, caps, and deadline for both deletions.
Averaging over private seeds (a failing sample queries nothing) adds at
most $a/n$ for an outside seed and $az_C/n$ for a seeded component.
Every tested edge has a served endpoint, and no ordinary--ordinary bit
needs testing. Thus, in any environment admitting a passing sample, the
maximum query probability is at most
\[
 \delta_B\le 2\left[a/n+\binom{b_{\rm cap}}2p^2\right]
                  +D(a/n+Kp)=O(\ell/d).
\]
Else it is zero. This bound is uniform in numerical $E$.

Lemma~\ref{lem:ae-private}, which proves the Fourier estimate for a
product of biased bits after averaging the private input, now gives, for
each integer $j\ge1$,
\[
 \Var_B Z(t)\le j(j+1)\delta_B+
       2\E_{B,S}|\phi-\widehat\phi|^2+\mathcal D_B(Z(t))/(j+1).
\]
Here complex variance means squared absolute deviation. The term for
degrees above $j$ uses the actual field, while approximation by the
algorithm is charged only in the low degrees. Taking
$j=\lfloor d^{1/4}\rfloor$, then averaging and using
\eqref{eq:qc-actualenergy}, bounds $\E\Var_B Z(t)$ by
$O(\ell/\sqrt d)+O_t(\ell^2/d^{1/4})+o(1)=o(1)$.

There are two further sources of randomness in the mean. The reference
mean $m^\sharp(\mathcal H)=\E_{B,S,\xi}(e^{itX^\sharp/w_q}\mid
\mathcal H,E)$ is exactly independent of numerical $E$ by the product
law for a single completed trial. Its difference from the conditional
characteristic function of $D_a^*/w_q$ is bounded by
$2\Pr(m=0\mid\mathcal H)$, so \eqref{eq:qc-reference} and boundedness
give $\E|m^\sharp-\gamma(t)|^2\to0$. Conditional Jensen in
\eqref{eq:qc-phasebridge} gives
$\E|\E_B Z(t)-m^\sharp|^2\le\theta_n(t)$.
Decomposing into the conditional mean and centered part yields
\begin{equation}\label{eq:qc-phaseL2}
                  \E|Z(t)-e^{-ct^2/2}|^2\longrightarrow0.
\end{equation}

The one-trial event $\mathcal A_a$ differs from
$\{x+X/w_q>0\}$ with probability $o(1)$. Indeed the terminal comparison
after \eqref{eq:qc-reference} reduces the event to the sign of the early
minimum. After division by $w_q$ this is
$(a-k_H)/w_q+D_a^*/w_q+o_P(1)=x+X/w_q+o_P(1)$ by center matching and
\eqref{eq:qc-phasebridge}. The reference limit is Gaussian, so the
limiting cost of a strip of width $2u$ about zero is at most
$2u/\sqrt{2\pi c}$, which vanishes as $u\downarrow0$.

On the same original graph, thresholds, and durations draw $S^{(1)},S^{(2)}$
independently. Their actual fields are independent conditional on these
data. Their joint characteristic function at $(t_1,t_2)$ is therefore
$\E[Z(t_1)Z(t_2)]$, which converges by \eqref{eq:qc-phaseL2} to
$\exp[-c(t_1^2+t_2^2)/2]$. The limiting fields are independent centered
normals. By the one-trial sign comparison applied to each marginal, the
success indicators have limiting first moment $q=\Phi(x/\sqrt c)$ and
limiting product moment $q^2$. The original terminal event is independent
of all durations and fillers. Thus these moments are exactly those of
$P_a(G,R)$ and $P_a(G,R)^2$ before taking limits. Expanding
$\E(P_a(G,R)-q)^2$ proves the theorem.
\end{proof}

\subsection{Residuals at the window}
At the same seed budget define
$\eta_{\rm res}(\kappa)=\Pr(\Bin(\lfloor\kappa n\rfloor,p)<R)$.
Then
\begin{align}
 \Pr(\mathcal A_a,\ n-T_a>n\eta_{\rm res}(\kappa)+n^{2/3})
      &\le e^{-2n^{1/3}},\notag\\
 \Pr(\mathcal A_a,\ T_a<n)&\le(n-a)\eta_{\rm res}(\kappa).
 \label{eq:qc-residual}
\end{align}
Indeed in the completed mark array the number of nonseed failures at
$\lfloor\kappa n\rfloor$ is binomial with mean
$(n-a)\eta_{\rm res}(\kappa)$. On passage to the target, every final
inactive vertex belongs to this set of failures. Apply Hoeffding and
the union bound before restricting to passage. If $\kappa<1/2$ and
$\limsup\eta_{\rm res}(\kappa)<1/2$, half activation and
$\mathcal A_a$ differ with probability $o(1)$.
Alternatively, if $\liminf q_2>1/2$, apply the theorem at an accessible
target strictly above half (taking a new uniform lower bound for $q_2$
if needed), and at one strictly below half; both have the same window.
If $\eta_{\rm res}(\kappa)\to0$, then the event
$T_a\ge\lceil n-n\eta_{\rm res}(\kappa)-n^{2/3}\rceil$ has the same
profile, and if $n\eta_{\rm res}(\kappa)\to0$, so does $T_a=n$.
For each such replacement the conditional probabilities differ by at
most the conditional probability of the symmetric difference, whose
second moment is at most its first. Hence each conclusion holds also
in $L^2(G,R)$. For example, if $0<\rho<\kappa$ and
$\Pr(R>\rho d)=\tau_n$, binomial Chernoff gives
$\eta_{\rm res}(\kappa)\le\tau_n+e^{-c_{\rho,\kappa}d}$.
Since $d\gg\log n$, $\tau_n=o(1)$ suffices for the almost-full
conclusion and $n\tau_n=o(1)$ for full activation. A positive mass at
threshold $n$ can remain inactive except for its seeds. This is why the
unconditional target in the two theorems is the accessible $\kappa$.

\section{Ignition windows for prescribed degrees}\label{sec:prescribed-windows}

On a uniform simple graph with prescribed degrees, the branching deficit can
approach zero even at fixed $c$. This changes which part of the exploration
determines the ignition probability. With a well-separated positive deficit,
only the random height at the bottom of the deterministic barrier survives
in the limit. Closer to zero the entire path across the barrier contributes.
For thresholds in $\{1,2\}$ the two limits and their sequential
interpolation for half activation on the prescribed simple graph are due to
\citet[Theorems~2.1 and 2.2 and Corollary~2.3]{FBv1}. Here the barrier
is restricted to an accessible exposure interval, and the higher-threshold
vertices contribute a separate random loss and a terminal residual.

Fix a deterministic list of positive integers $d_i$ with sum $M=nd$,
$d\to\infty$ and $|d_i-d|\le C\sqrt d$. Assign iid positive, almost surely finite
integer thresholds with $q_1=(1-c/d)/d$ and $q_2\ge q_*>0$, and draw an
independent uniform set $A_0$ of $a$ seeds. The constants $c,C,q_*$ are
fixed. The rest of the threshold law may vary with $n$.
Lemma~\ref{lem:p-barrier} and the independent-clock and seed estimates
\eqref{eq:pw-loss}--\eqref{eq:pw-seed} hold for every such list,
with either parity of $M$, regardless of graphicality and without a
further growth restriction on $d$. For the three terminal laws, the
physical exploration and its transfer, we additionally assume that $M$
is even and the list is graphical. The target graph is then uniform
simple with this list and independent of the labels and seeds.
Fix $0<\beta<\min(q_*,1/2)$ and $0<\kappa<q_*$, and write
$\mathcal I_a=\{T_a\ge\lceil\kappa n\rceil\}$. Probabilities in the
theorems average over the graph, thresholds and seeds. With $D$ distributed
as the degree of a uniform vertex and $g(j)=\Pr(R\le j)$, set
\[
 F(z)=F_P(z)=\frac{1}{d}\mathbb E[Dg(\operatorname{Bin}(D-1,z))],
 \quad b=1-q_1\frac{\mathbb E(D)_2}{d},
 \quad K=k_2=(q_2-q_1)\frac{\mathbb E(D)_3}{d}.
\]
The binomial draw is conditional on $D$. Define the exact barrier and the
two fluctuation scales by
\begin{align}
 \alpha_\beta&=\max_{0\le z\le\beta}\frac{z-F(z)}{1-F(z)},
 & a_0&=(n/K)^{1/3}, & \lambda&=b a_0, \label{eq:pw-center}\\
 t_b&=b/K,& w&=\sqrt{nt_b},& \Lambda&=nb^3/K=\lambda^3
 \quad(b>0). \nonumber
\end{align}

\begin{theorem}[Gaussian window]\label{thm:p-gaussian}
If $b>0$ and $\Lambda\to\infty$, then
\[
 \sup_{a\in\{0,\ldots,n\}}\left|
 \Pr(\mathcal I_a)-\Phi\!\left(\frac{a-n\alpha_\beta}{w}\right)\right|\to0 .
\]
Here $\Phi$ is the standard normal distribution function.
\end{theorem}

For standard Brownian motion $B$, let
\[
 p(x,\ell)=\Pr\!\left(\inf_{s\ge0}\{x+B(s)-\ell s+s^2/2\}>0\right)
 \quad(x>0),\qquad p(x,\ell)=0\quad(x\le0).
\]
\begin{theorem}[Brownian window]\label{thm:p-brownian}
Suppose $d^4/n\to0$. If $\lambda\to\ell\in\mathbb R$ and $a/a_0\to x>0$,
then $\Pr(\mathcal I_a)\to p(x,\ell)\in(0,1)$. For bounded $|\lambda|$,
$a/a_0\to0$ gives $\Pr(\mathcal I_a)\to0$, and $a/a_0\to\infty$ gives
$\Pr(\mathcal I_a)\to1$.
\end{theorem}

\begin{corollary}[Sequential approximation]\label{cor:p-sequential}
If $d^4/n\to0$ and $\lambda\ge-L_0$ for a fixed $L_0<\infty$, then
\[
 \sup_{a\in\{0,\ldots,n\}}\left|
 \Pr(\mathcal I_a)-
 p\!\left(\frac{a-n\alpha_\beta}{a_0}+\frac{\lambda_+^2}{2},\lambda\right)
 \right|\to0 .
\]
\end{corollary}

\subsection{Shape of the empirical barrier}

\begin{lemma}\label{lem:p-barrier}
There are constants $\epsilon,m>0$, depending only on the fixed model
parameters and $\beta$, such that eventually $K\asymp d^2$, $|b|=O(1/d)$,
$K/2\le F''\le3K/2$ on $[0,\epsilon/d]$, and $F-z\ge m$ on
$[\epsilon/d,\beta]$. For $b\le0$ the unique maximizer in
\eqref{eq:pw-center} is zero and $\alpha_\beta=0$. For $b>0$ it is a
unique point $\hat z$ with
\[
 \hat z=\frac bK[1+O(b/d)],\qquad
 \alpha_\beta=\frac{b^2}{2K}[1+O(b/d)] .
\]
Both relative error bounds are uniform down to arbitrarily small positive
$b$. Put $h_\alpha(z)=\alpha+(1-\alpha)F(z)-z$. For $b>0$,
$h_{\alpha_\beta}(\hat z)=h'_{\alpha_\beta}(\hat z)=0$ and, on
$[0,\epsilon/d]$,
\[
 K(z-\hat z)^2/8\le h_{\alpha_\beta}(z)\le 3K(z-\hat z)^2/4 .
\]
For either sign of $b$, $F(z)-z\ge Kz^2/8$ when
$8b_+/K\le z\le\epsilon/d$.
\end{lemma}
\begin{proof}
Writing $v=\operatorname{Var}(D)/d$, expansion gives
$b=(c+1-v)/d+c(v-1)/d^2$ with $v\le C^2$. The degree envelope and
$q_2\ge q_*$ give $K\asymp d^2$. Differentiating the binomial polynomial
of degree $k$ replaces $g$ by its forward difference and multiplies by
$k$ while reducing the binomial degree by one. Three iterations, with
$|\Delta^3g|\le8$, give $|F'''|\le8(\max_i d_i)^3\le64d^3$.
The first two iterations at zero give $F'(0)=1-b$ and $F''(0)=K$.
Choose $\epsilon$ small enough for the claimed bounds on $F''$.

For $j=D-1$, the probability of exactly two successes at $z=\epsilon/d$
is bounded below by $\epsilon^2 e^{-4\epsilon}/16$, uniformly for large $d$.
Consequently $F(\epsilon/d)$ is bounded away from zero. At $z=L/d$ the
probability of fewer than two successes is at most $(1+2L)e^{-L/3}$ for
each fixed $L$ and large $d$. Choose $L$ so that
$q_*[1-(1+2L)e^{-L/3}]>(\beta+q_*)/2$. Monotonicity on
$[\epsilon/d,L/d]$ and $[L/d,\beta]$ now gives the two positive margins.

The denominator $1-F(z)$ is positive for $z<1$ by the zero-mark event.
The sign of the derivative of the quotient is that of
$J(z)=1-F(z)-(1-z)F'(z)$, with $J(0)=b$ and $J'=-(1-z)F''$.
Thus $J$ decreases on the local interval and $J(\epsilon/d)<0$.
Beyond it the quotient is negative. This proves uniqueness in both cases.
For $b>0$ the equation
$b=\int_0^{\hat z}(1-t)F''(t)\,dt$ first yields
$2t_b/3\le\hat z\le4t_b$. On this interval the integrand differs from
$K$ by $O((K+d^3)t)$, giving $\hat z/t_b=1+O(dt_b)$.
In the numerator at $\hat z$, Taylor expansion gives
\[
 \hat z-F(\hat z)=Kt_b^2/2-K(\hat z-t_b)^2/2+O(d^3\hat z^3).
\]
Since $F'=O(1)$ there, division by $1-F(\hat z)=1+O(t_b)$ gives the
asserted relative error $O(dt_b)=O(b/d)$. At the maximizer the identities
$1-\alpha_\beta=(1-\hat z)/(1-F(\hat z))$ and $J(\hat z)=0$ give the
double zero. Integrating $h''_{\alpha_\beta}=(1-\alpha_\beta)F''$ twice
from $\hat z$ proves the quadratic bounds. Integration from zero gives
$F(z)-z\ge-bz+Kz^2/4$, proving the last assertion.
\end{proof}

\subsection{Clock fluctuations through extinction}

For any list satisfying the local assumptions, attach $d_i$ independent
unit-rate exponential clocks to vertex $i$, independently across vertices
and independently of the labels and seeds. Put $z_u=1-e^{-u}$, let
$X_i(u)$ count the original clocks at $i$ that ring by $u$, and define
\[
 Y_i(u)=(d_i-X_i(u)){\bf1}_{\{X_i(u)<R_i\}},\qquad
 H(u)=\sum_{i\notin A_0}Y_i(u).
\]
These variables and their mean $\bar H(u)=\mathbb E H(u)$ are defined
directly on the list; the mean averages the original clocks, labels and
uniform seed set.

For the physical process now assume an even sum and a graphical list.
Use the pairing exploration of Lemma~\ref{lem:fm-clocks}, with physical
extinction time $\tau$. With one active half-edge reserved, the next ring
of an unreserved end identifies its partner. The choice of reservation
uses only the information already revealed. Memorylessness makes each
partner uniform and its waiting time independent of its identity.
Given labels and seeds, the explored matching followed by uniform completion
is therefore a uniform pairing. Each paired partner end delivers one mark,
so parallel edges count with multiplicity in this exploration; conditioning
on simplicity gives the distinct-neighbour rule. The $X_i$ continue to
count original rings even on ends removed by hand.
An inactive end is never reserved. Up to activation the original rings at
its vertex coincide with the partner marks. After activation its original
count stays above threshold. Thus $H$ counts the inactive ends through
extinction. At extinction all actual unmatched ends belong to inactive
vertices, so uniform completion cannot activate another vertex. In
particular the stopped active set is the closure.

Let $J(u)$ count real pairings and let $W=M-1-2J$ count free ends other
than the reservation. With a fictitious final reservation,
$Q=W-H$ satisfies $Q\ge0$ before extinction and $Q(\tau)=-1$. Indeed at
any completed pairing the number of available active ends before the next
reservation is either positive or zero, the latter giving precisely $-1$.
For $a=0$ use $T_0=0$ directly. The latent variable $H$ still has a value
after $\tau$. The identity
$\mathbb E[(k-X){\bf1}_{\{X<R\}}]=k(1-z)\Pr(\operatorname{Bin}(k-1,z)<R)$
for $X\sim\operatorname{Bin}(k,z)$ gives
\begin{equation}\label{eq:pw-drift}
 D_a(u):=Me^{-2u}-\bar H(u)=nd(1-z_u)h_{a/n}(z_u).
\end{equation}
We also use $D_a$ for real $a$ by this affine formula.

In the physical filtration $J$ has intensity $W(u-)$ up to $\tau$. The
martingale $e^{2(u\wedge\tau)}W(u\wedge\tau)-(M-1)$ is the integral of
$-2e^{2s}$ against the compensated counting process. For
$r\le U=-\log(1-\beta)$ its jumps have size at most $2e^{2r}$ and its
predictable quadratic variation is at most $4e^{4r}Mr$. Hence, with
$V_r=\sup_{u\le r\wedge\tau}|W(u)-Me^{-2u}|$,
\begin{equation}\label{eq:pw-free}
 \mathbb E V_r^2\le C(Mr+1),\qquad
 \Pr(V_r>1+t)\le2\exp[-c_1t^2/(Mr+t)] .
\end{equation}
The first inequality follows from Doob's inequality. For the second,
a compensated counting integral with jump sizes $|j|\le j_0$ and
bracket at most $v$ has one-sided maximal tail
$\exp[-t^2/(2(v+j_0t/3))]$. Indeed, exponentiating the integral
subtracts the compensator of $e^{\gamma j}-1-\gamma j$, bounded by
$\gamma^2 v/[2(1-\gamma j_0/3)]$ for $0<\gamma j_0<3$. Stopping the
exponential supermartingale at a crossing and taking
$\gamma=t/(v+j_0t/3)$ gives the bound, also for the negative integral.
Future original rings are not revealed in this filtration.

\begin{lemma}[A maximal inequality for monotone paths]\label{lem:p-path}
For independent nonnegative nondecreasing c\`adl\`ag paths $L_i$ on
$[l,r]$ with $L_i(l)=0$ and square-integrable endpoints,
\[
 \mathbb E\sup_{l\le u\le r}
 \left|\sum_i(L_i(u)-\mathbb E L_i(u))\right|^2
 \le16\sum_i\mathbb E L_i(r)^2 .
\]
The same inequality holds after replacing each path by its increments
from any fixed left endpoint.
\end{lemma}
\begin{proof}
For fixed paths $f_i$ put $c_i=f_i(r)$ and omit indices with $c_i=0$.
With independent uniform variables $U_i$,
$f_i(u)=\mathbb E_U[c_i{\bf1}_{\{U_i\le f_i(u)/c_i\}}]$.
Given the $U_i$, each indicator turns on once. Order the indices by
their turning times, breaking ties arbitrarily. For independent signs
$\varepsilon_i$, the signed sum of these weighted indicators at any
time is a partial sum in that order. Conditional Jensen followed by the
$L^2$ maximal inequality for those partial sums gives
\[
 \mathbb E_\varepsilon\sup_u|\textstyle\sum_i\varepsilon_i f_i(u)|^2
 \le4\sum_i c_i^2 .
\]
Now center using independent copies $L_i'$. Jensen bounds the squared
centered supremum by its expectation with $L_i-L_i'$ inside. Independent
exchanges of the copies allow multiplication of the differences by
independent signs. The squared triangle inequality for the two signed
sums contributes a factor four, proving the claim. All suprema are
measurable by right continuity and inclusion of the right endpoint.
\end{proof}

Return to the independent clocks on an arbitrary list under the local
assumptions. Conditional on the seed set, decompose the loss exactly as
$d_i-Y_i=A_i+Z_i$, where, suppressing the time argument,
\[
 A_i=d_i{\bf1}_{\{R_i=1,\ X_i\ge1\}},\qquad
 Z_i={\bf1}_{\{R_i\ge2\}}\big[X_i+(d_i-X_i){\bf1}_{\{X_i\ge R_i\}}\big].
\]
Both paths are nondecreasing, including when $R_i>d_i$.
For any family $L_i$ let $S_L=\sum_{i\notin A_0}(L_i-\mathbb E L_i)$
where the centering in each summand averages its clocks and label.
Uniformly in the seed identities, Lemma~\ref{lem:p-path} gives
\begin{align}
 \mathbb E\!\left[\sup_{l\le u\le r}|S_A(u)-S_A(l)|^2\mid A_0\right]
    &\le Cnd^2(r-l),\nonumber\\
 \mathbb E\!\left[\sup_{l\le u\le r}|S_Z(u)-S_Z(l)|^2\mid A_0\right]
    &\le Cn(d+d^4r)(r-l). \label{eq:pw-loss}
\end{align}
Indeed the leading squared increment at degree $k$ has expectation
$k^2q_1(e^{-kl}-e^{-kr})\le q_1k^3(r-l)$. For the remainder put
$\Delta X=X(r)-X(l)$, $\delta=z_r-z_l$. A threshold crossing with $R\ge2$
requires $\Delta X\ge1$ and $X(r)\ge2$, so its indicator is bounded by
$\Delta X(X(r)-1)$. The increment is at most $\Delta X$ plus $k$ times
that indicator. Counting ordered pairs of distinct clocks gives
$\mathbb E[\Delta X(X(r)-1)]=(k)_2\delta z_r$ and
$\mathbb E(\Delta X)^2=k\delta+(k)_2\delta^2$. Thus its second moment
is at most $2k\delta+4k^4 z_r\delta$, as required. These bounds average
over the original clocks and thresholds without conditioning on survival.

For $m_A=\mathbb E(H\mid A_0)$, let $\Delta=\max_i d_i$ and let
$r_D=O(\sqrt d)$ be the number of distinct degrees. Two bounds for the
seed contribution will serve different scales. The first averages over
the uniform seed sample; the second holds for each choice of its identities:
\begin{align}
 \mathbb E\sup_{u\le r}|m_A(u)-\bar H(u)|^2&\le \Delta^2 r_D a,\nonumber\\
 \sup_{u\le r}|m_A(u)-\bar H(u)|&\le C a(\sqrt d+dr+d^3r^2).
 \label{eq:pw-seed}
\end{align}
For the first, write the discrepancy as the sum over degree classes of
minus the centered seed count times the class mean $\mathbb EY_i(u)$.
The sum of the hypergeometric count variances is at most $a$.
Cauchy--Schwarz and $0\le Y_i\le\Delta$ give the bound. For the second,
the degree sum of any $a$ seeds differs from $ad$ by at most $Ca\sqrt d$.
The expected loss at degree $k$ is at most
$q_1k^2 z+kz+k^3z^2/2$ by the first two factorial moments of $X$, giving
the stated deterministic error after subtraction of its seed average.

\subsection{Comparison of early histories under simplicity}

The following comparison applies to the physical history, including the
extinction decision. Its short time scale is essential since the probability
of a simple pairing can be exponentially small in $d^2$.

\begin{lemma}\label{lem:pw-transfer}
Suppose $d^3/n\to0$, take $m=o(n/d)$ and expose at most $m$ pairs, choosing
each first end predictably. The total variation distance between the
exposed histories of a uniform pairing and of its law conditioned on
simplicity is $O(md/n+d^3/n)$. The histories may include all thresholds,
the seeds, and independent exponential waiting innovations. In particular
an event in the physical history through time $h$, with
$m=\lceil4Mh\rceil\to\infty$, has probabilities differing by
$O(md/n+d^3/n+e^{-c_1m})$.
\end{lemma}
\begin{proof}
Fix the labels, seeds and innovations; after physical stopping, reveal
predictably chosen pairs if necessary to reach exactly $m$. For residual
degrees $r_i$ of even sum $L=M-2m$, the enumeration estimate of
Lemma~\ref{lem:model-simple} gives
\[
 \log\Pr(\text{residual pairing simple})=-\nu_r/2-\nu_r^2/4
              +O(\Delta^4/L),\qquad \nu_r=L^{-1}\sum_i(r_i)_2 .
\]
Indeed the domain in \cite[Lemma~5.1, p.~379]{McKW91} is
$1\le(\max_i r_i)^3=o(L)$, here ensured by $\Delta^3/L=O(d^2/n)$
and $L\ge M/2$. In the formula there, each remaining term is
$O(\Delta^4/L)$ by $\sum_i(r_i)_j\le L\Delta^{j-1}$. Apply the same
formula initially with $\nu=M^{-1}\sum_i(d_i)_2$. Since $k_i=d_i-r_i$
satisfies $\sum_i k_i=2m$,
\[
 \nu-\nu_r=\frac{\sum_i k_i(2d_i-k_i-1)-2m\nu}{L}=O(m\Delta/M).
\]
The log ratio of the two simplicity probabilities is therefore
$O(m\Delta^2/M+\Delta^4/M)$ uniformly in the removals.

If the exposed history is simple, its completion must also avoid every
exposed vertex pair $uv$. In a uniform residual simple graph the probability
of the edge $uv$ is at most $r_ur_v/(L-8\Delta^2)$. To see this, from a graph
containing $uv$ choose an oriented edge $xy$ and replace $uv,xy$ by $ux,vy$.
Exclude incidences with $u,v$ and choices with $ux$ or $vy$ already present.
At most $4\Delta+2\Delta^2\le8\Delta^2$ orientations are excluded.
Each graph without $uv$ permits at most $r_ur_v$ inverse choices, so counting
the switches proves the bound. The conditional chance of any forbidden
edge is $O(m\Delta^2/L)$. An initially nonsimple history has unconditioned
probability $O(m(\Delta+\Delta^2)/(L-1))$, since at each reservation the
forbidden partner ends are on its own vertex or on an exposed neighbor.
On a simple history the conditioning density is the residual/initial
simplicity ratio times the probability of avoiding the forbidden edges.
It is zero on a nonsimple history. Integration of its deviation from one
gives the asserted distance. The estimate is uniform in the external
data, whose marginal law is unchanged since the full pairing is uniform
given those data.

The waiting times during exploration have representation
$E_j/(M-1-2j)$ after $j$ pairs, with independent unit exponentials $E_j$.
Include the next waiting innovation after the cap. Overflow by $h$ can
thus be decided by the capped history, before revealing another partner.
Up to extinction the rate is at most $M$, so overflow has probability
at most $\Pr(\operatorname{Pois}(Mh)\ge m)\le e^{-c_1m}$ under pairing.
Under simplicity this increases by at most the history distance. Comparing
the event on histories without overflow gives the last assertion.
\end{proof}

\subsection{Localization at a positive deficit}

Assume the hypotheses of Theorem~\ref{thm:p-gaussian}. Since
$\Lambda\le Cn/d^5$, we have $d^4/n\to0$. For now fix $X<\infty$ and
consider $x=(a-n\alpha_\beta)/w$ with $|x|\le X$. Lemma~\ref{lem:p-barrier}
gives $n\alpha_\beta/w\sim\sqrt{\Lambda}/2$ and
$a=O_X(nb^2/K)=o(n)$. Put $\sigma=dw$, $u_s=-\log(1-st_b)$ for
$0\le s\le16$, and $\hat s=\hat z/t_b\to1$. Write $u_G=u_{16}$.
Equations~\eqref{eq:pw-drift} and Lemma~\ref{lem:p-barrier} give
\begin{equation}\label{eq:pw-penalty}
 \frac{D_{n\alpha_\beta}(u_s)}{\sigma}
       \ge c_1\sqrt\Lambda(s-\hat s)^2,\qquad
 \frac{D_a(u_s)-D_{n\alpha_\beta}(u_s)}{\sigma}=x+O_X(t_b).
\end{equation}
The second formula uses the exact sensitivity $d(1-z)(1-F(z))$ and
$F'=O(1)$ on this interval.

Conditional on $A_0$, the leading field
$\mathcal A(s)=S_A(u_s)/\sigma$ is a centered sum of weighted indicators
with respective hit probabilities
$p_i=q_1(1-(1-st_b)^{d_i})$. At $\hat s$ these equal
$q_1d_i\hat z[1+O(d\hat z)]$. The variance is
$\sigma^{-2}\sum_{i\notin A_0}d_i^2p_i(1-p_i)=1+o(1)$, uniformly in
seed identities. Indeed
\[
 \frac{q_1}{nd^2}\sum_i d_i^3=1+O(d^{-1}),
\]
by expanding the cube about the exact mean, and removing $a$ terms costs
$O(a/n)$. Also $\hat z/t_b\to1$. Each centered summand has absolute value
at most $\Delta/\sigma=O(1/w)\to0$, since $w=\sqrt\Lambda/b$.
The independent triangular-array central limit theorem gives
$\mathcal A(\hat s)\Rightarrow N(0,1)$ for every such sequence of seed sets.

By \eqref{eq:pw-loss}, since $du_s/ds\le2t_b$,
$\mathbb E\sup_{s\le16}|\mathcal A(s)|^2=O(1)$ and
\[
 \mathbb E\sup_{|s-\hat s|\le\delta}
       |\mathcal A(s)-\mathcal A(\hat s)|^2=O(\delta).
\]
For the two-sided interval apply the increment estimate from its left
endpoint and use the triangle inequality. The sum of the squared maximal
errors from $Z$, seed composition, and the stopped free ends, all in
units $\sigma^2=nd^2t_b$, is bounded by
\[
 C_X\big(d^{-1}+d^2t_b+r_Da/(nt_b)+\sigma^{-2}\big)=o(1).
\]
This follows from \eqref{eq:pw-loss}, \eqref{eq:pw-seed} and
\eqref{eq:pw-free}; in particular $r_Da/(nt_b)=O_X(r_Db)=o(1)$.
For $Y(s)=(Me^{-2u_s}-H(u_s))/\sigma$ the centered leading noise has
sign $+\mathcal A$. Take $\delta=\Lambda^{-1/8}$. Outside this
neighborhood of $\hat s$ the penalty in \eqref{eq:pw-penalty} grows at
least as $\Lambda^{1/4}$, against tight maximal noise. Inside it the leading
noise changes by $o_{\Pr}(1)$ and the nonnegative penalty attains zero
at $\hat s$. Thus
\[
 \inf_{s\le16}Y(s)=x+\mathcal A(\hat s)+o_{\Pr}(1).
\]
With $e_n=(V_{u_G}+1)/\sigma=o_{\Pr}(1)$, the physical queue gives
\begin{equation}\label{eq:pw-sandwich}
 \{\inf Y>e_n\}\ \subset\ \{\tau>u_G\}\
       \subset\ \{\inf Y\ge-e_n\}.
\end{equation}
The first inclusion tests the queue at an actual extinction time. The
second uses $Q\ge0$ throughout on survival. Normal continuity gives
$\Pr_{\rm pair}(\tau>u_G)=\Phi(x)+o(1)$ uniformly on $|x|\le X$:
otherwise a violating sequence has a convergent $x$ subsequence to which
the same bounds apply. No lower bound on the speed of divergence of
$\Lambda$ entered this comparison.

\subsection{The compact physical clock in the Brownian window}

Suppose now that $d^4/n\to0$, $\lambda\to\ell\in\mathbb R$, and
$a/a_0\to x>0$. Put $b_0=1/a_0$, $u_0=(nK^2)^{-1/3}$ and $G=da_0$.
We will use $Ku_0=b_0$, $nu_0=a_0^2$, $nKu_0^2=a_0$,
$a_0u_0=1/K$, and $nK^2u_0^3=1$. Fix $R_0<\infty$.
Conditional on any seed set of this size, consider
$L_n(s)=S_A(u_0s)/G$, $0\le s\le R_0$. With
$p_i(u)=q_1(1-e^{-d_i u})$ its covariance at $s,t$ is
\[
 G^{-2}\sum_{i\notin A_0}d_i^2
    [p_i(u_0(s\wedge t))-p_i(u_0s)p_i(u_0t)].
\]
On the compact interval $p_i(u)=q_1d_i u[1+O(d u_0R_0)]$.
The degree-cube computation above, $nu_0=a_0^2$, and
$G^{-2}\sum_i d_i^2 O_{R_0}(u_0^2)=O_{R_0}(u_0)$ give the limit
$s\wedge t$. Each summand in a fixed linear combination of field values
is bounded by a constant times $\Delta/G=o(1)$. The independent
triangular-array central limit theorem, applied to each linear combination,
gives Brownian finite-dimensional distributions.

To prove tightness, use the filtration observing only the first-hit
indicators $I_i(u)={\bf1}_{\{R_i=1,\ X_i(u)\ge1\}}$ on nonseeds.
Their hazards are $h_i(u)=p_i'(u)/(1-p_i(u))\le C$. In this filtration
the threshold labels have not been revealed. The processes
\[
 M_i(u)=I_i(u)-\int_0^u (1-I_i(t))h_i(t)\,dt
\]
are independent martingales, and $I_i-p_i=M_i-\int_0^\cdot
h_i(t)(I_i(t)-p_i(t))\,dt$. Since $\mathbb E|I_i(t)-p_i(t)|\le Ct$,
the martingale $\mathcal M(s)=G^{-1}\sum_{i\notin A_0}d_iM_i(u_0s)$
differs from $L_n$ by expected supremum at most
$C_{R_0}ndu_0^2/G=O_{R_0}(1/K)$. The jumps of $\mathcal M$ have size
at most $j_n=\Delta/G\to0$ almost surely, and its predictable bracket
density in $s$ is bounded by $Cu_0\sum_i d_i^2/G^2\le C'$.
On a mesh cell of length $\delta$ the exponential estimate proved for
\eqref{eq:pw-free} bounds its maximal departure from the left endpoint
by $\varepsilon$ except with probability
$2\exp[-\varepsilon^2/(2(C'\delta+j_n\varepsilon/3))]$.
Sum over at most $R_0/\delta+1$ cells, take $\limsup_n$, then let
$\delta\downarrow0$. Points at distance at most $\delta$ lie in the same
or adjacent cells, so this proves tightness with continuous limits.
Together with the finite-dimensional limits it gives $L_n\Rightarrow B$
on every fixed compact, uniformly in the permitted seed identities.

The normalized squared maximal error from $Z$ is
$O_{R_0}(d^{-1}+d^2u_0)$ by \eqref{eq:pw-loss}. The deterministic seed
error divided by $G$ is $O_{R_0}(d^{-1/2}+u_0+d^2u_0^2)$, and the
stopped free-end error divided by $G$ has second moment
$O_{R_0}(d^{-1}+G^{-2})$. All vanish. In \eqref{eq:pw-drift} use
$F(z)=(1-b)z+Kz^2/2+O(d^3z^3)$ and
$z_{u_0s}=u_0s+O_{R_0}(u_0^2)$. The cubic error in queue units $G$
is $O_{R_0}((d^3/K)u_0)$ and the seed, exponential and coordinate errors
are $O_{R_0}((1+|\lambda|+a/a_0)u_0)$. Thus
\begin{equation}\label{eq:pw-functional}
 \frac{Me^{-2u_0s}-H(u_0s)}{G}
 \ \Rightarrow\ Z_{x,\ell}(s):=x+B(s)-\ell s+s^2/2
 \quad(0\le s\le R_0).
\end{equation}
For $x>0$ the minimum of this limit has no atom at zero. For completeness,
on a finite interval a deterministic continuous drift derivative $f$ gives
the strictly positive density
$\exp(\int f\,dB-\tfrac12\int f^2)$ with mean one. Gaussian exponential
tilting at finitely many observation times translates the mean by
$\int_0^s f$ and leaves the covariance unchanged, so the path laws
are equivalent. Apply this with $f(s)=s-\ell$ and use the reflection
principle for the minimum of ordinary Brownian motion. The inclusions
\eqref{eq:pw-sandwich} now hold on this interval with error
$(V_{R_0u_0}+1)/G$. It follows that
\begin{equation}\label{eq:pw-compact}
 \Pr_{\rm pair}(\tau>R_0u_0)\longrightarrow
 p_{R_0}(x,\ell):=\Pr(\min_{s\le R_0}Z_{x,\ell}(s)>0).
\end{equation}

\subsection{From the local window to a macroscopic cascade}

We next extend the physical survival comparison to a time at which
concentration can absorb the simplicity cost. For both windows let
\[
 J_0=d^2+\log(n+2),\quad \xi=KJ_0/n,\quad
 \theta=\xi^{1/6},\quad h_0=\theta/K,\quad q_0=h_0/u_0,\quad
 \Psi=nK^2h_0^3 .
\]
Under $d^4/n\to0$, $\xi\to0$ and
\[
 q_0^3=\Psi=\sqrt{nJ_0/K},\qquad
 \Psi/J_0=\xi^{-1/2}\to\infty,\qquad d^2h_0=o(1).
\]
Take $h_*=h_0$ in the Brownian window and $h_*=\max(h_0,u_G)$ in
the Gaussian window. In both cases $d^2h_*=o(1)$.
With $m=\lceil4Mh_*\rceil$, we have $m\to\infty$ since
$ndh_0=da_0^2q_0$, and $md/n=o(1)$. Lemma~\ref{lem:pw-transfer} applies
to all physical survival events up to $h_*$, including differences of two
such events, with error $o(1)$. Define $E_*=\{\tau>h_*\}$.

\paragraph{The intermediate time interval.}
Write $u_\epsilon=-\log(1-\epsilon/d)$. Lemma~\ref{lem:p-barrier} and
\eqref{eq:pw-drift} give
\begin{equation}\label{eq:pw-margins}
 D_a(u)\ge c_1 ndKu^2
 \quad(8b_+/K\le z_u\le\epsilon/d),\qquad
 D_a(u)\ge c_1 nd\quad(u_\epsilon\le u\le U).
\end{equation}
These hold for all $a\ge0$ in the seed range because adding seeds increases
$D_a$. The first applies from $u_G$ in the Gaussian window and from
$R_0u_0$ in the Brownian window if $R_0$ is a sufficiently large fixed
multiple of $1+\sup_n|\lambda|$. On a dyadic interval starting at $h$
where the first bound applies, a stop requires a deviation of order
$ndKh^2$. Apply \eqref{eq:pw-loss}, \eqref{eq:pw-seed} and
\eqref{eq:pw-free} up to $2h$ and use Chebyshev's inequality. The resulting
bound for a stop in that interval is
\begin{equation}\label{eq:pw-dyadic}
 C\left(\frac{1+d^{-1}}{nK^2h^3}
   +\frac{d^2}{nK^2h^2}
   +\frac{r_Da}{n^2K^2h^4}
   +\frac{1}{n^2d^2K^2h^4}\right).
\end{equation}
The free-end maximal bound is stopped throughout. In the Brownian case,
the deterministic seed bound of \eqref{eq:pw-seed} through $2h_0$ is
$o(G)$ at $a=O(a_0)$. The smallest margin on the interval of interest
is at least $c_1 G R_0^2$, so the seed term in \eqref{eq:pw-dyadic} can
be omitted. Sum the geometric series over $h=2^j R_0u_0$ up to $h_0$,
truncating the last interval. The cost is
\begin{equation}\label{eq:pw-brownbridge}
 \Pr_{\rm pair}(R_0u_0<\tau\le h_*)
 \le C(R_0^{-3}+b_0R_0^{-2}+G^{-2}R_0^{-4}).
\end{equation}
Here $nK^2u_0^3=1$ and $d^2u_0=O(b_0)$. In the Gaussian case
$a\le C_X nb^2/K$; keep the seed term and sum from $h=u_G\ge16b/K$
to $h_*$. Substitution in \eqref{eq:pw-dyadic} gives
\begin{equation}\label{eq:pw-gaussbridge}
 \Pr_{\rm pair}(u_G<\tau\le h_*)
 \le C_X\left(\frac{1+(d^2/K)b+r_Db}{\Lambda}
                   +\frac{b^2}{d^2\Lambda^2}\right)=O_X(1/\Lambda).
\end{equation}
In particular both bridges compare actual stopping times, without continuing
a physical cascade beyond extinction.

\paragraph{Passage from $h_*$ to an accessible endpoint.}
At each deterministic $u$, conditional on seeds, the $Y_i$ are independent
and bounded by $\Delta$. The first-hit second moment and the remainder
second moment with $l=0$ give
\[
 \operatorname{Var}(H(u)\mid A_0)
       \le V(z_u):=\min(Cn(d^2z_u+d^4z_u^2),n\Delta^2).
\]
Bernstein's inequality therefore bounds the chance of
$|H-m_A|>t$ by $2\exp[-c_1t^2/(V(z_u)+\Delta t)]$. At the same time
$m_A$ is a sampled sum of numbers in $[0,\Delta]$. In sampling $a<n$
vertices without replacement, write $g_j$ for the drawn value and
$\bar g_{j-1}$ for the mean of the population still available before
draw $j$. The Doob increment for the sampled sum is
$(n-a)(g_j-\bar g_{j-1})/(n-j)$ and has magnitude at most $\Delta$.
Azuma's inequality gives
$\Pr(|m_A-\bar H|>t)\le2\exp(-t^2/(2a\Delta^2))$.
For $a=0,n$ this discrepancy vanishes.

On an interval $[h,r]$ take a grid including its endpoints with spacing
at most $t/(4n\Delta^2)$. Both $H$ and $\bar H$ are nonincreasing, and
$\bar H$ is Lipschitz with constant $n\Delta^2$: each of at most $\Delta$
clocks per vertex rings at unconditional rate at most one and changes
$Y_i$ by at most $\Delta$. Bounding $|H-\bar H|$ at grid points by $2t$
thus bounds it throughout by $2t+t/4$. With \eqref{eq:pw-free}, the
real queue differs from $D_a$ by at most $4t+1$ up to extinction on this
interval, outside the two grid tails and the stopped free-end tail.

On a dyadic interval with $h_*\le h\le u_\epsilon$ truncate $r$ at
$u_\epsilon$, and take $t=\rho ndKh^2$ for sufficiently small fixed
$\rho>0$. The first margin of \eqref{eq:pw-margins} applies throughout.
The three exponents, respectively for the vertex, seed, and free-end
errors, are bounded below by fixed multiples of
\[
 I_V=\frac{nK^2h^3}{1+d^2h},\qquad
 I_A=\frac{n^2K^2h^4}{a},\qquad
 I_W=\frac{ndK^2h^3}{1+Kh}.
\]
Indeed $r\le2h$, $K\asymp d^2$, and the Bernstein linear term
$\Delta t=O(nd^4h^2)$ is included. In the Brownian comparison
$I_A/I_V\ge nh/a\ge c_1 a_0 q_0$; in the Gaussian comparison it is at
least $c_X Kh/b^2\ge c_X/b$. Also $I_W/I_V\ge c_1 d$ in both cases.
Since $h^3/(1+d^2h)$ increases, and $d^2h_*=o(1)$, all exponents are
at least $c_1\Psi$, and in the Gaussian case also at least $c_1\Lambda$.
The minimum tolerance is of order at least $ndKh_0^2=Gq_0^2\to\infty$,
so $4t+1$ is below the deterministic margin for small $\rho$. There are
$O(\log n)$ intervals, with $O(1+1/(dh))=O(n)$ grid points each.
On $[u_\epsilon,U]$ use $t=\rho nd$, the second margin, and
$V\le n\Delta^2$; all exponents are at least $c_1n$ on a grid of $O(d)$
points.

Initially the same enumeration estimate as in Lemma~\ref{lem:pw-transfer}
gives $\Pr_{\rm pair}(\text{simple})\ge e^{-C_sd^2}$. For a physical stop
after $h_*$ the exponentially small error bounds now give
\begin{equation}\label{eq:pw-late}
 \Pr_{\rm simple}(E_*,\ \tau\le U)
 \le e^{C_s d^2}\big(Cn^2e^{-c_1\Psi}+Cd e^{-c_1 n}\big)=o(1).
\end{equation}
It is $\Psi/(d^2+\log(n+2))\to\infty$ that absorbs the conditioning cost
even when $\Lambda$ grows arbitrarily slowly.

\paragraph{Counting activated vertices.}
At the accessible endpoint put
\[
 \eta_\beta=\frac1n\sum_i\Pr(\operatorname{Bin}(d_i,\beta)<R),\quad
 \delta_{2,\beta}=\frac1n\sum_i\Pr(\operatorname{Bin}(d_i,\beta)<2),
 \qquad \varepsilon_n=(J_0/n)^{1/4}.
\]
Here $\delta_{2,\beta}=O((1+d)e^{-c_\beta d})=o(1)$. Count, on all vertices
including seeds, the original clock events $\{X_i(U)<R_i\}$ and
$\{R_i=2,X_i(U)\ge2\}$. Each count is a sum of independent indicators
in the pairing construction, with means $n\eta_\beta$ and
$nq_2(1-\delta_{2,\beta})$, respectively. On survival through $U$, every
ultimately inactive vertex belongs to the first count and every vertex
of the second count is active. Consequently the intersection of
$\{\tau>U\}$ with failure of either inequality
\begin{equation}\label{eq:pw-count}
 n-T_a\le n\eta_\beta+n\varepsilon_n,\qquad
 T_a\ge nq_2(1-\delta_{2,\beta})-n\varepsilon_n
\end{equation}
has simple-law probability at most $2\exp(C_s d^2-2n\varepsilon_n^2)$ by
one-sided Hoeffding bounds. This vanishes since
$n\varepsilon_n^2=\sqrt{nJ_0}\gg J_0$. In the opposite direction, if
$\tau\le h_*$ and the cap did not overflow, at most $m$ partners were
revealed. Each nonseed activation used at least one partner, so
$T_a\le a+m=o(n)$ at the comparison sizes. The simple-law overflow
probability is $o(1)$ by Lemma~\ref{lem:pw-transfer}. Together with
\eqref{eq:pw-late} and $\kappa<q_*$ this proves
\begin{equation}\label{eq:pw-equivalence}
 \Pr_{\rm simple}(\mathcal I_a\mathbin{\triangle} E_*)=o(1)
\end{equation}
for bounded Gaussian coordinates, and for bounded $|\lambda|$ and
$a=O(a_0)$ in the Brownian comparison. Only the physical survival events
in the early comparison are transferred in total variation. The endpoint
counts use their unconditional exponential tails before conditioning on
simplicity.

\subsection{Terminal probability laws}

\begin{proof}[Proof of Theorem~\ref{thm:p-gaussian}]
For every bounded exact coordinate $x=(a-n\alpha_\beta)/w$, combine
\eqref{eq:pw-sandwich}, \eqref{eq:pw-gaussbridge}, Lemma~\ref{lem:pw-transfer}
and \eqref{eq:pw-equivalence}. This gives
$\Pr(\mathcal I_a)=\Phi(x)+o(1)$ uniformly on $|x|\le X$. For all other
sizes use prefixes of one independent uniform vertex permutation as the
seed sets. Bootstrap closure is increasing under this coupling. Since
$n\alpha_\beta/w\to\infty$, $\alpha_\beta=o(1)$, $w=o(n)$ and $w\to\infty$,
the sizes $\lfloor n\alpha_\beta-Xw\rfloor$ and
$\lceil n\alpha_\beta+Xw\rceil$ are admissible eventually, and rounding
costs $o(1)$ in seed units $w$. Comparison in either tail gives limiting
absolute error at most $\Phi(-X)$. Let $X\to\infty$.
\end{proof}

\begin{proof}[Proof of Theorem~\ref{thm:p-brownian}]
With $x>0$, fix a sufficiently large $R_0$. Equations~\eqref{eq:pw-compact},
\eqref{eq:pw-brownbridge}, Lemma~\ref{lem:pw-transfer} and
\eqref{eq:pw-equivalence} bound the lower and upper limiting terminal
probabilities by $p_{R_0}(x,\ell)-C R_0^{-3}$ from below and
$p_{R_0}(x,\ell)$ from above. On dyadic intervals starting at $2^j$ the
chance that $|B(s)|$ exceeds $\epsilon s^2$ is at most
$C\epsilon^{-2}2^{-3j}$ by Doob's inequality. Thus $B(s)=o(s^2)$ a.s.,
and the global minimum is attained on a finite interval. The no-atom
argument preceding \eqref{eq:pw-compact} applies on every integer
horizon. Hence $p_{R_0}\downarrow p$ as $R_0\to\infty$.

At any fixed positive time the Gaussian height has a positive chance of
being negative. For the other strict inequality take $R_0>\ell+1$.
Brownian motion has positive probability of staying within $x/2$ of
$s\mapsto\ell s$ up to $R_0$, by the finite-interval change of drift and
the positive Brownian small-ball probability. For the latter, partition
into sufficiently short equal intervals. From any point in $[-x/8,x/8]$
the chance to finish the interval in $[-x/8,x/8]$ is bounded below, and
by reflection the chance of a fluctuation larger than $x/4$ can be made
smaller than this bound; multiply the resulting positive lower bounds.
On the tube the height stays positive and ends above $x/2$. After $R_0$
the deterministic height increases at least at rate $\mu=R_0-\ell>0$.
Independent future Brownian increments with this linear drift hit
$-x/2$ with probability at most $e^{-\mu x}$, by stopping the nonnegative
martingale $\exp[-2\mu(B(t)+\mu t)]$. This proves $0<p(x,\ell)<1$.

For $|\lambda|\le L$, monotonicity in $\lambda$ bounds the small-height
survival above by $p_1(x,-L)$, which tends to zero as $x\downarrow0$
by reflection and the same change of drift. It bounds the large-height
survival below by $p(x,L)\to1$ because the parabolic minimum is finite.
Use the permutation coupling in the Gaussian proof to compare
$a=o(a_0)$ with $\lceil\delta a_0\rceil$ and $a/a_0\to\infty$ with
$\lfloor H a_0\rfloor$. On each subsequence choose a further convergent
$\lambda$ subsequence and apply the positive finite height law. Let
$\delta\downarrow0$ or $H\to\infty$. This proves both extremes.
\end{proof}

\begin{proof}[Proof of Corollary~\ref{cor:p-sequential}]
On compact sets of $\ell$, the probability of a crossing after
$R_0\ge4(1+|\ell|)$, for height $x\ge0$, is at most $CR_0^{-3}$
by the same dyadic bound. Compact-horizon no-atom continuity therefore
gives continuity of $p$ in $(x,\ell)$ at positive heights. The bounds at
zero and at infinity in the preceding proof are uniform for bounded
$\ell$. If $\lambda$ stays bounded, Lemma~\ref{lem:p-barrier} yields
\[
 n\alpha_\beta/a_0=\lambda_+^2/2+O(|\lambda|^3/(a_0d)).
\]
The effective height thus differs from $a/a_0$ by $o(1)$, uniformly in $a$.
Any violating sequence has a subsequence on which $\lambda$ converges
and $a/a_0$ has a limit in $[0,\infty]$. Theorem~\ref{thm:p-brownian},
continuity and the uniform extremes rule out each possibility.

For $\lambda\to+\infty$, Brownian scaling and completion of the square
give at each fixed $t\in\mathbb R$, eventually,
\[
 p(\lambda^2/2+t\sqrt\lambda,\lambda)
 =\Pr\!\left(t+\inf_{r\ge0}\{B(r)+\lambda^{3/2}(r-1)^2/2\}>0\right)
 \longrightarrow \Phi(t).
\]
For the convergence evaluate at $r=1$, use continuity on a shrinking
neighborhood of $1$ (or first fix its radius and then send it to zero),
and use divergence of the penalty on the rest of a compact. For $r\ge2$
the penalty is at least $\lambda^{3/2}r^2/8$ and
$\sup_{r\ge2}|B(r)|/r^2<\infty$ a.s. Thus the infimum tends to $B(1)$
almost surely. The functions on the left are increasing in $t$ and the
normal distribution function is continuous, with limits zero and one.
A finite grid on a compact interval followed by the two tails makes
the convergence uniform on $\mathbb R$. Now $\Lambda=\lambda^3\to\infty$
and $w/a_0=\sqrt\lambda$ exactly. Apply Theorem~\ref{thm:p-gaussian}
at $t=(a-n\alpha_\beta)/w$. Since every sequence bounded below in $\lambda$
has a bounded subsequence or one tending to $+\infty$, the sequential
assertion follows.
\end{proof}

\paragraph{Larger terminal events.}
Theorems~\ref{thm:p-gaussian} and~\ref{thm:p-brownian} and
Corollary~\ref{cor:p-sequential} also hold for half activation if
$\limsup\eta_\beta<1/2$ or $\liminf q_2>1/2$. Either condition gives a
fixed positive margin in \eqref{eq:pw-count}. If $\eta_\beta\to0$, the
same laws hold for $T_a\ge\lceil n-r_n\rceil$, where
$r_n=n\eta_\beta+n\varepsilon_n=o(n)$. In both cases survival gives the
claimed count with vanishing intersection error, early extinction gives
$o(n)$ at comparison sizes, and the same closure couplings extend the
laws to their stated ranges. In the near-full assertion one can take any eventually positive
$\varepsilon_n\to0$ with $n\varepsilon_n^2/d^2\to\infty$. The particular
allowance $n^{2/3}$ for $n\varepsilon_n$ is justified this way under
$d=o(n^{1/6})$. A sufficient condition for vanishing deficiency is
$\Pr(R>\rho d)\to0$ for a fixed $0<\rho<\beta$: the binomial lower-tail
bound gives $\eta_\beta\le\Pr(R>\rho d)+
\exp(-(\beta-\rho)^2 d/(16\beta))$ for large $d$.

Finally suppose the graph is regular, $\eta_\beta\to0$, and for some
$0<\epsilon_0<1$,
$n\Pr(R>\lfloor(1-\epsilon_0)d\rfloor)\to0$. The three laws then hold
for $T_a=n$. Indeed a stable nonempty inactive set of size $m$ has cut
size at most $(R_{\max}-1)m$ when all thresholds are at most $R_{\max}$.
The centered cut-vector bound of Lemma~\ref{lem:fm-cut} gives the lower
bound $(d-\lambda_*)m(1-m/n)$, where
$\lambda_*=\max(\lambda_2,-\lambda_n)$ for the adjacency matrix.
By \cite[Theorem~1.1]{CGJ} for the uniform simple regular graph,
$\lambda_*=O(\sqrt d)$ except with probability at most $n^{-1}$:
the theorem with $C_0=1$ and exponent one covers $1\le d\le n^{2/3}$,
including all degrees here. With probability $1-o(1)$ the threshold
cap holds as well. Then $m\le r_n=o(n)$ makes the two cut inequalities
incompatible. These last two exceptional probabilities are taken under
the simple-graph law itself.

\section{Cancellation of the quadratic term}\label{sec:cubic}

The scale of the barrier changes when the masses at thresholds one and two
approach each other. To see which terms survive, write
$g(j)=\Pr(R\le j)$ and $\Delta g(j)=g(j+1)-g(j)$. For either response
\[
 F_E(z)=\mathbb E g(\operatorname{Poi}(dz)),\qquad
 F_P(z)=\frac{1}{d}\mathbb E\!\left[D\,g(\operatorname{Bin}(D-1,z))\right],
\]
the expectation includes the auxiliary count conditional on its parameters,
and a degree-zero term has zero weight. Here $D$ denotes the degree of a
uniform vertex of the prescribed list. Put $M_j=\mathbb E(D)_{j+1}/d$.
For every fixed $j\ge1$,
\begin{equation}\label{eq:cubic-coeff}
 a_j=\Delta^jg(0)=\sum_{i=1}^{j}(-1)^{j-i}\binom{j-1}{i-1}q_i,\qquad
 F_E^{(j)}(0)=d^ja_j,\qquad F_P^{(j)}(0)=M_ja_j .
\end{equation}
Indeed, differentiating the binomial masses once replaces a test function
by its forward difference, lowers the number of trials by one and multiplies
by the old number of trials. Iteration gives
$(k)_j\mathbb E\Delta^jg(\operatorname{Bin}(k-j,z))$, interpreted as zero
when $k<j$. Differentiation of the Poisson series gives
$d^j\mathbb E\Delta^jg(\operatorname{Poi}(dz))$, by absolute convergence on
compact sets. Since $\Delta g(i)=q_{i+1}$, these identities give
\eqref{eq:cubic-coeff}. They also bound the absolute derivatives at every
$z$ in their domains by $2^jd^j$ and $2^jM_j$, respectively.
If $|D-d|\le C\sqrt d$ and $\mathbb E D=d$, expansion of the falling
factorial about $d$ cancels its centered linear term and bounds each
averaged term of order $h\ge2$ by $O_j(d^{j+1-h}d^{h/2})$ before division
by $d$. Hence $M_j=d^j(1+O_j(d^{-1}))$.

\subsection{A local fold with signed curvature}

For a nondecreasing response $F$ with $F(0)=0$, set
\[
 h_\alpha(z)=\alpha+(1-\alpha)F(z)-z,\qquad
 H(z)=\frac{z-F(z)}{1-F(z)},\qquad J(z)=1-F(z)-(1-z)F'(z).
\]
Where $F<1$ we have
\begin{equation}\label{eq:cubic-identities}
 h_\alpha=(1-F)(\alpha-H),\qquad H'=\frac{J}{(1-F)^2},\qquad
 J'=-(1-z)F''.
\end{equation}
Thus the seed fraction at which the drift first touches zero on a specified
interval is the maximum of $H$ there.

\begin{theorem}[Local cubic fold]\label{thm:cubic-fold}
Let $d\to\infty$, $b=1-F'(0)$, and put
\[
 B=db,\qquad K=F''(0)/d,\qquad L=F'''(0)/d^3 .
\]
Suppose $0<B_0\le B\le B_1$, $|K|\le K_0$ and $0<L_0\le L\le L_1$
for fixed bounds. Choose a fixed $T>0$ so large that
$B-KT-LT^2/2<-1$ throughout this parameter set. Assume $F$ is
nondecreasing, $F(0)=0$, $F\in C^4[0,T/d^2]$ and
$\sup |F^{(4)}|\le C_4d^4$ on that interval. Define
\[
 s=\frac{-K+\sqrt{K^2+2LB}}{L},\qquad D_*=\sqrt{K^2+2LB},\qquad
 \mathcal A=Bs-\frac K2s^2-\frac L6s^3
             =\frac K2s^2+\frac L3s^3 .
\]
For all sufficiently large $d$, $H$ has a unique stationary point on
$[0,T/d^2]$, and this point $\widehat z$ is its unique maximizer.
Uniformly in the parameter bands,
\[
 \widehat z=d^{-2}\bigl(s+O(d^{-1})\bigr),\qquad
 \alpha_{\rm loc}:=H(\widehat z)=d^{-3}\mathcal A+O(d^{-4}),\qquad
 F''(\widehat z)=d\bigl(D_*+O(d^{-1})\bigr).
\]
The numbers $s,D_*,\mathcal A$ are bounded above and away from zero.
For fixed $0<\gamma<1$, $h_{(1+\gamma)\alpha_{\rm loc}}\ge c_\gamma d^{-3}$
on the whole interval and
$h_{(1-\gamma)\alpha_{\rm loc}}(\widehat z)\le-c_\gamma d^{-3}$.
Both inequalities persist, with a smaller constant, under an additive
$o(d^{-3})$ perturbation of the seed fraction.

For all sufficiently large $d$, $h_{\alpha_{\rm loc}}$ has a double zero
at $\widehat z$. For each perturbation $u=u_d<0$ with $|u|=o(d^{-3})$,
$h_{\alpha_{\rm loc}+u}$ eventually has exactly two zeros on $[0,T/d^2]$.
Their displacements from $\widehat z$ are
\[
 v_\pm=\pm\left(\frac{2(1-F(\widehat z))|u|}
                  {(1-\alpha_{\rm loc})F''(\widehat z)}\right)^{1/2}
                  (1+o(1)).
\]
\end{theorem}

\begin{proof}
Uniformly on $0\le x\le T$, Taylor's theorem gives
\begin{align*}
 d^3(F(x/d^2)-x/d^2)&=-Bx+Kx^2/2+Lx^3/6+O(d^{-1}),\\
 dJ(x/d^2)&=B-Kx-Lx^2/2+O(d^{-1}),\\
 d^{-1}F''(x/d^2)&=K+Lx+O(d^{-1}),&
 F'''(x/d^2)&=Ld^3+O(d^2).
\end{align*}
In particular $F=O(d^{-2})$. Eventually $F''$ is strictly increasing, so
$J$ decreases, or increases up to its sole turning point and then decreases,
whenever it goes from its positive value at zero to its negative value at
$T/d^2$. Hence it vanishes exactly once. The polynomial
$B-Kx-Lx^2/2$ vanishes at $s$ with slope $-D_*$. Its other zero is
negative and uniformly separated from zero by compactness. Factoring this
polynomial at the zero of $J$ proves $d^2\widehat z=s+O(d^{-1})$.
Evaluating $(z-F)/(1-F)$ there gives the stated value. The polynomial
$Bx-Kx^2/2-Lx^3/6$ increases from zero to its maximum at $s$.
Its maximum has a positive minimum on the compact parameter set.
The drift inequalities now follow from \eqref{eq:cubic-identities}.

At $\widehat z$, the equations $H=\alpha_{\rm loc}$ and $H'=0$ imply
$h_{\alpha_{\rm loc}}=h'_{\alpha_{\rm loc}}=0$. For
$|v|\le\varepsilon d^{-2}$ in the interval and $|u|=O(d^{-3})$,
\[
 h_{\alpha_{\rm loc}+u}(\widehat z+v)
 =(1-F(\widehat z))u+
 \tfrac12(1-\alpha_{\rm loc})F''(\widehat z)v^2+
 O(d^3|v|^3+|u||v|).
\]
This uses $F'=O(1)$ in the interval. For fixed small $\varepsilon>0$,
$F''$ is positive throughout this neighborhood, by the lower bound on
$D_*$. At $|v|\asymp\sqrt{|u|/d}=o(d^{-2})$ the remainder is $o(|u|)$.
Bracketing the roots on each side by fixed relative perturbations of the
displayed square root, then letting the perturbation decrease to zero,
gives the formula. Strict convexity gives uniqueness on each side.
\end{proof}

For example, take $q_1=(1-c/d)/d$ with $c>0$, $q_3\ge q_*>0$, and
$d(q_2-q_1)$ bounded. Write $v=\operatorname{Var}(D)/d$. Formula
\eqref{eq:cubic-coeff} gives the exact triples
\begin{align*}
 (B,K,L)_E&=(c,\,d(q_2-q_1),\,q_3-2q_2+q_1),\\
 (B,K,L)_P&=\left(c+1-v+\frac{c(v-1)}{d},\
                \frac{M_2(q_2-q_1)}{d},\
                \frac{M_3(q_3-2q_2+q_1)}{d^3}\right).
\end{align*}
For the prescribed case take $c+1-v$ bounded away from zero on the
positive side. In particular the regular graph has limiting $B=c+1$.
These expressions allow oscillating masses and degree variances.
The identity $q_2=q_1$ cancels the quadratic term exactly. Then $K=0$,
$s=\sqrt{2B/L}$ and $\mathcal A=2Bs/3$. Choosing instead $q_2=0$ yields
negative scaled curvature, tending to $-1$ in both models. More generally
$d(q_2-q_1)\ge-1+c/d$ in this family. On the adjacent positive-curvature
side, $d(q_2-q_1)\to+\infty$ makes
$\sup|F'''|\,b/(F''(0))^2=O([d(q_2-q_1)]^{-2})=o(1)$.
The next result with $m=2$ then gives $\widehat z\sim b/F''(0)$ and
$\alpha_{\rm loc}\sim b^2/(2F''(0))$ on the corresponding local interval.

\subsection{The first surviving nonlinear term}

\begin{theorem}[A fixed order of cancellation]\label{thm:fixed-order}
Fix an integer $m\ge2$ and a real number $T>1$. Let $F(0)=0$,
$0<b=1-F'(0)<1$, and suppose $F^{(j)}(0)=0$ for $2\le j<m$, while
$f_m=F^{(m)}(0)>0$. Put
\[
 r=\left(\frac{(m-1)!\,b}{f_m}\right)^{1/(m-1)},\qquad
 \epsilon=\frac{r}{f_m}\sup_{[0,Tr]}|F^{(m+1)}|.
\]
Suppose $F$ is nondecreasing and $C^{m+1}$ on $[0,Tr]$ and
$r+\epsilon\to0$. Eventually $H$ has a unique maximizer there and
\[
 \widehat z=r(1+O(r+\epsilon)),\qquad
 H(\widehat z)=\frac{m-1}{m}br(1+O(r+\epsilon)).
\]
The constants depend only on $m,T$. Fixed relative seed margins above and
below this value give a positive drift margin of order $br$ on $[0,Tr]$
and a negative margin of that order at $\widehat z$, respectively.
\end{theorem}

\begin{proof}
Set $M=\sup_{[0,Tr]}|F^{(m+1)}|$. Taylor expansion gives
\[
 F(z)=(1-b)z+\frac{f_mz^m}{m!}+O_m(Mz^{m+1}),\qquad
 F''(z)=\frac{f_mz^{m-2}}{(m-2)!}\bigl(1+O_m(Mz/f_m)\bigr).
\]
The second derivative is positive for $0<z\le Tr$ eventually. Integrate
$J'=-(1-z)F''$ from zero, and use $f_mr^{m-1}/(m-1)!=b$. Uniformly for
$0\le x\le T$ this yields
\[
 J(rx)=b(1-x^{m-1}+O(r+\epsilon)),\qquad
 H(rx)=br(x-x^m/m+O(r+\epsilon)),
\]
where $F(rx)=O(r)$ in the denominator. Strict decrease of $J$ and its
opposite endpoint signs give its unique zero. The slope of $1-x^{m-1}$
at $1$ gives the claimed location. Evaluation of $H$ at this point and
\eqref{eq:cubic-identities} prove the remaining statements.
\end{proof}

Each order occurs for a finite law. Put $\pi=(1-c/d)/d$ and take
$q_1=\cdots=q_{m-1}=\pi$, $q_m=1-(m-1)\pi$. In
\eqref{eq:cubic-coeff}, $a_2=\cdots=a_{m-1}=0$ and $a_m=1-m\pi$.
Conversely, by induction in that triangular formula, vanishing of the
intervening $a_j$ forces equality of these first $m-1$ masses.
In ER, $b=c/d$ and $f_m=d^m(1-m\pi)$. On a regular list
$b=(c+1)/d-c/d^2$ and $f_m=(d-1)_m(1-m\pi)$. Write $c_0=c$ in ER
and $c_0=c+1$ on a regular list. In either case
\[
 r\sim[(m-1)!\,c_0]^{1/(m-1)}d^{-(m+1)/(m-1)},\qquad
 H(\widehat z)\sim\frac{m-1}{m}c_0[(m-1)!\,c_0]^{1/(m-1)}
                          d^{-2m/(m-1)},
\]
since $\epsilon=O_m(dr)=o(1)$ for fixed $m$. Cancellation can even be
exact at every nonlinear order. On a $d$-regular list give each threshold
$1,\ldots,d$ mass $1/d$. Then $g(j)=j/d$ for $j\le d$ and
$F_P(z)=(d-1)z/d$. The resulting $H(z)=(z/d)/(1-(d-1)z/d)$ is
strictly increasing and has no interior fold.

\subsection{Passage through the cubic bottleneck}

In the cubic regime the exploration must travel a distance of order
$d^{-2}$ while detecting a seed fraction of order $d^{-3}$. The two
models have different clocks and hence different fluctuation estimates.
For a fixed endpoint $\beta$, let $X_\beta$ denote an independent
binomial count with parameters $(\lfloor\beta n\rfloor,d/n)$ in ER.
In the prescribed model first sample a uniform vertex of degree $D$ and
then take $X_\beta\mid D\sim\operatorname{Bin}(D,\beta)$. In both cases
take $R$ independent of $X_\beta$ and write
\[
 \eta_\beta=\Pr(X_\beta<R),\qquad \delta_\beta=\Pr(X_\beta<3).
\]
In particular $\eta_\beta$ on a prescribed list uses vertex degrees
$D$, whereas $F_P$ uses the size-biased excess degrees.

\begin{theorem}[Fixed margins at a cubic bottleneck]\label{thm:cubic-passage}
Let $R_i$ be iid positive, almost surely finite integer thresholds,
independent of the graph, and let the seeds be an independent uniform
$a$-subset. The threshold law may vary with $n$. Suppose $d\to\infty$.
Use either $G(n,d/n)$ with $d^5/n\to0$, or a uniform simple graph with a
deterministic graphical degree list, even sum $nd$, exact mean $d$,
$\max_i|d_i-d|\le C\sqrt d$ and $d=o(n^{1/7})$. Assume that for the
corresponding response $F_E$ or $F_P$ the moving coefficients
$B,K,L$ satisfy the fixed bands of Theorem~\ref{thm:cubic-fold}, and
that $q_3\ge q_*>0$. Fix $0<\gamma<1$, $0<\beta<\min(q_*,1/2)$, and
write $A=d^{-3}\mathcal A(B,K,L)$. Then for each deterministic integer
seed size the following conclusions hold eventually.
\begin{enumerate}
\item If $a\le(1-\gamma)nA$, then $T_a\le C_2n/d^2$.
\item If $a\ge(1+\gamma)nA$, then jointly
\[
 n-T_a\le n\eta_\beta+n^{2/3},\qquad
 T_a\ge T_{a,3}\ge nq_3(1-\delta_\beta)-n^{2/3}.
\]
\end{enumerate}
The assertions hold outside exceptional events with probabilities at most
\[
\begin{array}{c|cc}
 & a\le(1-\gamma)nA & a\ge(1+\gamma)nA\\ \hline
 \mathrm{ER} & C_1d^4/n & C_1d^4/n+2e^{-2n^{1/3}}\\
 \mathrm{prescribed} &
 e^{C_0d^2}(p_n+e^{-c_1n/d^2})&
 e^{C_0d^2}(p_n+2e^{-2n^{1/3}})
\end{array}
\]
where $p_n=C_1(1+d^2)(1+\log d)\exp(-c_0n/d^4)$. The positive
constants may depend on the fixed bands, $\beta,\gamma,q_*$ and the degree
bound $C$. In particular $\delta_\beta\le C_\beta(1+d^2)e^{-c_\beta d}$,
so the supercritical lower bound is $n(q_3-o(1))$.
\end{theorem}

\begin{proof}
We first choose two reference seed counts,
\[
 a_-=\lfloor(1-\gamma/2)nA\rfloor,\qquad
 a_+=\lceil(1+\gamma/2)nA\rceil,\qquad \alpha_\pm=a_\pm/n .
\]
Here $nA\asymp n/d^3\to\infty$. The coefficient identities imply
$q_1=O(1/d)$. In ER use $F'_E(0)=dq_1$, and in the prescribed case
$F'_P(0)=M_1q_1$ with $M_1\sim d$. They also give a global fourth
derivative bound $O(d^4)$. Thus Theorem~\ref{thm:cubic-fold} applies on
$[0,T/d^2]$ for each sufficiently large fixed $T$. With $z_*=s/d^2$, the expansion in its proof gives
$H(z_*)=A+O(d^{-4})$, so $h_{\alpha_-}(z_*)\le-cd^{-3}$.

\emph{Continuation of the positive drift.}
For $T/d^2\le z\le\varepsilon/d$,
\[
 F(z)-z\ge -B_1z/d-K_0dz^2/2+L_0d^3z^3/6-C_4d^4z^4/24.
\]
Take $\varepsilon>0$ small enough to absorb the fourth term in
$L_0d^3z^3/12$, then enlarge $T$ so that
$B_1/T^2+K_0/(2T)<L_0/24$. Since $R=3$ has mass at least $q_*$,
$F(\varepsilon/d)\ge c_\varepsilon>0$. Indeed the probability of at
least three marks tends to $\Pr(\operatorname{Poi}(\varepsilon)\ge3)>0$,
uniformly over the excess degrees $d_i-1=d+O(\sqrt d)$ in the prescribed
case. Similarly there is fixed $M_\beta$ such that
$F(M_\beta/d)\ge(q_*+\beta)/2$ eventually. Monotonicity on
$[\varepsilon/d,M_\beta/d]$ and $[M_\beta/d,\beta]$ now gives a
positive constant lower bound on $F(z)-z$ there. Using $h_\alpha\ge F-z$
and the local margin, we obtain
\begin{equation}\label{eq:cubic-positive}
 h_{\alpha_+}(z)\ge c
 \begin{cases}
  d^{-3}, &0\le z\le T/d^2,\\
  d^3z^3, &T/d^2\le z\le\varepsilon/d,\\
  1, &\varepsilon/d\le z\le\beta.
 \end{cases}
\end{equation}

\emph{Independent marks in ER.}
Use the exploration of Lemma~\ref{lem:fm-marks}, with $p=d/n$.
For nonseed $i$ let $Y_i$ be the first time its Bernoulli row reaches
$R_i$ marks. The latent count $S(t)=\sum_{i\notin A_0}\mathbf1_{\{Y_i\le t\}}$
has mean $(n-a)Q(t)$ at deterministic integer $t$, where
$Q(t)=\Pr(\operatorname{Bin}(t,p)\ge R)$. The closure has size equal to
the first $t$ at which $a+S(t)-t\le0$. Extending the rows after stopping
allows us to estimate the entire path under its original independent law.
For $z=t/n$, factorial moments and a Bernoulli--Poisson coupling give
\begin{equation}\label{eq:cubic-er-errors}
 Q(t)\le q_1dz+(dz)^2/2\le Cz+d^2z^2/2,\qquad
 |Q(t)-F_E(z)|\le tp^2=d^2z/n.
\end{equation}
For the second inequality couple each Bernoulli summand to a Poisson
variable of mean $p$. The total variation distance is
$p(1-e^{-p})\le p^2$. Sum the mismatch probabilities and use a common
threshold.

For the deviations $D_t=S(t)-(n-a)Q(t)$ we use
\eqref{eq:fm-er-maximal}. Its two bounds are $16nQ(t_0)/x^2$ for the
maximum through $t_0$ and $8n/x^2$ for the global maximum, at deviation
$x$. Their proof uses only the iid first-hit times of the nonseeds and
applies with the present threshold law.

On $z\le T/d^2$ use budget $x_0=\rho n/d^3$ with $\rho>0$ fixed and
small compared with the margins. The variance numerator is $O(n/d^2)$,
hence the probability cost is $O(d^4/n)$. Divide the middle range into
$[u,\min(2u,\varepsilon/d)]$, with successive $u=2^jT/d^2$. The budget
$x_u=\rho nd^3u^3$ and \eqref{eq:cubic-er-errors}, applied through the
right endpoint, give probability cost at most
\[
 C\left(\frac{1}{nd^6u^5}+\frac{1}{nd^4u^4}\right)
\]
per interval. These bounds sum geometrically to $O(d^4/n)$.
Rounding right endpoints up to integer times changes $z$ by at most
$1/n=o(d^{-2})$. On the late interval a budget $\rho n$ costs $O(1/n)$.
The error in the mean queue from replacing $Q$ by $F_E$ is at most
$d^2z$, which divided by the applicable budget is $O(d^3/n)$ early
and in the middle and $O(d^2/n)$ late.

At $a_-$ take an integer $t_*$ within one of $nz_*$. The early bound
$F'=O(1)$ makes the rounding cost $O(1)=o(n/d^3)$ in the mean queue.
The negative margin forces $a_-+S(t_*)-t_*<0$ on the good event, and
hence $T_{a_-}\le t_*=O(n/d^2)$. At $a_+$ the simultaneous estimates
and \eqref{eq:cubic-positive} give positive queue at every integer up
to $\lfloor\beta n\rfloor$. This proves passage in ER with failure
probability at most $C_1d^4/n$.

\emph{Original clocks in a prescribed pairing.}
Work initially in the uniform pairing of the $N=nd$ half-edges, and let
$\Delta_d=\max_i d_i=O(d)$. In the construction of
Lemma~\ref{lem:fm-clocks}, let $t$ denote clock time, $z=1-e^{-t}$,
and $X_i(t)$ the number of original clocks at vertex $i$ expired by $t$.
These counts have independent $\operatorname{Bin}(d_i,z)$ laws. The latent
inactive half-edge count and its mean are
\begin{align*}
 H_0(t)&=\sum_{i\notin A_0}(d_i-X_i(t))\mathbf1_{\{X_i(t)<R_i\}},\\
 \overline H_0(t)&=(1-\alpha)N(1-z)(1-F_P(z)).
\end{align*}
The mean averages the uniform nonseed indicators and uses
$\mathbb E[(j-X)\mathbf1_{\{X<R\}}]
 =j(1-z)\Pr(\operatorname{Bin}(j-1,z)<R)$
for $X\sim\operatorname{Bin}(j,z)$ independent of $R$.
Write $\tau$ for the stopping time and $W$ for the unreserved live
half-edge count. By Lemma~\ref{lem:fm-clocks}, $W-H_0\ge0$ before
$\tau$ and $W-H_0=-1$ at $\tau$. The deterministic comparison is
\begin{equation}\label{eq:cubic-clock-drift}
 D_\alpha(t)=Ne^{-2t}-\overline H_0(t)=N(1-z)h_\alpha(z).
\end{equation}

To apply Lemma~\ref{lem:fm-concentration}, consider a degree-$j$ vertex
with $X\sim\operatorname{Bin}(j,z)$ and $Y=(j-X)\mathbf1_{\{X<R\}}$.
For $R=1$ the loss $j-Y$ is at most $j\mathbf1_{\{X\ge1\}}$. For
$R\ge2$ it is zero at $X=0$, at most one at $X=1$, and at most $j$
otherwise. Thus
\[
 \operatorname{Var}Y\le\mathbb E(j-Y)^2
 \le q_1j^3z+jz+j^4z^2/2 .
\]
Conditional on the seed set the vertex variables are independent and
bounded by $\Delta_d$. Their total variance is at most
$V(z)=\min\{Cn(d^2z+d^4z^2),n\Delta_d^2\}$. The random seed omission
is a sample of $a$ vertex means from $[0,\Delta_d]$ without replacement.
Its variance proxy in the lemma is $a\Delta_d^2=O(n/d)$ at our two
reference sizes, since $a=O(n/d^3)$.

For clarity, on a clock interval $[l,r]\subset[0,U_\beta]$, where
$U_\beta=-\log(1-\beta)$ and $z_r=1-e^{-r}$, the lemma bounds
$|W-H_0-D_\alpha|$ by $4e+1$ through stopping, for $e\ge1$.
The failure probability is at most
\begin{align}
 &2\exp\!\left[-\frac{e^2}{2(4\exp(4r)Nr+2\exp(2r)e/3)}\right]\nonumber\\
 &\quad+2N_I\left[
 \exp\!\left(-\frac{e^2}{2(V(z_r)+\Delta_de/3)}\right)
 +\exp\!\left(-\frac{e^2}{2a\Delta_d^2}\right)\right],
 \qquad N_I=1+\left\lceil\frac{4(r-l)n\Delta_d^2}{e}\right\rceil .
 \label{eq:cubic-grid}
\end{align}
The first term controls the stopped pairing martingale in its physical
filtration. The grid terms control the latent vertex counts and the mean
over seed labels, respectively.

\emph{Budgets along the prescribed clock.}
Map the early, dyadic middle and late intervals used for ER from $z$ to
$t=-\log(1-z)$. Both coordinate derivatives are bounded on the fixed
horizon. The budgets in units of half-edges are
\[
 e_0=\rho n/d^2,\qquad e_u=\rho n d^4u^3,\qquad e_{\rm late}=\rho nd .
\]
In view of \eqref{eq:cubic-clock-drift} choose $\rho$ small enough that
$4e+1$ is less than half of each relevant positive or negative margin.
Indeed $1-z\ge1-\beta$ and $n/d^2\to\infty$.

On the early interval $V=O(n)$, $\Delta_de_0=O(n/d)$,
$a\Delta_d^2=O(n/d)$, and $Nr=O(n/d)$ at its right clock endpoint.
In \eqref{eq:cubic-grid} the vertex, seed and pairing martingale exponents
are at least constant multiples of $n/d^4,n/d^3,n/d^3$, respectively.
For a middle interval starting at $u$ in the $z$ coordinate, its right
clock endpoint $r$ is $O(u)$. Since $du\le\varepsilon$,
\[
 V(1-e^{-r})+\Delta_de_u\le Cn(d^2u+d^4u^2),\qquad
 Nr+e_u\le Cndu(1+d^3u^2).
\]
The three exponents are consequently bounded below, in the same order, by
\[
 c\,\frac{nd^6u^5}{1+d^2u},\qquad cnd^9u^6,\qquad
 c\,\frac{nd^7u^5}{1+d^3u^2}.
\]
Each quantity increases with $u$, so substitution of $T/d^2$ gives
lower bounds of orders $n/d^4,n/d^3,n/d^3$ on all middle intervals.
The variance cap $n\Delta_d^2$ and $e_{\rm late}=\rho nd$ give exponents
at least $cn$ in all three late bounds. The numbers of grid points
are $O(1+d^2)$ early, $O(1+1/(d^2u^2))=O(1+d^2)$ in each middle
interval, and $O(1+d)$ late. There are $O(1+\log d)$ intervals.
Summing \eqref{eq:cubic-grid} gives the pairing failure bound $p_n$.

At reference $a_+$ the positive margins rule out $W-H_0=-1$ on
$[0,U_\beta]$, hence $\tau>U_\beta$ outside that exceptional event. At
$a_-$, if $\tau\ge t_*=-\log(1-z_*)$, the negative comparison would
force $W(t_*)-H_0(t_*)<-1$, impossible through stopping.
Thus $\tau<t_*$. All eventually active nonseeds then have
$X_i(t_*)\ge R_i$. These latent indicators over all vertices are
independent with sum of means at most
\[
 \sum_i\bigl[q_1 d_i z_*+(d_i z_*)^2/2\bigr]=O(n/d^2).
\]
Bernstein's inequality gives an upper bound $C_2n/d^2$, including the
$a_-=O(n/d^3)$ seeds, except with additional probability
$\exp(-c_1n/d^2)$.

\emph{Endpoint counts and transfer.}
In ER augment seed vertices with independent mark rows for the purpose of
counting. In the pairing all vertices already have original clocks.
At the accessible endpoint count the latent failures $X_i<R_i$, with
$X_i$ evaluated at the appropriate endpoint. Their indicators are
independent and their mean sum is $n\eta_\beta$ before any simplicity
conditioning. On passage, every finally inactive vertex is counted.
Separately, the independent indicators $\{R_i=3,\ X_i\ge3\}$ have mean
sum $nq_3(1-\delta_\beta)$. On passage every such vertex is active by
the endpoint or is already a seed. Two one-sided Hoeffding inequalities
with deviation $n^{2/3}$ cost at most $2e^{-2n^{1/3}}$ in total. The
binomial probabilities of zero, one or two marks are at most
$C_\beta(1+d^2)e^{-c_\beta d}$ in sum. Their means are
$(\beta+o(1))d$, and each mass at $j\le2$ is bounded by
$\mu^j e^{-\mu+j}/j!$ at mean $\mu$.

In the prescribed case the uniform pairing is simple with probability at
least $\exp(-C_0d^2)$, by Lemma~\ref{lem:model-simple}, which applies the enumeration estimate
of \citet[Lemma~5.1]{McKW91}.
Indeed $\Delta_d^3/N=O(d^2/n)=o(1)$ and
$\sum_i(d_i)_2/N=O(d)$. The completed pairing is uniform for each fixed
threshold and seed assignment. Conditioning on simplicity therefore gives
the uniform simple graph with its original seed and threshold laws.
Dividing the above failure probabilities by this lower bound on
simplicity yields the stated errors. Here $n/d^4$, $n/d^2$ and
$n^{1/3}$ each dominate $d^2$, so all errors tend to zero, including
the grid factors. Finally, use initial segments of one independent uniform
vertex permutation to couple exact-size seeds in increasing order.
Every subcritical target lies below $a_-$ and every supercritical target
above $a_+$ for large $n$. Inclusion of closures transfers the terminal
bounds to these target sizes. The clock-survival claim itself was needed
only at the reference size.
\end{proof}

\subsection{Consequences for the terminal set}

The two lower estimates on $T_a$ give distinct sufficient conditions for
half activation at supercritical sizes. For example, if either
$\liminf q_3>1/2$ or $\limsup\eta_\beta<1/2$, then
$\Pr(T_a\ge n/2)\to1$. If $\eta_\beta\to0$, then $T_a=n-o(n)$ with
probability tending to one. For an explicit sufficient condition, fix
$0<r<\beta$ and let $\tau_n=\Pr(R>rd)$. Conditional on the sampled degree
when appropriate, the binomial mean $\mu$ of $X_\beta$ lies in
$[(\beta+r)d/2,2\beta d]$ eventually. The lower-tail Chernoff inequality
gives
\[
 \eta_\beta\le \tau_n+\exp(-(\beta-r)^2d/(16\beta)).
\]
Indeed, on $\{R\le rd\}$, failure implies $X_\beta<rd$ and its probability
is bounded by $\exp(-(\mu-rd)^2/(2\mu))$. The theorem now bounds the
residual by $n\tau_n+n\exp(-(\beta-r)^2d/(16\beta))+n^{2/3}$ with its
stated failure probability. In particular $\tau_n\to0$ suffices,
as does $R/d\to0$ in probability.

For a simple regular graph, suppose in addition that $\eta_\beta\to0$
and $n\Pr(R>\lfloor(1-\xi)d\rfloor)\to0$ for some fixed $0<\xi<1$.
Then for $a\ge(1+\gamma)nA$,
\[
 \Pr(T_a<n)\le e^{C_0d^2}(p_n+2e^{-2n^{1/3}})
           + n^{-1}+n\Pr(R>\lfloor(1-\xi)d\rfloor).
\]
To see this, write $\lambda_*=\max(\lambda_2,-\lambda_n)$ for the
nontrivial adjacency spectral radius of the regular graph and
$R_{\max}=\max_i R_i$. For a terminal inactive set $U$ of size $m$,
each vertex of $U$ sees at most $R_{\max}-1$ active neighbors. Applying
the adjacency Rayleigh bound to $\mathbf1_U-(m/n)\mathbf1$ as in
Lemma~\ref{lem:fm-cut} gives
\[
 (d-\lambda_*)m(1-m/n)\le e(U,U^c)\le(R_{\max}-1)m.
\]
On the residual event $m\le m_n=n\eta_\beta+n^{2/3}=o(n)$.
\citet[Theorem~1.1]{CGJ} give
$\Pr(\lambda_*>C_{\rm sp}\sqrt d)\le n^{-1}$ for the uniform simple
regular graph in our range (take their constants $C_0=K=1$ and
$d\le n^{2/3}$). On the spectral event and
$R_{\max}\le\lfloor(1-\xi)d\rfloor$, we have
$R_{\max}-1<(d-\lambda_*)(1-m_n/n)$ eventually, forcing $m=0$.
The spectral and maximum-threshold probabilities apply directly to the
simple model. For example a hard cap $R\le rd$ for fixed $r<\beta$
ensures both hypotheses.

All passage estimates here use a fixed relative seed margin. The
deterministic error $O(d^{-4})$ in the cubic seed fraction amounts to
$O(n/d^4)$ seeds. A fluctuation law would require control at its own
window scale. At orders $m>3$, Theorem~\ref{thm:fixed-order} locates
the restricted barrier, while continuation of the drift to an accessible
endpoint and stochastic control along that interval remain separate
questions.

\section{What survives beyond the bottleneck?}\label{sec:scope}

The local center answers a question about the seed budget. The size of the
closure requires information about vertices at a later exposure. The
separation matters even with large $d$: take $q_2=q\in(0,1/2)$ and put
all mass other than $q_1,q_2$ at $R=n$. Since every simple graph on $n$
vertices has maximum degree at most $n-1$, the only vertices of that last
type that can activate are seeds. For $a=o(n)$,
\[
  T_a\le a+\#\{i:R_i\in\{1,2\}\}=(q+o_P(1))n
\]
as an upper bound. The fixed-margin theorems attain this fraction above
the barrier. Thus a window measured by half activation would miss the
transition entirely for this law.

\paragraph{Accessible and larger targets.}
At a fixed accessible $\beta$ the fixed-margin estimates bound the
residual by $n\eta(\beta)+n^{2/3}$ and count activated threshold-two
vertices, or threshold-three vertices in the cubic regime. If
$\limsup\eta(\beta)<1/2$, this leaves fewer than half the vertices
inactive, with probability tending to one above the upper margin. A
distinct sufficient condition is $\liminf q_j>1/2$ for the counted
type $j=2$ or $3$: almost all vertices of that type activate.
In the vertex-dependent quadratic result the corresponding proportion
is $n^{-1}\sum_i q_{2i}$. These criteria allow either a sufficiently
small residual from all types or a sufficiently large single type.

When $\eta(\beta)\to0$ the same estimates give almost-full activation.
For example, for fixed $0<\rho<\beta$, a binomial lower-tail estimate in
\eqref{eq:model-residual} gives
\[
 \eta(\beta)\le \Pr(R>\rho d)+e^{-c_{\rho,\beta}d}
\]
in either iid model. Indeed each binomial mean is $(\beta+o(1))d$,
uniformly over vertices, and the gap from $\rho d$ is then linear in $d$.
For different prescribed laws the first probability is replaced by the
vertex average. The value of $\beta$ matters: a small failure probability
at an exposure beyond a second bottleneck would give no such conclusion.

For the prescribed-graph windows, the general residual allowance is
$n\eta_P(\beta)+n\epsilon_n$, where one can take
\[
 \epsilon_n=\big[(d^2+\log(n+2))/n\big]^{1/4}.
\]
Indeed a fixed-time deviation $n\epsilon_n$ of an independent sum of
vertex indicators has pairing probability at most $\exp(-2n\epsilon_n^2)$.
Here $n\epsilon_n^2/d^2\to\infty$, so even after division by the
simplicity probability the exceptional event vanishes. The smaller
allowance $n^{2/3}$ follows by the same argument when $d=o(n^{1/6})$.
It does not follow from $d^4/n\to0$ alone. The early stopped
transcript, whose probability has a nontrivial limit, needs the adaptive
comparison in the proof of Theorem~\ref{thm:p-gaussian}.
The two half-activation conditions above and the vanishing-residual
condition give the corresponding window laws with the same profiles,
within the seed-size quantifiers of each window theorem.

\paragraph{Full activation.}
A residual of size $o(n)$ can contain permanently inactive vertices.
In the regular specialization an additional extreme-tail bound
and a cut estimate remove this possibility. Suppose $d$ is integral,
$nd$ is even, $\eta_P(\beta)\to0$, and for some fixed $\epsilon>0$,
\[
 \sum_{i=1}^n\Pr\{R_i>\lfloor(1-\epsilon)d\rfloor\}\longrightarrow0.
\]
In the iid case the sum is $n$ times one probability. For a terminal
inactive set $U$ of size $m$, each $i\in U$ has at most $R_i-1$
neighbours outside $U$. On a $d$-regular graph with adjacency matrix $A_G$
and $\lambda_*=\max(\lambda_2(A_G),-\lambda_n(A_G))$, the vector
$\ind_U-(m/n)\bm1$ is orthogonal to $\bm1$. Its Dirichlet energy
gives
\[
 (d-\lambda_*)m(1-m/n)\le e(U,U^c)\le
   (\max_iR_i-1)m .
\]
Theorem~1.1 of \citet[p.~2]{CGJ} applies directly to the uniform
simple regular graph: with their $C_0=K=1$, throughout
$1\le d\le n^{2/3}$ it gives $\lambda_*\le C_{\rm sp}\sqrt d$ except
with probability $n^{-1}$. The regular full-activation corollaries above
have $d=o(n^{1/4})$, hence $d\le n^{2/3}$ eventually.
On the spectral event and the threshold cap, the inequality
rules out $0<m\le r_n$ for every deterministic $r_n=o(n)$, eventually.
This gives the full-activation corollaries from their almost-full versions.
Both the spectral error and the extreme-threshold error are already
probabilities under the simple graph law.

In the independent-edge window one can instead use
$n\eta_E(\kappa)\to0$, at the same accessible $\kappa$ used to define
success. On passage to $\lceil\kappa n\rceil$ all unsuccessful vertices
are among the nonseed rows that have failed by $\lfloor\kappa n\rfloor$.
Their unconditional expected number is $(n-a)\eta_E(\kappa)$. A union
bound gives
\[
 \Pr\{\mathcal I_a(\kappa),\,T_a<n\}\le(n-a)\eta_E(\kappa).
\]
More generally, an annealed gap of probability $o(1)$ transfers from a
pair of terminal events $E_1,E_2$ to their conditional probabilities by
\[
 \E\big|\Pr_S(E_1\mid G,R)-\Pr_S(E_2\mid G,R)\big|^2
 \le \Pr(E_1\mathbin\triangle E_2).
\]
This observation applies to the half and almost-full targets of the
independent-edge window as well.

\paragraph{Dependence and other degree scales.}
In Theorem~\ref{thm:typed} the list and the individual threshold laws
are deterministic, and the threshold samples are independent.
Coupling the same two marginal laws differently already changes the
weighted derivative and the seed budget. In E, making $R_i$ depend on
the \emph{realized} degree of $i$ would also reveal information about
unexposed edges. Neither the independent-row proof nor conditioning on
the threshold-one induced graph then supplies the product measures used
here. Arbitrary dependence between labels and selection of individual seed vertices informed
by the environment remain open in this setting.

Finally, the degree ranges in Table~\ref{tab:regimes} are sufficient
ranges for different estimates. The prescribed Gaussian criterion can
hold with $nb^3/k_2$ tending to infinity arbitrarily slowly; the sequential
comparison assumes $b(n/k_2)^{1/3}$ bounded from below.

For the independent-edge conditional window we assume
$n^{1/9}\ll d\ll n^{1/7}$. The lower bound makes the term
$n/(d^6w_q)\asymp\sqrt{n/d^9}$ in the queue approximation
\eqref{eq:qc-sup} vanish. The upper bound gives
$n/(d^5\log^{11}n)\to\infty$, as needed for the deadline error in
Lemma~\ref{lem:qc-deadline} to decay faster than any power of $n^{-1}$.
It also ensures that replacing $q_2-q_1$
by $q_2$ in the explicit center shifts it by a diverging number of window
widths, of order $\sqrt{n/d^7}$ (Corollary~\ref{cor:er-curve}).
The optimal upper degree range for the conditional law with the exact
center $C_n$ is open. Theorem~\ref{thm:er-qc} gives $L^2$ convergence at each fixed
seed coordinate. Corollary~\ref{cor:er-curve} gives a vanishing mean
squared maximum absolute error over all budgets for each fixed accessible
target. Relative asymptotics for rare ignition remain open. At cubic curvature the stochastic
result establishes fixed-margin passage. At higher fixed orders
Theorem~\ref{thm:fixed-order} identifies a deterministic local barrier.
Stochastic windows at those degeneracies, general higher-order passage,
and conditional laws there require further estimates.

\appendix
\section{Energy on the original edge coordinates}\label{sec:all-parent-energy}

At a fixed physical time, adding an edge can advance a service even when
the set of vertices eventually served is unchanged. To control the phase
in Theorem~\ref{thm:er-qc}, we count the services advanced across this
time by one edge. The first estimate counts the edges that could have
caused such an advance. The second estimates the change in the phase per
additional service.

\subsection{Service histories and their witnesses}

Fix $n$ labeled vertices, positive finite integer thresholds $R_v$, and
the graph $H$ induced by $O=\{v:R_v=1\}$. Write $L=\{v:R_v\ge2\}$,
$n_r=|\{v:R_v=r\}|$, and let $\mathcal H=(R,H)$ denote this environment.
For each connected component $C$ of $H$ put $z_C=|C|$. Set
$S_j=\sum_C z_C^j$ and $D=\max_C z_C$, taking $D=0$ when $O$ is empty.
The unfixed undirected edges, indexed by $\mathcal I$, have independent
indicators $B_e$ of parameter $p\in(0,1)$. First fix the exact seed set
$S$ and a numerical vector of service delays $0<E_u<\infty$, $u\in L$.

Serve all seeded ordinary components at time zero. A nonordinary seed
is born at zero, and a nonseed $u\in L$ is born upon service of its
$R_u$-th distinct neighbor. A vertex $u\in L$ serves once, at its birth
time plus $E_u$. At a service of $u$, complete every newly contacted
ordinary component instantaneously by a legal breadth-first traversal.
Fix label orders for simultaneous scheduled services, contact scans and
component traversals. A service of a vertex of $L$ and the component
traversals it starts constitute one bundle. Even within one bundle,
distinct served vertices supply distinct marks. Query an edge, when
needed, at its first transmitting endpoint and cache its value. In
particular, the procedure never examines an edge between two unserved
vertices merely to select the next service. Write $q(t)$ for the total
number of vertices served and $h(t)$ for the number of services of
vertices of $L$, through all bundles at times at most $t$.

Fix integer caps $b_{\rm cap},K\ge1$ and a common deadline $\tau\ge0$.
In an auxiliary history, complete initialization and stop there if its
mass exceeds $b_{\rm cap}$. Otherwise complete each bundle, through
extinction or the deadline, stopping just after the first bundle with
$q>b_{\rm cap}$ or $h\ge K$. In particular $h\le K$ and the final
$q$ can exceed $b_{\rm cap}$ by the entire newly entered component
mass. The same conventions with no deadline give the estimates below
for a history run to its caps or extinction.

A deletion $T$ consists of a deterministic collection of entire
original components and individual vertices of $L$. Remove their
incident edges and suppress their seeds. Retain the original parameters,
counts, component sizes, seed labels outside $T$, delays, deadline
and tie orders. In particular a deletion never changes the caps or a
mask computed from the initial data.

Give all seeded components and all nonordinary seeds score zero. At
first entry into an unseeded $C$, select its first actual contact edge
from the entering source $u$ by the fixed scan order. Give $C$ and each
of its vertices score $a_C=1+a_u$. If a nonseed $u\in L$ is served,
let $P_u$ consist of the first $R_u$ distinct neighbors that supplied
its marks, and define
\[
                 a_u=R_u+\sum_{v\in P_u}a_v .
\]
Thus two parents in the same component each bring that component's
score. The edges of the recursive witness of $u$ are its completing
edges together with the witnesses of their sources. For a component
the recursion adds just the entry edge. All internal edges of $H$ are
already fixed. Every nonordinary service strictly follows its
completing parents, and an ordinary traversal follows its entering
source in bundle order. This makes the recursion finite. The score
bounds the number of distinct variable edges of the witness, counting
multiplicities when recursive branches meet.

For the capped history after deletion $T$, put
\[
 F_T=\sum_{C\text{ served}}z_Ca_C,\qquad
 L_T=\sum_{u\in L\text{ served}}a_u,\qquad
 A_F=\max_T\mathbb E_B F_T,\quad A_L=\max_T\mathbb E_B L_T .
\]
Each maximum is over deterministic deletions after taking expectation.
Write $u_0=pS_2$ and, with a binomial coefficient zero if the lower
index exceeds the nonnegative upper index, put
\begin{equation}\label{eq:ae-gain}
 \Gamma=\sum_{r\ge2} n_r\binom{b_{\rm cap}-1}{r-1}p^r,
 \qquad \epsilon=1-(1+u_0)\Gamma .
\end{equation}

\begin{lemma}[Contraction over all completing parents]\label{lem:ae-contraction}
At every fixed $(\mathcal H,S,E)$,
\[
 A_F\le u_0(K+A_L),\qquad
 A_L\le b_{\rm cap}\Gamma+\Gamma(A_F+A_L).
\]
If $\epsilon>0$, then
\begin{equation}\label{eq:ae-Lambda}
  A_L\le\Lambda:=\frac{\Gamma(b_{\rm cap}+u_0K)}{\epsilon},
       \qquad A_F\le u_0(K+\Lambda).
\end{equation}
\end{lemma}

\begin{proof}
Fix $T$ and a surviving unseeded component $C$. Expose the exterior
history obtained by additionally deleting $C$. Until the first
transmission into $C$, the original and exterior services agree. In
particular the entering source, with its original score, occurs among
the at most $K$ exterior sources $U$, including when its contact with
$C$ causes a final overshoot. The exterior is independent of all the
bits joining $C$ to $L$. Superscripts $-$ denote scores there. Hence
\[
 z_Ca_C\mathbf1_{\{C\text{ entered}\}}
 \le z_C\sum_{u\in U}(1+a_u^-)\sum_{v\in C}B_{uv}.
\]
Integration over the incident bits gives at most
$pz_C^2(K+\mathbb E_B L_{T\cup C})$ in expectation.
Summing and bounding the surviving sum of squares by $S_2$ proves the
first inequality. The same argument without scores gives, for future use,
\begin{equation}\label{eq:ae-entry}
        \Pr_B(C\text{ entered in the auxiliary history})\le Kpz_C
        \qquad(C\cap S=\varnothing).
\end{equation}

Now fix a surviving nonseed $u\in L$ of threshold $r$ and additionally
delete $u$. In this exterior history form a list $P$ of candidate
parents. If initialization already exceeds $b_{\rm cap}$ use the
empty list. If a final bundle takes the mass above $b_{\rm cap}$,
take the entire served prefix strictly before that bundle. In all
other cases take all vertices served, including the last bundle even
when it reaches $K$. In each case
\[
  |P|\le b_{\rm cap},\qquad
  \sum_{v\in P}a_v^-\le F_{T\cup\{u\}}+L_{T\cup\{u\}}.
\]
If $u$ serves in the original auxiliary history, its incoming marks and
its pending service have transmitted nothing before that service.
Removing $u$ leaves all preceding exterior services and their scores
unchanged. Every completing parent is in an earlier bundle or in
initialization. A bundle containing such a parent cannot have exceeded
the mass cap or ended the service allowance in the common history,
since the subsequent service of $u$ was reached. Thus all $r$ parents
are in $P$ with their original scores. This includes the case that
$u$ itself begins the final overshooting bundle.

The list and its scores are obtained before revealing the incident
bits of $u$. The actual parent set is one of the nonnegative summands
in
\[
 a_u\mathbf1_{\{u\text{ served}\}}\le
 \sum_{\substack{V\subseteq P\\ |V|=r}}
 \left(r+\sum_{v\in V}a_v^-\right)\prod_{v\in V}B_{uv}.
\]
Each product has conditional expectation $p^r$. For $N=|P|\ge r$,
the coefficient sum is
$r\binom Nr+\binom{N-1}{r-1}\sum_{v\in P}a_v^-$, since a fixed
parent occurs in exactly $\binom{N-1}{r-1}$ subsets. For $N<r$ the
sum vanishes. The expectation for this particular target is at most
\[
 r\binom{b_{\rm cap}}r p^r+
 \binom{b_{\rm cap}-1}{r-1}p^r(A_F+A_L).
\]
We can now sum over targets: each target has already paid for its own
deleted exterior, and at most $n_r$ targets have threshold $r$.
The identity $r\binom{b_{\rm cap}}r
=b_{\rm cap}\binom{b_{\rm cap}-1}{r-1}$ gives the second inequality
after maximizing over $T$. Substituting the first inequality into the
second proves \eqref{eq:ae-Lambda}.
\end{proof}

\subsection{From witnesses to energy}

In the full history define $I_C(\tau)$ to be the indicator that $C$
has been served by the deadline. For any nonnegative integer $h$ put
$s_C(h)=(1-p)^{z_Ch}$, $q_C(h)=1-s_C(h)$. Let $S$ now be an
independent uniform set of a prescribed size, and take a random
positive finite delay vector $E$ independent of $(B,S)$. Let
$m=m(\mathcal H,S)\in\{0,1\}$ be an initial mask. Define, using the
\emph{full} history,
\begin{equation}\label{eq:ae-field}
 X=m\alpha\sum_{C\cap S=\varnothing}
       z_C\frac{I_C(\tau)-q_C(h(\tau))}{s_C(h(\tau))},
 \qquad Z(B,E)=\mathbb E_S\exp(itX/w).
\end{equation}
Here $t$ is real, $w>0$, and $\tau,b_{\rm cap},K,\alpha,w$ are fixed
by $\mathcal H$ and the seed budget. Define $\Delta_e f$ as the value
with $B_e=1$ minus the value with $B_e=0$, at the same remaining
coordinates. Write
\[
  \mathcal D_B(f)=p(1-p)\sum_{e\in\mathcal I}
                      \mathbb E_{-e}|\Delta_e f|^2 ,
\]
where $\mathbb E_{-e}$ integrates the other original edge bits.

\begin{theorem}[Finite original-edge energy]\label{thm:finite-energy}
Fix $\mathcal H$ and suppose that $0<p\le1/2$. If the mask admits any
seed set, assume $\epsilon>0$ in \eqref{eq:ae-gain},
$s_C(2K)^{-1}\le A$ for every component, and that for
\emph{each} exact seed set $S$ with $m(\mathcal H,S)=1$,
\begin{equation}\label{eq:ae-physical}
 \Pr_{B,E}\{q(\tau)>b_{\rm cap}\ \text{or}\ h(\tau)\ge K
                \mid\mathcal H,S\}\le\eta .
\end{equation}
The probability in \eqref{eq:ae-physical} includes the delays. If the mask
admits at least one seed set, then for a numerical constant $C>0$ the
following bound holds:
\begin{equation}\label{eq:ae-finite-energy}
 \mathbb E_E\mathcal D_B(Z)
 \le C t^2 A^2\frac{\alpha^2pS_3}{w^2}(\Lambda+K)+Cn^2\eta .
\end{equation}
In this case the same bound holds for $Z-\mathbb E_B Z$, with
$\mathbb E_B$ taken at fixed $(\mathcal H,E)$. If the mask admits no
seed set, then $Z=1$ and both energies are zero.
\end{theorem}

\begin{proof}
Fix $S$ passing the mask and fix numerical delays. For each edge $e$
compare two graphs on the same other bits. The upper graph has $e=1$
and the lower graph $e=0$. Use a superscript $1$ or $0$ for their
\emph{full} counts. In a full process, adding edges can only decrease
service times. Indeed, follow the lower services in order: the same
completing neighbors transmit no later above, so birth followed by the
same delay gives no later service. Entry along a lower component's
first contact likewise gives completion no later above.

Let $J_e$ count nonordinary sources in the \emph{capped upper} history
through $\tau$ that are absent from the \emph{full lower} history by
$\tau$. Always $J_e\le K$. On upper cap success the upper auxiliary
agrees with the full history, lower cap success follows by monotonicity,
and $J_e=h^1(\tau)-h^0(\tau)$. In every configuration a counted
source has $e$ in its upper witness. Otherwise all its witness edges
survive below. Induction over the witness gives every required
service no later below, contradicting absence at $\tau$. In a single
graph $B$, each present $e$ has this same graph as its upper
configuration, so
\[
 \sum_{e\in\mathcal I}B_e J_e(B_{-e})\le L_{\varnothing}(B).
\]
For any function of $B_{-e}$, multiplication by $p$ in expectation
is identical to insertion of $B_e$ under the full product expectation.
With $v=p(1-p)$ this gives the summed bound at fixed $S,E$,
\begin{equation}\label{eq:ae-rank}
 v\sum_{e\in\mathcal I}\mathbb E_{-e}J_e
 \le(1-p)\mathbb E_B L_{\varnothing}\le\Lambda .
\end{equation}

\paragraph{Lower history and the direct contact.}
Fix $e$ and reveal the complete lower history through $\tau$, including
all the original bits it read. Conditional on this record, the
unread bits other than $e$ retain their independent Bernoulli laws:
every completion of those coordinates produces the same sequence of
addresses and observed values. Write $h_0=h^0(\tau)$ and set
$\delta_C=1$ for each unseeded component still unentered below, and
zero otherwise. There can be a direct contact attributable to the
forced bit itself. If $e=\{u,v'\}$, where $u\in L$ served below and
$v'\in C$ with $\delta_C=1$, designate $C_e=C$ as the direct root.
Otherwise omit $C_e$. This designation is measurable from the lower
record. In the root case neither endpoint transmitted $e$ before
$u$ served, hence the histories agree up to that service. All other
edges from $u$ to $C_e$ are zero, since $C_e$ remained unentered
below. Thus $e$ is the actual entry edge above. If the lower cap
succeeds, the upper auxiliary reaches this source and includes its
entire bundle, even if entry causes an overshoot.

\paragraph{Replay of additional sources.}
If the lower cap fails, set the replay count $J'_e$ and its responses
to zero. Otherwise replay the capped upper process, putting $J'_e=J_e$.
The lower record is held fixed and we expose additional original bits
only as needed. In their true upper time order process common services
(including those whose time has advanced), component completions, and
the nonordinary target marks needed to determine subsequent births.
A common source has zero contacts to every lower-unentered component
in its lower scan, apart from the forced edge in the direct-root case.
Thus entry of any lower-unentered non-root component above can come
only from an additional source.

Just before taking the outgoing component contacts of the $j$-th
additional source, its identity, scheduled time and inclusion in the
auxiliary history have been determined. In particular a possible
overshoot produced by this row does not decide whether the row is
taken. For a still unentered component with $\delta_C=1$, $C\ne C_e$,
both the source and its target vertices were unused below. In the
upper replay neither endpoint has yet transmitted their joining
edges. Even if an earlier component completion read incoming marks
for this source, those reads had a different endpoint. Thus each
such component receives $z_C$ fresh edges at this row, independently
over components. The forced edge itself cannot be a fresh random
contact here. A forced mixed edge whose two endpoints were both
unused below cannot cause a first discrepancy before $\tau$.
A mixed edge to a lower-entered component lies outside the rows under
consideration, and an edge with both endpoints in $L$ is read only
as a nonordinary mark. After a first hit a component retains its hit
indicator regardless of all later rows.

Let $I_C^{\rm ex}(j)$ indicate that at least one of the first $j$
additional rows hits $C$, with $I_C^{\rm ex}(0)=0$.
Rows after stopping may be filled privately for
this notation. On lower cap success put
\begin{align*}
 N_e(j)&=\sum_{C\ne C_e}\frac{\delta_Cz_C}{s_C(h_0)}
                \frac{I_C^{\rm ex}(j)-q_C(j)}{s_C(j)},\qquad
 R_e=\frac{z_{C_e}}{s_{C_e}(h_0)}
 \quad\text{if a direct root exists},
\end{align*}
taking $R_e=0$ otherwise. Set both responses to zero on the lower
failure switch. On upper cap success $h^1(\tau)=h_0+J'_e$ and the
change in \eqref{eq:ae-field} is exactly
\begin{equation}\label{eq:ae-response}
                  \Delta_e X=\alpha\{N_e(J'_e)+R_e\}.
\end{equation}
Indeed, an already entered component has normalized value one at any
rank. A lower-unentered non-root with upper hit indicator $I$ has
normalized difference at $j=J'_e$ equal to
\[
 \frac{I-q_C(h_0+j)}{s_C(h_0+j)}+\frac{q_C(h_0)}{s_C(h_0)}
   =\frac{I-q_C(j)}{s_C(h_0)s_C(j)}.
\]
For the root the difference is $s_{C_e}(h_0)^{-1}$. The identity
uses multiplicativity of $s_C$ and includes the change in total
nonordinary rank.

\paragraph{Second moments at a predictable rank.}
Consider a reached extra row $j$ with the lower switch on. For each
lower-unentered non-root component ($\delta_C=1$, $C\ne C_e$), put
$r_C=(1-p)^{z_C}$ and write
\[
 \zeta_C(j)=I_C^{\rm ex}(j)-I_C^{\rm ex}(j-1)
            -(1-r_C)(1-I_C^{\rm ex}(j-1)).
\]
If such a component has already been hit in the replay, its innovation
vanishes. For each still unhit component the row tests fresh edges and
hits with conditional probability $1-r_C$. The sets of these edges
are disjoint across components, so given the pre-row record the live
innovations are centered and orthogonal, each of conditional variance
at most $1-r_C\le pz_C$. Use zero weighted increments outside these
components and on unreached rows. Subtracting the normalized expressions at successive
ranks gives
\[
 N_e(j)-N_e(j-1)=\sum_{C\ne C_e}
                 \frac{\delta_Cz_C\zeta_C(j)}{s_C(h_0+j)} .
\]
On reached rows $h_0+j\le2K$, so the conditional second moment of
this increment is at most $A^2pS_3$. More precisely, write
$\mathcal T_0$ for the lower record, $\mathcal F_{j-}$ for the
pre-row information including intervening non-row reads, and $D_j$
for the increment of $N_e$ at row $j$ (padded by zero on unreached
rows). The event $\{J'_e\ge j\}$ is known at $\mathcal F_{j-}$.
Cross terms vanish by conditioning the later reached increment on
its pre-row information. This gives the stopped isometry
\begin{align*}
 \mathbb E\bigl[|N_e(J'_e)|^2\mid\mathcal T_0\bigr]
 &=\mathbb E\!\left[\sum_{j=1}^K
  \mathbf1_{\{J'_e\ge j\}}\mathbb E(|D_j|^2\mid\mathcal F_{j-})
     \,\middle|\,\mathcal T_0\right] \\
 &\le A^2pS_3\,\mathbb E[J'_e\mid\mathcal T_0].
\end{align*}
The calculation conditions only on the lower record and successive
pre-row information. Since $J'_e\le J_e$, \eqref{eq:ae-rank} pays
at most $A^2pS_3\Lambda$ for the $v$-weighted sum of these second
moments over all edges.

For a switched-on direct root $R_e^2\le A^2 z_{C_e}^2$. Insert $B_e$
under the full product expectation as in \eqref{eq:ae-rank}. For a
fixed upper graph each such edge is the actual first entry edge of its
component in its capped history. Each entered component is therefore
charged at most once. By \eqref{eq:ae-entry},
\[
 v\sum_e\mathbb E_{-e}R_e^2
 \le (1-p)A^2\sum_{C\cap S=\varnothing}z_C^2
                        \Pr_B(C\text{ entered})\le A^2KpS_3 .
\]

\paragraph{Averaging over delays and seeds.}
Write $\phi=\exp(itX/w)$. On upper cap success apply
$|\Delta_e\phi|\le |t\Delta_e X|/w$ and \eqref{eq:ae-response}.
The preceding unconditional second moments bound this contribution
at each fixed numerical $E$. On upper cap failure use
$|\Delta_e\phi|\le2$. At the fixed passing seed set,
\[
 p\Pr_{-e,E}(\text{full upper cap fails with }e=1)
  =\Pr_{B,E}(B_e=1,\ \text{full cap fails})\le\eta .
\]
Here the delay average precedes the application of
\eqref{eq:ae-physical}. With $v=p(1-p)$ the exceptional contribution
per coordinate is therefore at most
\[
 4v\Pr_{-e,E}(\text{full upper cap fails with }e=1)
 \le 4(v/p)\eta=4(1-p)\eta .
\]
Summing over at most $\binom n2$ coordinates costs at most $2n^2\eta$. This proves
the bound for the phase of each passing seed set after integration in
$E$. At a failing seed set its phase is identically one. Finally
$\Delta_e Z=\mathbb E_S\Delta_e\phi$ with the same exact seed law for
both values of $e$, so Jensen proves \eqref{eq:ae-finite-energy} when
at least one seed set passes. If none passes, $Z=1$ identically.
Centering by $\mathbb E_BZ$ removes a constant in $B$ and leaves
every edge derivative intact.
\end{proof}

\subsection{A common cap below the minimizing rank}

We compute the slack in \eqref{eq:ae-gain} for the caps used at the
physical deadline. Put $p=d/n$, $\ell=\log n$, $q_2\in[q_*,1]$ with
$q_*>0$, and take fixed $c>0$. Assume $d/\ell^2\to\infty$ and
$n/(d^4\ell^2)\to\infty$. On the initial environments in question,
suppose that
\[
 |O|=O(n/d),\qquad n_2/n\ge q_*/2,\qquad S_2\asymp n,\qquad
 S_3\asymp nd^2
\]
with uniform constants. Recall the retained approximation for total
rank and its induced queue drift,
\begin{align*}
 \rho(h,k)&=(1+pS_2)h+(S_2/n)k-\tfrac12p^2S_3 h^2,\\
 \Psi_2(h,k)&=k|L|/n+\tfrac12 n_2p^2\rho(h,k)^2-h .
\end{align*}
Here $h$ is service rank in $L$ and $k$ is the real-valued seed
budget in the drift. Take $H_0=B_0n/d^4$ for sufficiently large fixed
$B_0$. There is an interior minimizing pair $(h_H,k_H)$ of order
$n/d^4$ in each coordinate, specified by
$\min_{0\le h\le H_0}\Psi_2(h,k_H)=\Psi_2(h_H,k_H)=0$.
To see this, set $U=n/d^4$. For $0\le h\le B_0U$ and $k$ in any
fixed positive multiple band of $U$, we have
\[
 \rho_h\asymp d,\qquad \rho=O(dU),\qquad
 \Psi_{2,hh}=n_2p^2(\rho_h^2-p^2S_3\rho)\asymp U^{-1},
 \qquad \Psi_{2,k}=1+O(d^{-1}).
\]
In the curvature formula $p^2S_3\rho=O(d)$ whereas
$\rho_h^2\asymp d^2$. More explicitly, if
$g=n_2p^2(1+pS_2)^2\asymp U^{-1}$, the quadratic comparison
$k|L|/n+gh^2/2-h$ has minimizer $g^{-1}$ and minimum
$k|L|/n-(2g)^{-1}$. The difference of the two drifts is $O(U/d)$
through this interval because $\rho-(1+pS_2)h=O(U)$.
Choose $B_0$ with $gH_0>2$ uniformly. The derivative of the actual
drift is $gh-1+O(d^{-1})$. It changes sign in the interior and the
minimizer is unique by strict convexity. Fixed small and large
positive multiples of $U$ for $k$ give opposite signs for the
minimum. Strict increase in $k$ then determines the unique pair in
these bands.

Put $\rho_*=\rho(h_H,k_H)$ and $t_0=cn/(q_2d^3)$. Use the common
integer caps
\begin{equation}\label{eq:ae-common-cap}
 b_{\rm cap}=\left\lfloor(1-4/\log^2 n)
                      \min\!\left\{\rho_*,\frac{cn}{q_2d^3}\right\}
               \right\rfloor,\qquad
 K=\left\lceil\frac{K_0 n}{q_2d^4}\right\rceil .
\end{equation}
Here $K_0>0$ is fixed and is chosen to cover the service ranks in the
physical deadline estimate. Exact stationarity gives
\begin{equation}\label{eq:ae-stationarity}
 n_2p^2\rho_*\rho_h(h_H,k_H)=1,\qquad
 n_2p^2\rho_*(1+u_0)
   =\frac{1+u_0}{1+u_0-p^2S_3h_H}=1+O(d^{-1}).
\end{equation}
In particular $\rho_*\asymp n/d^3$. High thresholds contribute, in
total,
\[
 \sum_{r\ge3}n_r\binom{b_{\rm cap}-1}{r-1}p^r
 \le np\sum_{j\ge2}\frac{(b_{\rm cap}p)^j}{j!}
 \le\tfrac12np(b_{\rm cap}p)^2 e^{b_{\rm cap}p}=O(d^{-3}),
\]
as $b_{\rm cap}p=O(d^{-2})$. For threshold two the term is
$n_2(b_{\rm cap}-1)p^2$. Multiplying by $1+u_0$ and using
\eqref{eq:ae-stationarity} and $b_{\rm cap}\le(1-4/\ell^2)\rho_*$
gives
\[
 (1+u_0)\Gamma\le(1-4/\ell^2)(1+O(d^{-1}))+O(d^{-2})
               \le 1-2/\ell^2
\]
eventually. Hence $\Gamma=O(d^{-1})$, $\Gamma(b_{\rm cap}+u_0K)=O(K)$,
and
\[
              \Lambda=O(K\ell^2),\qquad A_F=O(dK\ell^2).
\]

For the position of the smaller of the two cap references assume the
additional two-sided bounds
\[
 \left|\frac{n_2}{nq_2}-1\right|\le\frac{1}{64\ell^2},
 \qquad \left|\frac{cS_2}{n}-1\right|\le\frac{1}{64\ell^2}.
\]
Equation~\eqref{eq:ae-stationarity} gives
\[
 \frac{\rho_*}{t_0}
   =\frac{1+O(d^{-1})}
    {(n_2/(nq_2))(cS_2/n+c/d)} .
\]
Thus $|\rho_*/t_0-1|\le1/(16\ell^2)$ eventually. Since
$1=o(\rho_*/\ell^2)$, the floor in \eqref{eq:ae-common-cap} yields
\[
    (1-5/\ell^2)\rho_*\le b_{\rm cap}\le(1-4/\ell^2)\rho_* .
\]
This comparison locates the rank at which the separate physical
estimate \eqref{eq:ae-physical} is required.

In the regime $n^{1/9}\ll d\ll n^{1/7}$, take
$D=O(d^2\ell)$, $|\alpha|=O(d^{-1})$, $w^2=n/(q_2d^3)$.
Then $KpD=O(\ell/d)$, and $-\log(1-p)\le2p$ gives
$\max_C s_C(2K)^{-1}\le\exp(4KpD)\le2$ eventually if $O$ is
nonempty. Also $\alpha^2pS_3K/w^2=O(1)$. Let $\eta\ge0$ be a common
upper bound for the failure probabilities over all passing seed sets in
all environments. At each environment with a passing seed set, application of Theorem~\ref{thm:finite-energy} using
\eqref{eq:ae-physical} at exactly \eqref{eq:ae-common-cap} yields
\begin{equation}\label{eq:ae-scaled}
               \mathbb E_E\mathcal D_B(Z)\le C_t(\ell^2+n^2\eta).
\end{equation}
All constants are uniform over the displayed coefficient bands.
Environments on which every seed set fails the mask contribute zero,
so the same upper bound holds after environment averaging whenever
these hypotheses hold on every environment admitting a passing seed set.

\subsection{Private averaging and revealment}

We give the restriction argument underlying the use of
\eqref{eq:ae-scaled}. In the decision-tree estimate of Schramm and
Steif the revealment bounds a Fourier layer via the bits left unread
by a terminal transcript \cite[Theorem~1.8 and Section~2.2]{SS}. Here
the Fourier projection is taken after averaging the private seed
sample, while the transcript itself includes that sample.

\begin{lemma}[Revealment after private averaging]\label{lem:ae-private}
Let $(B_i)_{i\in I}$ be independent bits with parameters $0<p_i<1$,
where $I$ is finite, and let $V$ be an independent random input.
An algorithm observes $V$ and queries bits adaptively, choosing each
new address, its stopping decision and its output from the information
already available. Write $J$ for its queried set,
$\delta=\max_i\Pr(i\in J)$ (zero for $I=\varnothing$), and
$\psi=\psi(B,V)$ for its complex output with $|\psi|\le1$.
Write $z_\psi(B)=\mathbb E_V\psi(B,V)$.
For the degree-$j$ projection $P_j$ of the normalized product
Fourier basis, $j\ge1$,
\[
        \|P_jz_\psi\|_2^2\le j\delta\,
        \mathbb E_{B,V}|\psi-\mathbb E_{B,V}\psi|^2\le j\delta .
\]
For any $\phi(B,V)\in L^2$, put $z(B)=\mathbb E_V\phi(B,V)$ and
$e_0=\mathbb E_{B,V}|\phi-\psi|^2$. For every integer $m_0\ge1$,
\[
 \operatorname{Var}_B z\le m_0(m_0+1)\delta+2e_0+
 \frac{1}{m_0+1}\sum_{i\in I}p_i(1-p_i)
                              \mathbb E_{-i}|\Delta_i z|^2 .
\]
Complex variance means the expectation of the squared absolute
deviation from the mean.
\end{lemma}

\begin{proof}
Put $\chi_A=\prod_{i\in A}\frac{B_i-p_i}{\sqrt{p_i(1-p_i)}}$
and let $\mu$ be the
product law. Given the terminal transcript $\mathcal T$ (including
$V$), replacing every unread bit by an independent sample leaves the
transcript unchanged. Indeed for fixed $V$ each possible finite
address/value transcript specifies precisely a cylinder in the
queried bits. Thus for $g_J(x)=g(B_J,x_{I\setminus J})$ we have
\[
 \mathbb E(g(B)\mid\mathcal T)=\int g_J\,d\mu,\qquad
 \mathbb E\|g_J\|_2^2=\|g\|_2^2 .
\]
Suppose $g=\sum_{|A|=j}a_A\chi_A$. Restricting any one of the
coordinates in a degree-$j$ monomial lowers its degree. The degree-$j$
coefficient of $g_J$ at $A$ is therefore exactly
$a_A\mathbf1_{\{A\cap J=\varnothing\}}$. Parseval bounds its squared
constant coefficient by its total squared norm minus the squared
norm of these surviving degree-$j$ coefficients. Taking expectations
gives
\[
 \mathbb E|\mathbb E(g\mid\mathcal T)|^2
 \le\sum_{|A|=j}|a_A|^2\Pr(A\cap J\ne\varnothing)
 \le j\delta\|g\|_2^2 .
\]
With $g=P_jz_\psi$, which has mean zero, orthogonality and transcript
measurability give
\[
 \|g\|_2^2=\mathbb E[(\psi-\mathbb E\psi)
                     \overline{\mathbb E(g\mid\mathcal T)}].
\]
Cauchy--Schwarz proves the layer estimate. For the orthogonal
projection onto degrees $1$ through $m_0$, summing the layer estimate
bounds $\|P_{[1,m_0]}z_\psi\|_2^2$ by $m_0(m_0+1)\delta/2$.
Jensen and contraction under projection give
$\|P_{[1,m_0]}(z-z_\psi)\|_2^2\le e_0$. Finally, for $i\in A$,
$\Delta_i\chi_A=\chi_{A\setminus\{i\}}/\sqrt{p_i(1-p_i)}$,
while the difference vanishes for $i\notin A$. Consequently the
energy of $z$ is $\sum_A |A||\widehat z(A)|^2$, which pays at
least $m_0+1$ times its squared norm above degree $m_0$.
The squared triangle inequality for the lower degrees and the last
estimate for the upper degrees prove the result.
\end{proof}

\section*{AI assistance}
The author used OpenResearch with OpenAI models to organize the study, review the literature, perform calculations, develop and review proofs, and edit and review the manuscript.

\end{document}